\documentclass[11pt,reqno]{amsart}
\usepackage[margin=0.8in]{geometry}
\usepackage{amsmath,amssymb,amsthm,mathtools}
\usepackage{enumitem}
\usepackage{url}
\numberwithin{equation}{section}
\allowdisplaybreaks
\newcommand{\F}{\mathbb F}
\newcommand{\C}{\mathbb C}
\newcommand{\Irr}{\operatorname{Irr}}
\newcommand{\rad}{\operatorname{rad}}
\newcommand{\AGL}{\operatorname{AGL}}
\newcommand{\GL}{\operatorname{GL}}
\newcommand{\SL}{\operatorname{SL}}
\newcommand{\Sp}{\operatorname{Sp}}
\newcommand{\GammaL}{\operatorname{\Gamma L}}
\newcommand{\supp}{\operatorname{supp}}
\newcommand{\Aut}{\operatorname{Aut}}

\newcommand{\Hom}{\operatorname{Hom}}

\theoremstyle{plain}
\newtheorem{theorem}{Theorem}[section]
\newtheorem{lemma}[theorem]{Lemma}
\newtheorem{proposition}[theorem]{Proposition}
\newtheorem{corollary}[theorem]{Corollary}
\theoremstyle{remark}
\newtheorem{remark}[theorem]{Remark}

\title{Characters in Blocks of Solvable Groups}
\author{Thomas Keller}
\address{Department of Mathematics, Texas State University, San Marcos, TX 78666, USA.}
\email{keller@txstate.edu}

\author{Yong Yang}
\address{Department of Mathematics, Texas State University, San Marcos, TX 78666, USA.}
\email{yang@txstate.edu}
\date{Revised December 8, 2026}

\begin{document}

\begin{abstract}
Let $p$ be an odd prime. We prove that the number $k(B)$ of ordinary
irreducible characters in a $p$-block $B$ of a finite solvable group
satisfies $k(B)\ge2\sqrt{p-1}$ whenever $k(B)>1$.
More generally, let $K$ be a solvable $p'$-group acting faithfully
on a nonzero vector space $V$ over $\F_p$. For every complex factor set
$\alpha$ on $K$, the sum, over
representatives of the $K$-orbits on $V$, of the numbers of
irreducible projective characters of the corresponding stabilizers,
with factor sets restricted from $\alpha$, is at least
$2\sqrt{p-1}$.
\end{abstract}

\maketitle

\section{Introduction}
Let $p$ be an odd prime. H\'ethelyi and K\"ulshammer
\cite[Remark~(ii)]{HethelyiKulshammer} conjectured that every
$p$-block $B$ of positive defect satisfies
\[
 k(B)\ge 2\sqrt{p-1}.
\]
Hung and Schaeffer Fry \cite{HungSchaefferFry} proved this conjecture
for principal blocks of arbitrary finite groups. Navarro later observed
that, after the standard reductions and assuming the Alperin--McKay
conjecture, the general block inequality leads to a linear action with
projective characters on its stabilizers
\cite[paragraph preceding Problem~2.5]{Navarro}.
A complex factor set $\alpha$ on a finite group $K$ is a normalized
$2$-cocycle with values in $\C^*$. Its twisted group algebra
$\C^\alpha[K]$ has basis $\{u_g:g\in K\}$ and multiplication
$u_gu_h=\alpha(g,h)u_{gh}$. Write $\Irr_\alpha(K)$ for the
characters of its simple modules and $k_\alpha(K)=|\Irr_\alpha(K)|$.
For the trivial factor set, write $\Irr(K)$ for the ordinary
irreducible characters. A nonzero scalar multiple of $u_g$ is a
\emph{homogeneous unit}; conjugation by such units is called
\emph{homogeneous conjugation}.

For a finite $G$-set $X$, write $X/G$ for its set of orbits and
$n(G,X)=|X/G|$. The notation $G_x$ denotes the stabilizer of
$x\in X$, and $C_G(X)$ denotes the kernel of the action.
For $g\in G$, let $C_X(g)=\{x\in X:x^g=x\}$.
Now let $K$ act on a finite vector space $V$, and let $\alpha$ be a
complex factor set on $K$. For $H\le K$, the notation
$k_{\alpha|_H}(H)$ refers to the restricted factor set.
If $\mathcal R$ is a set of representatives for the $K$-orbits on
$V$, define
\[
 Q_\alpha(K,V)=\sum_{v\in\mathcal R}k_{\alpha|_{K_v}}(K_v).
\]
The same definition applies to any finite $K$-set. The factor sets
on the stabilizers in this definition are restrictions of one
factor set on $K$; they are not chosen independently.

The following theorem proves the H\'ethelyi--K\"ulshammer conjecture
for solvable groups when $p$ is odd. Equivalently, it gives an
affirmative answer, in the solvable case, to Navarro's linear
formulation \cite[Problem~2.5]{Navarro}.

\begin{theorem}\label{thm:proved}
Let $K$ be a solvable $p'$-group acting faithfully on a nonzero
$\F_p$-space $V$, and let $\alpha$ be a
complex factor set on $K$. Then
\begin{equation}\label{eq:goal}
 Q_\alpha(K,V)\ge2\sqrt{p-1}.
\end{equation}
\end{theorem}

\begin{corollary}\label{cor:block}
If $B$ is a $p$-block of a finite solvable group and $k(B)>1$, then
\[
 k(B)\ge2\sqrt{p-1}.
\]
\end{corollary}

The passage to blocks uses the
Alperin--McKay theorem for $p$-solvable groups
\cite{OkuyamaWajima}. We give the character-triple identification
in Subsection~\ref{sec:block-reduction}.

For an imprimitive irreducible action, the kernel on the summands
may be a proper subdirect product of its coordinate images. Our
arguments work with this kernel, its scalar subgroup, and the original
factor set throughout. The support estimates use radicals of
restrictions of a single alternating commutator form, so the resulting
terms are precisely the projective character counts of the required
stabilizers.

Sections~\ref{sec:reductions} and~\ref{sec:projective-preliminaries}
give the reductions and the projective support estimates. The imprimitive
case is then divided according to the local primitive action:
Section~\ref{sec:local-actions} gives the local reduction,
Section~\ref{sec:scalar-coordinate} treats scalar local actions, and
Section~\ref{sec:quadratic-semilinear} treats the quadratic semilinear
case. Primitive linear actions are considered in
Section~\ref{sec:primitive-linear}, and Section~\ref{sec:main-proofs}
assembles the proof. Appendix~\ref{sec:computational-verification}
describes the finite calculations used in the exceptional cases.

\section{Reductions}\label{sec:reductions}
\subsection{Reduction from the solvable block problem}\label{sec:block-reduction}
By the reduction recalled in the introduction and the Alperin--McKay
theorem for $p$-solvable groups \cite{OkuyamaWajima}, the solvable block
problem reduces to Navarro's linear character count. We identify that count
with the projective orbit sum used below. Let $H$ be a solvable $p'$-group
and let $V$ be a finite-dimensional $\F_p H$-module. Set $G=V\rtimes H$ and assume
\[
 Z=O_{p'}(G)\le Z(G).
\]
Since $Z$ has $p'$-order, in fact $Z\le H$.  Indeed, if $z=vh\in Z$ with $v\in V$ and $h\in H$, then centrality of $z$ gives $h\in C_H(V)$ and $v\in C_V(H)$.  Thus $v$ and $h$ commute, and the $p'$-order of $z$ forces $v=0$.  Hence $Z\le H$.  For $\lambda\in\Irr(Z)$ set $K=H/Z$. We write
$\Irr(G\mid\lambda)$ for the ordinary irreducible characters of $G$
whose restrictions to $Z$ contain $\lambda$.

\begin{proposition}\label{prop:block-to-Q}
The group $K$ acts faithfully on $V$.  There is a factor set $\alpha$ on $K$ such that
\[
 |\Irr(G\mid\lambda)|=Q_\alpha(K,V^*),
\]
where $V^*=\Irr(V)$ is the dual $\F_p K$-module.
\end{proposition}

\begin{proof}
We have $C_H(V)=Z$. Indeed, $Z\le Z(G)$ and $V\lhd G$ imply $Z\le C_H(V)$. Conversely, $C_H(V)$ is normal in $H$ and centralizes $V$, hence $C_H(V)\lhd G$. Since it is a $p'$-group,
\[
 C_H(V)\le O_{p'}(G)=Z.
\]
Therefore the induced action of $K=H/Z$ on $V$ is faithful.

To describe the factor set, choose a set-theoretic section
\[
 s:K\longrightarrow H,
 \qquad s(1)=1.
\]
For $x,y\in K$ there is a unique element $c(x,y)\in Z$ such that
\[
 s(x)s(y)=c(x,y)s(xy).
\]
Associativity in $H$ says that $c$ is a $Z$-valued $2$-cocycle.  Since $Z$ is central and $\lambda$ is linear,
\[
 \alpha(x,y)=\lambda(c(x,y))
\]
is a complex factor set on $K$.  Replacing the section changes $\alpha$ by a coboundary, so the resulting projective character numbers depend only on the character triple and not on the chosen section.

Fix $\nu\in\Irr(V)$.  Because $V$ is elementary abelian, $\nu$ is linear.  Also $V\cap Z=1$ and $[V,Z]=1$, so
\[
 VZ=V\times Z
\]
and
\[
 \theta=\nu\times\lambda\in\Irr(VZ).
\]
Let $H_\nu$ be the stabilizer of $\nu$ in $H$.  Since $Z$ acts trivially on $V$, we have $Z\le H_\nu$.  An element $vh\in VH$ stabilizes $\theta$ if and only if $h$ stabilizes $\nu$; the factor $v\in V$ acts trivially by conjugation on $VZ$.  Hence
\[
 I_G(\theta)=VH_\nu.
\]
Moreover
\[
 H_\nu/Z=K_\nu,
\]
where $K_\nu$ denotes the stabilizer of $\nu$ for the induced action of $K$ on $V^*=\Irr(V)$.

The correspondence can be given directly, with the factor set just
chosen. If $T$ is an $\alpha|_{K_\nu}$-projective representation,
so that $T(x)T(y)=\alpha(x,y)T(xy)$, define
\[
 R(vz\,s(x))=\nu(v)\lambda(z)T(x)
 \qquad(v\in V,\ z\in Z,\ x\in K_\nu).
\]
Every element of $VH_\nu$ has a unique expression of this form.
Since $\nu$ is $H_\nu$-invariant and
$s(x)s(y)=c(x,y)s(xy)$, the displayed formula defines an ordinary
representation of $VH_\nu$. Conversely, for an irreducible ordinary
representation $R$ lying over $\theta$, invariance of $\theta$
makes its restriction to $VZ$ scalar multiplication by $\theta$.
Thus $T(x)=R(s(x))$ has factor set $\alpha|_{K_\nu}$.
The two constructions preserve invariant
subspaces and are inverse to one another. Hence they give a bijection
\[
 \Irr(I_G(\theta)\mid\theta)
 \longleftrightarrow
 \Irr_{\alpha|_{K_\nu}}(K_\nu).
\]
Induction from $I_G(\theta)$ to $G$ gives a bijection from the left-hand side onto the irreducible characters of $G$ whose restriction to $VZ$ contains a conjugate of $\theta$.  Consequently the $H$-orbit of $\nu$ contributes exactly
\[
 k_{\alpha|_{K_\nu}}(K_\nu)
\]
characters in $\Irr(G\mid\lambda)$.

Finally, the characters of $VZ$ lying over $\lambda$ are exactly the products $\nu\times\lambda$ with $\nu\in\Irr(V)$, and two of them are $G$-conjugate exactly when the corresponding $\nu$'s are $H$-conjugate, equivalently $K$-conjugate.  Summing over representatives for the $K$-orbits on $V^*$ gives
\[
 |\Irr(G\mid\lambda)|
 =\sum_{\nu\in V^*/K}k_{\alpha|_{K_\nu}}(K_\nu)
 =Q_\alpha(K,V^*).
\]
\end{proof}

Proposition~\ref{prop:block-to-Q} therefore turns the block-theoretic character count into the projective stabilizer sum used in the rest of the paper.

\subsection{Reduction to a faithful irreducible section}\label{sec:irreducible-reduction}
The next lemma reduces the linear problem to a faithful irreducible action.

\begin{lemma}\label{lem:irreducible-reduction}
Let $K$ be a solvable $p'$-group, let $0\ne V$ be an $\F_p K$-module, and let $\alpha$ be a factor set on $K$.  Then there are a solvable $p'$-group $L$, a nonzero faithful irreducible $\F_p L$-module $X$, and a factor set $\gamma$ on $L$ such that
\[
 Q_\alpha(K,V)\ge Q_\gamma(L,X).
\]
\end{lemma}

\begin{proof}
We argue by induction on $|K|$. Choose an irreducible $K$-submodule $W$ of $V$. Since $W$ is $K$-invariant, each $K$-orbit in $W$ is also an orbit in $V$, with the same stabilizer and the same restricted factor set. Hence the terms indexed by $W/K$ form a subsum of $Q_\alpha(K,V)$, and
\[
 Q_\alpha(K,V)\ge Q_\alpha(K,W).
\]

Set $C=C_K(W)$.  If $C=1$, then $W$ is already a faithful irreducible $K$-module and we take $(L,X,\gamma)=(K,W,\alpha)$.

Assume $C\ne1$. We decompose the twisted stabilizer algebras over the normal subgroup $C$. Since $C$ acts trivially on $W$, we have $C\le K_w$ for every $w\in W$. Set
\[
 A=\C^\alpha[K],\qquad B=\C^{\alpha|_C}[C].
\]
The algebra $B$ is semisimple.  Let $\mathcal E$ be its set of primitive central idempotents.  Conjugation by homogeneous units of $A$ permutes $\mathcal E$; for $e\in\mathcal E$ let $K_e$ be the stabilizer of $e$ under this action.  Since $C$ acts by inner multiplication on $B$, it fixes every central idempotent, so $C\le K_e$.

Set $A_e=e\C^\alpha[K_e]e$ and $B_e=eBe$. The algebra $A_e$
is graded by $K_e/C$, with identity component
$B_e\cong M_m(\C)$ for some positive integer $m$. Choose a unit
$u_x$ in each homogeneous component, with $u_1=e$. Conjugation
by $u_x$ induces an automorphism of $B_e$, so there is
$b_x\in B_e^\times$ inducing the same automorphism. We may take
$b_1=e$. Then $v_x=b_x^{-1}u_x$ centralizes $B_e$, and the
centralizer of $B_e$ in its $x$-component is the one-dimensional
space $\C v_x$. Consequently
\[
 v_xv_y=\beta_e(x,y)v_{xy}
 \qquad(x,y\in K_e/C)
\]
for nonzero complex numbers $\beta_e(x,y)$. Associativity makes
$\beta_e$ a factor set, and multiplication gives an isomorphism
\[
 A_e\cong B_e\otimes_{\C}\C^{\beta_e}[K_e/C].
\]
For every $C\le J\le K_e$, the same units $v_x$, now with
$x\in J/C$, give the corresponding isomorphism for
$e\C^{\alpha|_J}[J]e$. Thus one factor set works for every such
subgroup. For a finite-dimensional semisimple algebra $\mathcal A$,
let $k(\mathcal A)$ denote its number of simple modules up to
isomorphism. We obtain
\begin{equation}\label{eq:corner-local-expanded}
 k\bigl(e\C^{\alpha|_J}[J]e\bigr)
 =k_{\beta_e|_{J/C}}(J/C),
\end{equation}
where the factor set on $J/C$ is the restriction of $\beta_e$.

Fix $w\in W$ and set
\[
 A_w=\C^{\alpha|_{K_w}}[K_w].
\]
Because $C\lhd K_w$, twisted Clifford theory decomposes the simple $A_w$-modules according to the $K_w$-orbits on the primitive central idempotents of $B$:
\begin{equation}\label{eq:expanded-clifford-sum}
 k_{\alpha|_{K_w}}(K_w)
 =\sum_{e\in\mathcal E/K_w}k(eA_we).
\end{equation}
For a fixed $e$, only the homogeneous components belonging to $K_e\cap K_w$ survive in the corner.  Applying \eqref{eq:corner-local-expanded} with $J=K_e\cap K_w$ gives
\[
 k(eA_we)
 =k_{\beta_e|_{(K_e\cap K_w)/C}}
   ((K_e\cap K_w)/C).
\]
Because $C$ acts trivially on $W$,
\[
 (K_e\cap K_w)/C=(K_e/C)_w.
\]
Thus every summand in \eqref{eq:expanded-clifford-sum} is a stabilizer term for the action of $K_e/C$ on $W$. Grouping these terms by the $K$-orbits on $W\times\mathcal E$, first according to the orbit of $e$ and then according to the $K_e$-orbit of $w$, gives
\[
 (W\times\mathcal E)/K
 \simeq
 \coprod_{e\in\mathcal E/K}W/K_e.
\]
Consequently
\[
 Q_\alpha(K,W)
 =\sum_{e\in\mathcal E/K}Q_{\beta_e}(K_e/C,W).
\]
Choose $e\in\mathcal E$. Since every summand is nonnegative,
\[
 Q_\alpha(K,V)\ge Q_\alpha(K,W)
 \ge Q_{\beta_e}(K_e/C,W).
\]
Now $C\ne1$ and $C\le K_e$, so
\[
 |K_e/C|\le |K/C|<|K|.
\]
The group $K_e/C$ is solvable of $p'$-order. The induction hypothesis applied to $(K_e/C,W,\beta_e)$ yields a faithful irreducible section $(L,X,\gamma)$ with
\[
 Q_{\beta_e}(K_e/C,W)\ge Q_\gamma(L,X).
\]
This proves the lemma.
\end{proof}

\section{Projective characters and support estimates}\label{sec:projective-preliminaries}
We collect the character and support estimates needed in the
semilinear and scalar cases. Throughout, the factor sets on
stabilizers are restrictions of one factor set on the acting group.

\subsection{Alternating bicharacters}
A factor set $\alpha$ on a finite abelian group $L$ determines the
alternating commutator bicharacter
$\beta(x,y)=\alpha(x,y)/\alpha(y,x)$. We write
\[
 \rad\beta=\{x\in L:\beta(x,y)=1\text{ for all }y\in L\}.
\]
For $M\le L$, its orthogonal subgroup is
$M^\perp=\{x\in L:\beta(x,m)=1\text{ for all }m\in M\}$.
The form is \emph{nondegenerate} if $\rad\beta=1$, and $M$ is
\emph{isotropic} if $\beta(M,M)=1$. An endomorphism $T$ of $L$
is \emph{self-adjoint} for $\beta$ if
$\beta(Tx,y)=\beta(x,Ty)$ for all $x,y\in L$.
An automorphism $g$ is an isometry if
$\beta(gx,gy)=\beta(x,y)$; invariance under a group means that
all its induced automorphisms are isometries. Powers of a
bicharacter are taken pointwise.

For a prime $\ell$ and a positive integer $m$, write $v_\ell(m)$
for its $\ell$-adic valuation, $m_\ell=\ell^{v_\ell(m)}$, and
$m_{\ell'}=m/m_\ell$. For a finite abelian group $L$, let $L_\ell$
be its Sylow $\ell$-subgroup and $L_{\ell'}$ its Hall
$\ell'$-subgroup. We also write $L_o=L_{2'}$ for its odd-order
Hall subgroup. The notation $C_m$ denotes a cyclic group of order $m$.

\begin{lemma}\label{lem:twistedabelian}
Let $L$ be finite abelian and let $\beta$ be the commutator bicharacter of a factor set on $L$.  Then the number of irreducible projective characters belonging to the factor set is $|\rad\beta|$.
\end{lemma}

\begin{proof}
The center of the twisted group algebra has dimension $|\rad\beta|$.  Since the algebra is semisimple over $\C$, this dimension is the number of its simple components.
\end{proof}

\begin{lemma}\label{lem:cyclic-index-radical}
Let $L$ be a finite abelian group, let $\beta$ be an alternating
bicharacter on $L$, and let $M\le L$ with $L/M$ cyclic.
Set $R=\rad\beta$ and $R_0=R\cap M$. Then
\begin{equation*}
 |R|\,|\rad(\beta|_M)|=[L:M]|R_0|^2.
\end{equation*}
\end{lemma}
\begin{proof}
The induced form on $L/R$ is nondegenerate. The subgroup $MR/R$
has cyclic quotient, so its orthogonal subgroup is cyclic and hence
isotropic. It follows that $(MR/R)^\perp\le MR/R$.
Let $e=[R:R_0]$ and $d=[L:M]$. The preimage $M^\perp$ in $L$
therefore lies in $MR$ and has order
\[
 |M^\perp|=|R|[L:MR]=|R|d/e=d|R_0|.
\]
Moreover $R\le M^\perp$, and its image in $MR/M$ is all of
$MR/M$. Consequently
\[
 [M^\perp:M^\perp\cap M]=e.
\]
Since $M^\perp\cap M=\rad(\beta|_M)$, the assertion follows.
\end{proof}

\subsection{Scalar orbits and adjacent supports}\label{subsec:general-support}
The following elementary orbit estimate will be used repeatedly.

\begin{lemma}\label{lem:binaryinterpolation}
Suppose that a finite group $G$ acts on finite sets $X$ and $Y$, and that
\[
 \pi:X\longrightarrow Y
\]
is a $G$-equivariant surjection.  Then $|X/G|\ge |Y/G|$.  If every fiber of $\pi$ has at least $r$ elements, then
\[
 |X/G|\ge \frac{r|Y|}{|G|}.
\]
More generally, if $Y^0\subseteq Y$ is $G$-invariant, then the same two conclusions hold after restricting $\pi$ to the complements of $Y^0$ and $\pi^{-1}(Y^0)$.
\end{lemma}

\begin{proof}
An equivariant surjection induces a surjection on orbit sets.  If every fiber has at least $r$ elements, then $|X|\ge r|Y|$, while every $G$-orbit on $X$ has size at most $|G|$.  Hence $|X/G|\ge |X|/|G|\ge r|Y|/|G|$.  The last assertion follows by restriction to the indicated invariant complements.
\end{proof}

Let $q=p^d$, where $p$ is odd and $d\ge1$. The semilinear group
$\GammaL_1(q)=\F_q^*\rtimes\operatorname{Gal}(\F_q/\F_p)$
consists of the maps $x\mapsto a x^{p^j}$, with $a\in\F_q^*$
and $0\le j<d$. Let $K\le\GammaL_1(q)\wr S_t$ be solvable
and act on $V=\F_q^t$ by semilinear maps in the coordinates
and permutations of the coordinates. Its \emph{coordinate image}
$P$ is the induced permutation group on $\Omega=\{1,\ldots,t\}$;
we assume that $P$ is transitive. Set
\[
 D=K\cap(\F_q^*)^t.
\]
Its coordinate images are the same cyclic group $A$. Set
$a=|A|$, $c=(q-1)/a$, and let
\[
 C=\ker(K/D\longrightarrow P)\le(\mathbb Z/d\mathbb Z)^t,
 \qquad h=|C|.
\]
The entries of $C$ specify powers of $x\mapsto x^p$; the extension
$K/D$ need not split. Fix a factor set $\alpha$ on $K$ and let
$\beta$ be its $K$-invariant commutator bicharacter on $D$.
Write $\Sigma_d(p)=1+p+\cdots+p^{d-1}$.

For a vector $v=(v_1,\ldots,v_t)$, its support is
$\supp(v)=\{i:v_i\ne0\}$. For $S\subseteq\Omega$, write
$S^c=\Omega\setminus S$, and let $\pi_S$ be the projection onto
the coordinates in $S$. For a group $A$, the notation $A^S$
denotes both the product on the coordinates in $S$ and its embedded
copy in $A^\Omega$ with identity entries outside $S$.
A subgroup is \emph{supported on} $S$ if it lies in this embedded
copy. It is \emph{subdirect} in $A^\Omega$ if every coordinate
projection is onto $A$. These conventions apply to any ambient
coordinate set; complements in a product indexed by $\Lambda$
are taken relative to $\Lambda$. For coordinate modules, $e_i$
denotes the standard coordinate vector, $\mathbf1$ the all-one
vector, and $\Delta(A)$ the subgroup of constant tuples.
The set $2^\Omega$ is the set of all subsets of $\Omega$.
An $A$-torsor is a nonempty set with a free transitive $A$-action.

For $S\subseteq\Omega$, let $P_S$ be its setwise stabilizer in $P$
and let $[S]$ denote its $P$-orbit. The notation $Q_\alpha^{[S]}(K,V)$
denotes the contribution to $Q_\alpha(K,V)$ from vectors whose
supports belong to $[S]$.

\begin{lemma}\label{lem:general-support-sum}
For $S\subseteq\Omega$, set
\[
 a_S=[A^S:\pi_S(D)],\qquad L_S=D\cap A^{S^c},\qquad
 R_S=\rad(\beta|_{L_S}).
\]
Then
\[
 Q_\alpha^{[S]}(K,V)\ge
 \frac{c^{|S|}a_S|R_S|}{h|P_S|}.
\]
Consequently,
\begin{equation}\label{eq:general-support-sum}
 Q_\alpha(K,V)\ge
 \frac1{h|P|}\sum_{S\subseteq\Omega}c^{|S|}a_S|R_S|.
\end{equation}
\end{lemma}
\begin{proof}
Let $X_S$ be the set of vectors with support exactly $S$.
The nonzero entries form a torsor for $(\F_q^*)^S$, so the
number of $D$-orbits on $X_S$ is $c^{|S|}a_S$. For $v\in X_S$,
the stabilizer in $D$ is $D_v=L_S$. By
Lemma~\ref{lem:twistedabelian}, the algebra
$\C^{\alpha|_{D_v}}[D_v]$ has $|R_S|$ primitive central idempotents.

Consider pairs $(v,e)$, where $v\in X_S$ and $e$ is one of these
idempotents, with the action induced by homogeneous conjugation.
The group $D_v$ fixes the central idempotents of its own twisted
algebra. Hence, after taking $D$-orbits of the pairs, there are
exactly $|R_S|$ elements above each scalar orbit of $v$.
The resulting set has $c^{|S|}a_S|R_S|$ elements. The inverse
image of $P_S$ in $K/D$, of order $h|P_S|$, acts on this set.

Twisted Clifford theory gives at least one irreducible projective
character of $K_v$ above each orbit of idempotents under $K_v$.
Thus distinct orbits of pairs give distinct contributions to
$Q_\alpha^{[S]}(K,V)$. Lemma~\ref{lem:binaryinterpolation} gives
the first inequality. The weights $c^{|S|}a_S|R_S|$ are constant
on $P$-orbits of supports. Summing over those orbits and using
$|S^P|=|P|/|P_S|$ proves \eqref{eq:general-support-sum}.
The argument depends only on the quotient action of $K/D$ and does not require a complement to $D$.
\end{proof}

\begin{proposition}\label{prop:v27-adjacent-radical}
In this notation,
\begin{equation}\label{eq:v27-adjacent}
 Q_\alpha(K,V)\ge
 \frac{2(c+1)^{t-1}}{h|P|}\sqrt{q-1}.
\end{equation}
If the product of the coordinate subgroups of $A$ of order $m$
lies in $\rad(\beta|_D)$, then the stronger bound is
\begin{equation}\label{eq:v27-hybrid}
 Q_\alpha(K,V)\ge
 \frac{2(c+m)^{t-1}}{h|P|}\sqrt{q-1}.
\end{equation}
In particular, either
\[
 t+1\ge2\sqrt{p-1}
 \quad\hbox{or}\quad
 (c+1)^{2t-2}\Sigma_d(p)\ge h^2|P|^2
\]
is sufficient for the desired bound.
\end{proposition}
\begin{proof}
For $S\subseteq\Omega=\{1,\ldots,t\}$ set
\[
 a_S=[A^S:\pi_S(D)],\qquad
 L_S=D\cap A^{S^c},\qquad R_S=\rad(\beta|_{L_S}).
\]
Lemma~\ref{lem:general-support-sum} gives
\[
 Q_\alpha(K,V)\ge\frac1{h|P|}
       \sum_{S\subseteq\Omega}c^{|S|}a_S|R_S|.
\]
Here the action is taken through the quotient $K/D$ itself.
For $i\notin S$ and $T=S\cup\{i\}$, the quotient $L_S/L_T$
is the cyclic image of the $i$th coordinate projection. If its
order is $d_S$, then
\[
 a_T=\frac{a\,a_S}{d_S},\qquad
 |R_S||R_T|=d_S|R_S\cap L_T|^2,
\]
where the second identity is Lemma~\ref{lem:cyclic-index-radical}.
Since $ca=q-1$, pairing the two support weights and applying the
arithmetic--geometric mean inequality gives
\[
 Q_\alpha(K,V)\ge\frac{2\sqrt{q-1}}{h|P|}
 \sum_{S\subseteq\Omega\setminus\{i\}}
 c^{|S|}a_S|R_S\cap L_T|.
\]
Without further assumptions the last two factors are at least one.
Under the radical hypothesis they are at least
$m^{t-1-|S|}$, since the supported coordinate product outside $T$
lies in $R_S\cap L_T$. Summing proves both assertions. The final
criterion follows from $q-1=(p-1)\Sigma_d(p)$ and the $t+1$
support cardinalities.
\end{proof}

\subsection{Powers of radicals}
For an abelian group written additively, $dL$ denotes the image of
multiplication by the positive integer $d$ on $L$.

\begin{lemma}\label{lem:v26-powered-cyclic}
Let $L$ be a finite abelian group with an alternating bicharacter
$\gamma$, and let $M\le L$ have cyclic quotient of order $a$.
Set $R=\rad\gamma$, $R_0=R\cap M$, and
$R_M=\rad(\gamma|_M)$. For every positive integer $d$,
\[
 |dR|\,|dR_M|\ge \frac{a}{d^2}|dR_0|^2.
\]
\end{lemma}
\begin{proof}
The proof of Lemma~\ref{lem:cyclic-index-radical} shows that
$R/R_0$ and $R_M/R_0$ are cyclic, of orders $e$ and $a/e$,
respectively, where $e=[R:R_0]$. Indeed,
$R_M/R_0\cong M^\perp/R$, which is cyclic in the nondegenerate
quotient $L/R$. The image of $dR$ in $R/R_0$ has order
$e/\gcd(e,d)$, and its kernel contains $dR_0$. The analogous
statement holds for $R_M$. Hence
\[
 |dR|\,|dR_M|\ge
 \frac{a|dR_0|^2}{\gcd(e,d)\gcd(a/e,d)}
 \ge\frac{a}{d^2}|dR_0|^2.
\]
\end{proof}

\begin{lemma}\label{lem:v26-powered-sum}
Let $B$ be cyclic of order $n$, let $E\le B^b$ be subdirect, and
let $\gamma$ be an alternating bicharacter on $E$. For
$S\subseteq\{1,\ldots,b\}$, set
\[
 a_S=[B^S:\pi_S(E)],\qquad
 E_S=E\cap B^{S^c},\qquad R_S=\rad(\gamma|_{E_S}).
\]
Then, for every positive integer $d$,
\[
 \sum_S a_S|dR_S|\ge
 \max\left\{\frac{2^b}{d},\,
       \frac{2(d+1)^{b-1}}{d^{b-1/2}}\right\}\sqrt n.
\]
\end{lemma}
\begin{proof}
Fix a coordinate $i$ and pair $S$ avoiding $i$ with
$T=S\cup\{i\}$. If $a=[E_S:E_T]$, then
$a_T=na_S/a$. Lemma~\ref{lem:v26-powered-cyclic} gives
\[
 (a_S|dR_S|)(a_T|dR_T|)\ge n/d^2.
\]
The arithmetic--geometric mean inequality, summed over the
$2^{b-1}$ pairs, proves the first bound.

The group $R_S\le B^{S^c}$ has at most $b-|S|$ generators, so
$|dR_S|\ge |R_S|/d^{b-|S|}$. To estimate the weighted sum,
pair $S$ avoiding $i$ with $T=S\cup\{i\}$. The cyclic-index
identity gives
\[
 (d^{|S|}a_S|R_S|)(d^{|T|}a_T|R_T|)
 =d^{2|S|+1}n a_S^2|R_S\cap E_T|^2
 \ge d^{2|S|+1}n.
\]
The arithmetic--geometric mean inequality, summed over these
pairs, therefore gives
\[
 \sum_S d^{|S|}a_S|R_S|\ge2(d+1)^{b-1}\sqrt{dn}.
\]
Multiplication by $d^{-b}$ proves the second bound.
\end{proof}

\subsection{Scalar subdirect subgroups and duality}\label{subsec:scalar-duality}
For the remainder of this section, specialize to a scalar monomial
action $K\le\F_p^*\wr S_t$ with transitive coordinate image $P$
and full common scalar image. Thus $D=K\cap(\F_p^*)^t$ is subdirect
in $(\F_p^*)^t$, and the factor set on $K$ restricts to every
scalar stabilizer considered below.

Set $n=p-1$ and identify $A=C_n$ additively with $\mathbb Z/n\mathbb Z$.
The perfect pairing on $A^t$ is
$\langle x,y\rangle=\exp(2\pi\mathrm{i}\sum_{j=1}^t x_jy_j/n)$.
Here $D^\perp=\{y\in A^t:\langle x,y\rangle=1\text{ for all }x\in D\}$
denotes the annihilator for this pairing, rather than an orthogonal
subgroup for the commutator bicharacter. For $S\subseteq\Omega$ write
\[
 D_S=\pi_S(D),\qquad a_S=[A^S:D_S],\qquad L_S=D\cap A^{S^c}.
\]
Let
\[
 H=D^\perp\le A^t,
 \qquad q=|H|=[A^t:D],
\]
under the standard perfect pairing of $A^t$ with itself.

\begin{lemma}\label{lem:dual}
For every $S\subseteq\Omega$,
\[
 a_S=|H\cap A^S|,
 \qquad [A^{S^c}:L_S]=q/a_S.
\]
Moreover $H$ has no nonzero element supported on one coordinate.
\end{lemma}

\begin{proof}
The annihilator of $D_S$ in the dual of $A^S$ is $H\cap A^S$.  This gives the first equality.  Since $|D|=|D_S||L_S|$, the second follows.  A weight-one element of $H$ would annihilate the projection of $D$ on one coordinate, contrary to subdirectness.
\end{proof}

For a vector $v=(v_1,\ldots,v_t)$ set
\[
 \supp(v)=\{i:v_i\ne0\}.
\]
The block kernel preserves the support and the top moves it in the natural way.  In particular
\[
 n(K,V)\ge n(P,2^\Omega).
\]
This elementary lower bound will be used repeatedly for the small residues.

\subsection{Projective interpolation}\label{subsec:scalar-interpolation}
Let $S\subseteq\Omega$.  The restriction of the factor set to the abelian group $L_S$ has an alternating commutator bicharacter $\beta_S$.  Set
\[
 r_S=|\rad(\beta_S)|.
\]

Let $P_S$ be the setwise stabilizer of $S$ in $P$.

\begin{lemma}\label{lem:interpolation}
The contribution to $Q_\alpha(K,V)$ from vectors whose supports lie
in the $P$-orbit of $S$ is at least
\[
 \frac{a_Sr_S}{|P_S|}.
\]
\end{lemma}

\begin{proof}
Let $X_S$ be the set of vectors with support exactly $S$.  In the scalar situation each nonzero coordinate is a torsor for $A=C_n$, and hence $X_S$ is an $A^S$-torsor.  The image $D_S$ of $D$ on the coordinates in $S$ acts freely on $X_S$.  Therefore the number of $D$-orbits on $X_S$ is
\[
 [A^S:D_S]=a_S.
\]
Write $\mathcal O_S=X_S/D$.  The setwise stabilizer $P_S$ permutes these $a_S$ scalar orbits.

Choose a $P_S$-orbit on $\mathcal O_S$ and let $y\in\mathcal O_S$ represent it.  Choose $v\in X_S$ lying in the scalar orbit $y$.  The subgroup of $D$ acting trivially on every nonzero coordinate of $v$ is precisely
\[
 L_S=D\cap A^{S^c}.
\]
Thus $L_S\le K_v$.  The restriction of the factor set to $L_S$ has commutator bicharacter $\beta_S$, and Lemma~\ref{lem:twistedabelian} says that the corresponding twisted algebra has exactly $r_S$ simple components.

The group $(P_S)_y$ can permute these components.  A single orbit of this permutation action has size at most $|(P_S)_y|$, so twisted Clifford theory gives at least
\[
 \frac{r_S}{|(P_S)_y|}
\]
projective constituents above the $P_S$-orbit of $y$. The scalar
orbits have already been formed, and the remaining action is that
of $(P_S)_y$.

Summing over $y\in\mathcal O_S/P_S$ gives
\[
 \sum_{y\in\mathcal O_S/P_S}
 \frac{r_S}{|(P_S)_y|}
 =\frac{r_S}{|P_S|}
 \sum_{y\in\mathcal O_S/P_S}|y^{P_S}|.
\]
The $P_S$-orbits partition the $a_S$ elements of $\mathcal O_S$, so the last sum is $a_S$.  Hence the contribution from support $S$ is at least
\[
 \frac{a_Sr_S}{|P_S|}.
\]
\end{proof}

The following odd-rank radical estimate will also be used.

\begin{lemma}\label{lem:oddcyclic}
Let $A=C_n$, let $m$ be odd, and let $L\le A^m$.  For every alternating bicharacter $\beta$ on $L$,
\[
 |\rad\beta|\ge \frac{n}{\gcd(n,[A^m:L])}.
\]
\end{lemma}

\begin{proof}
It is enough to work on each Sylow subgroup of $A$.  Let $A_\ell=C_{\ell^e}$ and suppose that $L_\ell$ has index $\ell^c$ in $A_\ell^m$.  Write
\[
 L_\ell\cong C_{\ell^{\lambda_1}}\times\cdots\times C_{\ell^{\lambda_m}},
 \qquad \lambda_1\ge\cdots\ge\lambda_m.
\]
Let $R=\rad(\beta|_{L_\ell})$.  The invariant factors of $L_\ell/R$ occur in equal pairs.  If their exponents, padded with zeros to length $m$, are
\[
 \mu_1\ge\cdots\ge\mu_m,
\]
then $\mu_{2i-1}=\mu_{2i}$ and, since $L_\ell/R$ is a quotient of $L_\ell$, the quotient invariant factors satisfy $\mu_i\le\lambda_i$.  Hence
\[
 v_\ell(|L_\ell/R|)
 =2\sum_{i=1}^{(m-1)/2}\mu_{2i}
 \le 2\sum_{i=1}^{(m-1)/2}\lambda_{2i},
\]
and therefore
\[
 v_\ell(|R|)
 \ge \lambda_1-\lambda_2+\cdots+\lambda_m.
\]
Since $c=me-\sum_i\lambda_i$ and every $\lambda_{2i}\le e$, the last expression is at least $e-c$; it is also nonnegative.  Thus
\[
 v_\ell(|\rad\beta|)\ge \max\{0,e-c\}.
\]
Multiplication over the primes dividing $n$ gives the assertion.
\end{proof}

If $t-|S|$ is odd, Lemmas~\ref{lem:dual} and \ref{lem:oddcyclic} give
\[
 r_S\ge \frac{n}{\gcd(n,q/a_S)}\ge\frac{na_S}{q}.
\]
Together with Lemma~\ref{lem:interpolation}, this gives
\begin{equation}\label{eq:localsupport}
 Q_\alpha^{[S]}(K,V)\ge \frac{na_S^2}{q|P_S|}.
\end{equation}

\subsection{The dual-code energy}\label{subsec:scalar-energy}
For $x,y\in H$ let
\[
 z(x,y)=|\{i:x_i=y_i=0\}|,
\]
and define
\[
 E(H)=\sum_{\substack{x,y\in H\\ z(x,y)>0}}2^{z(x,y)-1}.
\]

\begin{lemma}\label{lem:energy}
We have
\[
 \sum_{\substack{S\subseteq\Omega\\ t-|S|\text{ odd}}}a_S^2=E(H).
\]
\end{lemma}

\begin{proof}
The number $a_S^2$ counts ordered pairs $(x,y)\in H^2$ whose supports are contained in $S$.  If $Z$ is the common zero set of $(x,y)$ and $|Z|=z>0$, then there are $2^{z-1}$ sets $S$ containing $\Omega\setminus Z$ for which $t-|S|$ is odd.  If $z=0$ there are none.  Summation gives the identity.
\end{proof}

Full-support $D$-orbits form a torsor $T$ for $Q=A^t/D$.  They need not form the linear $P$-module $Q$.  Nevertheless every $P$-orbit on $T$ has size at most $|P|$, so this part contributes at least $q/|P|$.  Combining this with \eqref{eq:localsupport} gives

\begin{proposition}\label{prop:master}
In the scalar-subdirect case,
\[
 Q_\alpha(K,V)\ge
 \frac1{|P|}\left(q+\frac{n}{q}E(H)\right).
\]
\end{proposition}

\begin{proof}
The full-support term gives $q/|P|$.  For one representative $S$ from each $P$-orbit of subsets with odd complement, \eqref{eq:localsupport} gives
\[
 \frac{na_S^2}{q|P_S|}
 =\frac{n}{q|P|}|S^P|a_S^2.
\]
Summing and using Lemma~\ref{lem:energy} proves the assertion.
\end{proof}

Although $T$ is a torsor rather than a linear $P$-module, its action can be described after choosing an origin. Identify the underlying set with $Q$.  The $P$-action has the form
\[
 x^g=gx+\tau(g)
\]
for a cocycle $\tau\in Z^1(P,Q)$.  Hence
\begin{equation}\label{eq:torsorfixed}
 |C_T(g)|=
 \begin{cases}
 |C_Q(g)|,&\tau(g)\in(g-1)Q,\\
 0,&\tau(g)\notin(g-1)Q.
 \end{cases}
\end{equation}
In particular one cannot replace $n(P,T)$ by $n(P,Q)$ without proving that the cocycle is trivial.  If $(|g|,|Q|)=1$, then $H^1(\langle g\rangle,Q)=0$, and the first line of \eqref{eq:torsorfixed} applies.

\section{Local actions}\label{sec:local-actions}
For an imprimitive irreducible action, choose a maximal system of
imprimitivity. Its local action is faithful and primitive. We treat the
nonsemilinear and semilinear local possibilities separately.

\subsection{Primitive local actions}\label{sec:v27-local}
We make the passage to a local primitive action explicit. Throughout
this subsection $G$ is a solvable $p'$-group acting faithfully and
irreducibly on a finite $\F_p$-space $V$, and $\alpha$ is a factor set
on $G$.

\subsubsection{The primitive local model}
\begin{lemma}\label{lem:v27-local-model}
Suppose that $V$ is imprimitive. Choose a decomposition
\[
 V=W_1\oplus\cdots\oplus W_t,\qquad t\ge2,
\]
permuted by $G$, with $t$ as large as possible. Let $J=N_G(W_1)$,
let $N=C_J(W_1)$, and let $H=J/N$ in its action on $W=W_1$.
Then $H$ is a faithful irreducible primitive solvable $p'$-linear
 group. If $P$ is the permutation image on the $W_i$, then $P$ is
transitive and the action of $G$ embeds in $H\wr P$ on $W^t$.
If $s=n(H,W)$, then
\begin{equation}\label{eq:v27-colors}
 Q_\alpha(G,V)\ge n(G,V)\ge
 \binom{t+s-1}{s-1}\ge\binom{s+1}{2}.
\end{equation}
\end{lemma}
\begin{proof}
An orbit of $G$ on the summands gives an invariant direct sum, so
irreducibility makes $P$ transitive. A nonzero proper $J$-invariant
subspace of $W_1$ would, by taking its conjugates in all the $W_i$,
give a nonzero proper $G$-invariant subspace of $V$. Hence $H$ is
irreducible. An imprimitivity decomposition for $H$ would similarly
refine the chosen decomposition of $V$, contrary to maximality of
$t$. Faithfulness follows from the definition of $N$.

Choose elements of $G$ identifying $W_1$ with each $W_i$.
For every $g\in G$, its maps between the identified summands belong
to $H$; these maps and its permutation in $P$ give the asserted
faithful wreath embedding. Label a coordinate by its $H$-orbit in
$W$. The resulting map onto the $s$-colorings of the $t$ coordinates
is equivariant. Distinct color multiplicities cannot fuse, and all
multiplicities occur. There are $\binom{t+s-1}{s-1}$ such
multiplicities. Each vector orbit contributes at least one simple
module of its stabilizer algebra. This proves the inequalities.
\end{proof}

The inequality in \eqref{eq:v27-colors} is also the ordinary orbit
estimate in \cite[Lemma~3.2]{Maroti}. Its use here does not transfer a
factor set to a local projection.

\begin{lemma}\label{lem:v27-small-primes}
Let a finite group $G$ permute transitively $t\ge2$ nonzero
summands of an $\F_p$-space $V$, and let $\alpha$ be a factor set
on $G$. If $p=3$ or $5$, then
$Q_\alpha(G,V)\ge2\sqrt{p-1}$. No irreducibility or coprimeness
assumption is needed.
\end{lemma}
\begin{proof}
The $t+1$ possible numbers of nonzero summands suffice for $p=3$,
and for $p=5$ when $t\ge3$. Suppose $p=5$ and $t=2$, and set
$|W_1|=5^d$. The sets with zero, one, and two nonzero summands are
invariant. If the zero vector contributes at least two, their total
contribution is at least four. Otherwise $k_\alpha(G)=1$, so $|G|$
is a square. If the one-summand set also contributed one, it would
be one orbit with a twisted stabilizer algebra having one simple
module. Its stabilizer order would be a square. Its size
$2(5^d-1)$ would then be a square, which is impossible modulo five,
where it is congruent to three. Thus the total is at least four.
\end{proof}

\begin{theorem}\label{thm:v27-nonsemilinear-local}
In Lemma~\ref{lem:v27-local-model}, suppose that
$d=\dim_{\F_p}W\ge3$ and that the action of $H$ on $W$ is not
permutation-isomorphic to a subgroup of $\GammaL_1(p^d)$. Then
\[
 Q_\alpha(G,V)\ge2\sqrt{p-1}.
\]
This conclusion holds for every number of summands and every
factor set on $G$.
\end{theorem}
\begin{proof}
By \cite[Theorem~2.5]{YouYang},
\[
 s>\frac{p^{d/2}}{12d}+1.
\]
For $p\ge3$, the expression $p^{d/2}/d$ increases with integer
$d\ge3$. Thus \eqref{eq:v27-colors} gives
\[
 Q_\alpha(G,V)>\frac{p^d}{288d^2}\ge\frac{p^3}{2592}.
\]
For $p\ge31$ this is greater than $2\sqrt{p-1}$: the exact
comparison at $31$ is $31^6>4\cdot2592^2\cdot30$, and
$p^6/(p-1)$ increases thereafter. For $p=19,23,29$, the orbit
estimate gives respectively $s\ge4,5,6$. The resulting bounds
$10,15,21$ suffice.

Lemma~\ref{lem:v27-small-primes} covers $p=3,5$. If $d\ge4$
and $p=7,11,13,17$, the same orbit estimate, now using
$p^{d/2}/(12d)\ge p^2/48$, gives respectively
$s\ge3,4,5,8$. Their two-summand color counts suffice as well.

It remains that $d=3$ and $p\in\{7,11,13,17\}$. The primitive
structure theorem \cite[Theorem~2.2]{YouYang} gives $e=3$,
$3\mid p-1$, and
\[
 |H|\mid 9\cdot24(p-1).
\]
If $e=1$, the same structure theorem in dimension three gives
an irreducible cyclic scalar subgroup of degree three, and hence a
semilinear normalizer; the alternative that this scalar subgroup is
contained in $\F_p^*$ makes the whole group scalar and is not
irreducible in degree three. Thus $e>1$ and $e\mid3$, so $e=3$.
The cyclic subgroup $U$ in that theorem has order dividing $p-1$.
Its central product with the extraspecial group has order $9|U|$,
and the quotient of $H$ by this central product embeds in
$\Sp(2,3)$.
Thus only $p=7,13$ occur. At $p=7$, the number $342=7^3-1$ does
not divide $1296$, so $H$ is not transitive on $W\setminus\{0\}$.
Hence $s\ge3$ and the color count is at least six.

At $p=13$, every nonzero orbit length divides $2592$, and their
sum is $2196$. A divisor of $2592$ not exceeding $2196$ is at most
$1296$; unless it is $1296$, it is at most $864$. Two such divisors
cannot sum to $2196$: if both are $1296$ their sum is too large,
and otherwise it is at most $2160$. There are therefore at least
three nonzero orbits, giving $s\ge4$ and a color count of at least
ten. This finishes the proof.
\end{proof}

The exact one-summand character identity also explains
why the local action cannot be used as a projective induction step
without further justification. Retain $J,N,H,W$ from
Lemma~\ref{lem:v27-local-model}. Let $\mathcal E$ be the primitive
central idempotents of $\C^{\alpha|_N}[N]$, and let $J_e$ be the
stabilizer of $e$ under homogeneous conjugation. The corner
construction used in Lemma~\ref{lem:irreducible-reduction} gives one
factor set $\gamma_e$ on $J_e/N$, compatible with all its stabilizer
restrictions. If $Q_\alpha^{(1)}$ denotes the contribution of vectors
supported on exactly one summand, then
\[
 Q_\alpha^{(1)}(G,V)=
 \sum_{e\in\mathcal E/J}
 \bigl(Q_{\gamma_e}(J_e/N,W)-k_{\gamma_e}(J_e/N)\bigr).
\]
Indeed, the $G$-orbits on these vectors correspond to the $J$-orbits
on $W\setminus\{0\}$, with the same stabilizers, and the corner
identity applies to that invariant subset. In particular,
\[
 Q_\alpha(G,V)\ge k_\alpha(G)+Q_\alpha^{(1)}(G,V)+(t-1).
\]
The omitted zero terms cannot simply be restored by replacing
$k_\alpha(G)$ with $k_{\alpha|_J}(J)$. The proofs above use ordinary
orbit counts and avoid that inference.

\subsubsection{Two nonsemilinear blocks}
For the two-block case we give a direct argument, avoiding a table of local matrix
orbits. The restriction to a single global factor set is retained.

\begin{lemma}\label{lem:v28-quaternion-unit}
Let $E\cong Q_8$, and let $\alpha$ be a complex factor set on a group
containing $E$. There is a homomorphic choice of homogeneous units
for $E$ in its twisted group algebra. The unit corresponding to the
central involution $z$ is independent of that choice. Every
homogeneous unit normalizing $E$ fixes this unit.

Suppose that a group $K$ contains $E_1\times E_2\cong Q_8^2$ and
permutes its two factors transitively. Then $k_\alpha(K)\ge3$.
If $K$ acts on two nonzero summands, with $E_i$ supported on the
$i$th summand, every stabilizer of a vector supported on exactly
one summand has at least two irreducible projective characters.
\end{lemma}
\begin{proof}
Choose generators $x,y$ of $E$ satisfying
$x^4=1$, $y^2=x^2$, and $yxy^{-1}=x^{-1}$. For homogeneous
lifts $X,Y$, there are nonzero complex numbers $b,c$ with
$Y^2=bX^2$ and $YXY^{-1}=cX^{-1}$. Since $Y$ commutes with
$Y^2$, it commutes with $X^2$, and consequently $X^4=c^2$.
Rescale $X$ so that $c=1$, and then rescale $Y$ so that $b=1$.
The resulting units satisfy the defining relations of $Q_8$.
Two homomorphic choices differ by a linear character of $E$,
which is trivial on $z\in E'$. Thus its lifted unit, denoted
$Z$, is canonical. Conjugation by a normalizing homogeneous unit
gives another such choice, so fixes $Z$.

For the product, the canonical units $Z_1,Z_2$ commute and generate
a four-dimensional commutative subalgebra. Its four nonzero
primitive idempotents are indexed by the signs of $Z_1,Z_2$.
Their three $K$-orbits are the two equal-sign idempotents and the
pair of unequal-sign idempotents. Their orbit sums are three
nonzero orthogonal central idempotents of $\C^\alpha[K]$.
This proves the first lower bound. A one-summand stabilizer
normalizes the quaternion factor on the zero summand, so its
canonical involution supplies two nonzero central idempotents.
\end{proof}

\begin{lemma}\label{lem:v28-quaternion-normal}
Let $H\le\GL(2,p)$ contain a normal subgroup $E\cong Q_8$, and
let $S=H\cap Z(\GL(2,p))$. Suppose that $H/S$ is $A_4$ or
$S_4$, with $ES/S$ its normal Klein four subgroup. If $N\lhd H$,
then either $N\le S$ or $E\le N$.
\end{lemma}
\begin{proof}
Every nontrivial normal subgroup of $A_4$ or $S_4$ contains its
Klein four subgroup. Thus, unless $N\le S$, the subgroup
$N\cap ES$ maps onto $ES/S$. Since $S$ is central,
\[
 [N\cap ES,H]\le N\cap E.
\]
Its image modulo $S$ is $[ES/S,H/S]=ES/S$. No proper subgroup
of $Q_8$ maps onto $Q_8/Z(Q_8)$, so $E\le N$.
\end{proof}

\begin{lemma}\label{lem:v28-quaternion-hall}
Let $H\le\GL(2,p)$ contain a normal $E\cong Q_8$, with
$H/S\in\{A_4,S_4\}$ as in Lemma~\ref{lem:v28-quaternion-normal}.
Let $K\le H\wr S_2$ have transitive coordinate image and let
$J=K\cap H^2$ project onto $H$ in both coordinates. Suppose that
$E^2\le J$. Let $n=n(H,\F_p^2\setminus\{0\})$ and
$F=n(n+1)/2$. If a prime $\ell\ge5$ divides $|H|$, then
\[
 Q_\alpha(K,\F_p^2\oplus\F_p^2)
 \ge \min\{3\ell+2n+F,\ 3+2n+\ell F\}.
\]
\end{lemma}
\begin{proof}
Since $|H:S|$ divides $24$, the Sylow $\ell$-subgroup $R$ of
$H$ is cyclic and central. Write $H=R\times L$, where
$\ell\nmid|L|$, and let $T=K\cap R^2$. This is a normal
Sylow $\ell$-subgroup of $K$, and is subdirect in $R^2$ because
$J$ projects onto $H$. The action of $K$ on $T$ is either the
identity or coordinate interchange. Since $\ell$ is odd,
\[
 T=T_+\times T_-,\qquad
 T_+\le\{(r,r):r\in R\},\quad
 T_-\le\{(r,-r):r\in R\},
\]
using additive notation on $R$. The commutator bicharacter of
$\alpha|_T$ is trivial: both factors are cyclic, and invariance
under interchange makes their pairing equal its inverse.

Suppose that $T_+\ne1$. Then $T$ contains the simultaneous
scalar subgroup $\Delta\cong C_\ell$. It is central in $K$.
For a normalized unit of order $\ell$ above its generator, its
twisted commutator with $K$ is a homomorphism into
$\mu_\ell=\{z\in\C^*:z^\ell=1\}$.
It is trivial on $T$, and hence on $K$, since $K/T$ has order
prime to $\ell$. Thus the $\ell$ idempotents of
$\C[\Delta]$ are central in $\C^\alpha[K]$. Together with
the canonical quaternion units of
Lemma~\ref{lem:v28-quaternion-unit}, they give $3\ell$
nonzero central orbit sums. Consequently $k_\alpha(K)\ge3\ell$.
The $n$ one-summand orbits contribute at least $2n$, and the
$F$ unordered pairs of nonzero local orbit labels each contribute
at least one. This proves the first bound in this case.

Suppose instead that $T_+=1$. Then $T\le T_-$, so its
coordinate sum is zero. Let $\lambda:H\to R$ be projection
along $L$. The sum of the two $R$-components is a homomorphism
$H\wr S_2\to R$; its restriction to $K$ vanishes on $T$ and
therefore on $K$, by coprimeness.

For each nonzero $H$-orbit $O_j$, choose $w_j\in O_j$.
Its stabilizer lies in $L$: otherwise a suitable power of a
stabilizer element would be a nontrivial scalar in $R$ fixing
$w_j$. There is consequently a well-defined function
\[
 \phi_j:O_j\longrightarrow R,\qquad
 \phi_j(r l w_j)=r\quad(r\in R,\ l\in L).
\]
It satisfies $\phi_j(h w)=\lambda(h)+\phi_j(w)$.
On every full-support unordered pair of local labels, the sum of
the two functions is $K$-invariant and takes every value in $R$.
Each of the $F$ profiles therefore contains at least $|R|\ge\ell$
vector orbits. The zero and one-summand contributions are at least
$3$ and $2n$ by Lemma~\ref{lem:v28-quaternion-unit}. This gives
the second bound.
\end{proof}

\begin{theorem}\label{thm:v28-two-nonsemilinear}
In Lemma~\ref{lem:v27-local-model}, suppose that $t=2$,
$\dim_{\F_p}W=2$, and the primitive local group $H$ is not
conjugate to a subgroup of $\GammaL_1(p^2)$. Then, for every
factor set $\alpha$ on $G$,
\[
 Q_\alpha(G,V)\ge2\sqrt{p-1}.
\]
\end{theorem}
\begin{proof}
The local structure follows from the primitive solvable
structure theorem \cite[Theorem~2.2]{YouYang}, either $H$ is
semilinear, or it has a normal extraspecial subgroup of order eight.
In the latter case a dihedral subgroup would have a characteristic
cyclic subgroup of order four. Its two eigenlines, if defined over
$\F_p$, would give imprimitivity; otherwise its centralizer is
$\F_{p^2}^*$ and its normalizer is semilinear. The remaining
case therefore has a normal $E\cong Q_8$. If the induced action
on its three cyclic subgroups of order four has no element of
order three, one of them is normal in $H$, giving the same two
alternatives. Hence, with $S=H\cap Z(\GL(2,p))$,
\[
 H/S\in\{A_4,S_4\},\qquad |H|\mid24(p-1).
\]
Here the scalar centralizer of $E$ follows, for example, because
$1,x,y,xy$ for quaternion generators span $M_2(\F_p)$.

Use the wreath embedding and write $K$ for the image of $G$.
Let $J=K\cap H^2$. With two summands, $J$ is the stabilizer of
either summand, so its two coordinate projections are onto $H$.
Set $N_1=\{h:(h,1)\in J\}$ and
$N_2=\{h:(1,h)\in J\}$. Both are normal in $H$ and are
interchanged by a block-swapping element. The projection of $J$
onto the second coordinate has kernel $N_1$, and hence
$|K|=2|J|=2|H||N_1|$. By
Lemma~\ref{lem:v28-quaternion-normal}, either both kernels are
scalar or $E^2\le J$.

First suppose the kernels are scalar. Then
\[
 |K|\mid48(p-1)^2.
\]
The zero, one-summand, and full-support sets give
\[
 Q_\alpha(K,V)\ge
 2+\left\lceil\frac{(p+1)^2}{48}\right\rceil.
\]
This is at least $2\sqrt{p-1}$ for $p\ge17$, by comparison at
$17$ and monotonicity of the difference of the unrounded expressions.
It is seven at $p=13$. Lemma~\ref{lem:v27-small-primes} covers
$3,5$. At $p=7$, a proper divisor of $1728=48(p-1)^2$ is at
most $864$, so the full-support set has at least three orbits,
giving five in total. If $|K|=1728$, its order is not a sum of
two integer squares, so $k_\alpha(K)\ge3$; the full-support set
has at least two orbits and the one-summand set has at least one.
At $p=11$, a proper divisor of $4800$ is at most $2400$, giving
at least six full-support orbits. If $|K|=4800$, again its odd
$3$-adic valuation gives $k_\alpha(K)\ge3$, while there are at
least three full-support orbits. Thus the total is at least seven.
The assertion about sums of squares follows from the dimension
formula for a semisimple twisted group algebra and the elementary
sum-of-two-squares obstruction modulo three.

Now suppose $E^2\le J$, and let $n$ be the number of nonzero
$H$-orbits. Lemma~\ref{lem:v28-quaternion-unit} gives
\begin{equation}\label{eq:v28-quaternion-baseline}
 Q_\alpha(K,V)\ge3+2n+\frac{n(n+1)}2
              =\frac{(n+2)(n+3)}2.
\end{equation}
Every nonzero local orbit has size at most $24(p-1)$, whence
$p-1\le24n-2$. For $n\ge4$, the right side of
\eqref{eq:v28-quaternion-baseline} is greater than
$2\sqrt{24n-2}$. The squared difference is positive at $n=4$
and increases thereafter.

For $n\le3$, the primes not immediately covered are as follows:
\[
\begin{array}{c|l}
 n&p\\\hline
 1&11,23\\
 2&29,31,41,43,47\\
 3&59,61,67,71
\end{array}
\]
For the first row, transitivity on nonzero vectors requires
$p+1\mid24$, excluding $13,17,19$. For the second, the only
additional prime to exclude is $37$. Two divisors of
$24\cdot36=864$ cannot sum to $37^2-1=1368$: if they are not
both $864$, their sum is at most $864+432=1296$, and if they
are both $864$ their sum is too large.

For each entry choose a prime $\ell\ge5$ dividing $p-1$.
In all entries, $\ell(p+1)>24n$. If $\ell\nmid|H|$, then
$|H|\le24(p-1)/\ell$, contradicting the number $n$ of nonzero
orbits. Hence $\ell\mid|H|$ and
Lemma~\ref{lem:v28-quaternion-hall} applies. Even with $\ell=5$,
its lower bounds are at least $10,22,27$ in the three rows,
respectively. They exceed the required bounds throughout their
respective rows. This proves the theorem.
\end{proof}

\begin{corollary}\label{cor:v28-two-local-complete}
In Lemma~\ref{lem:v27-local-model}, if the maximal imprimitivity
system has two summands, then $Q_\alpha(G,V)\ge2\sqrt{p-1}$.
\end{corollary}
\begin{proof}
For a local action permutation-isomorphic to a semilinear action,
use Theorem~\ref{thm:v27-two-blocks}, transporting the action
and factor set as in Corollary~\ref{cor:v27-global-endpoint}.
Otherwise use Theorem~\ref{thm:v27-nonsemilinear-local} in
local dimension at least three, and
Theorem~\ref{thm:v28-two-nonsemilinear} in dimension two.
Dimension one is semilinear.
\end{proof}

\subsubsection{Several nonsemilinear blocks}\label{sec:v30-quaternion}
Suppose that the primitive local group $H\le\GL(2,p)$ contains
 a normal quaternion subgroup $E\cong Q_8$. Then
\[
 H\le N_{\GL(2,p)}(E),\qquad |H|\mid24(p-1).
\]
Indeed the scalar centralizer of $E$ follows from the basis
$1,x,y,xy$ of $M_2(\F_p)$ for quaternion generators $x,y$.
Conjugation modulo this scalar centralizer embeds the normalizer
in $\Aut(Q_8)$, of order $24$. No list of local matrix orbits is
needed below.

Let $K\le H\wr P$ have transitive coordinate image $P$ on $t$
blocks, and let $n$ be the number of nonzero $H$-orbits on
$W=\F_p^2$. Transporting their labels by the wreath coordinates
gives
\[
 Q_\alpha(K,W^t)\ge\binom{t+n}{t}.
\]
The label zero is included. More generally, every prescribed
multiset of local labels gives a nonempty $K$-invariant set.

For a positive rational number $a$, write $[a]$ for its square class in
$\mathbb Q_{>0}^*/(\mathbb Q_{>0}^*)^2$: two positive rational
numbers have the same square class if their ratio is a rational square.

\begin{lemma}\label{lem:v30-square-profile}
Suppose that a finite $K$-set is partitioned into $B$ nonempty
invariant subsets, one of which has square cardinality and one
of which has nonsquare cardinality. Then its contribution to a
projective stabilizer sum is at least $B+1$.
\end{lemma}
\begin{proof}
An invariant subset with contribution one is one orbit whose
stabilizer has a twisted algebra with one simple component. Its
stabilizer order is a square, so the square class of the subset's
cardinality is that of $|K|$. The two prescribed subsets have
different square classes; at least one contributes two or more.
All others contribute at least one.
\end{proof}

\begin{lemma}\label{lem:q8-smallprime-phase}
Suppose that $H$ is transitive on $W\setminus\{0\}$.
If $p=11$ and $3\le t\le4$, or $p=23$ and $3\le t\le8$,
then, for every factor set $\alpha$ on $K$,
\[
 Q_\alpha(K,W^t)\ge \frac{p-1}{2}+t>2\sqrt{p-1}.
\]
The kernel of $K$ on the blocks may be a proper subdirect product.
\end{lemma}
\begin{proof}
Set $\ell=(p-1)/2$, which is prime in both cases. Transitivity
makes $p^2-1$ divide $|H|$, and $|H|\mid24(p-1)$. Thus
$\ell\mid|H|$, while $\ell\nmid24$. Its Sylow subgroup
$Z\cong C_\ell$ is scalar and central, and
$H=Z\times L$ for a Hall $\ell'$-subgroup $L$.
Since $t<\ell$, the group
\[
 D=K\cap Z^t
\]
is a normal Sylow $\ell$-subgroup of $K$. Identify $Z^t$ with
$\F_\ell^t$. The conjugation action on $D$ is the coordinate
permutation action of $P$.

Averaging over $P$ induces
\[
 (x_1,\ldots,x_t)\longmapsto
  t^{-1}(x_1+\cdots+x_t)(1,\ldots,1)
\]
and preserves $D$. Consequently either $D$ contains the diagonal
line $\Delta$, or $D$ is contained in the augmentation hyperplane.

In the first case, let $z$ generate $\Delta$ and let $\beta$ be
the commutator bicharacter of $\alpha|_D$. For $v\in D$,
invariance allows $v$ to be replaced in $\beta(z,v)$ by its
average over $P$, which is a multiple of $z$. Thus
$\beta(z,D)=1$. The element $z$ is central in $K$, so the
twisted commutator of a normalized lift of $z$ with $K$ is a
homomorphism $K\to\mu_\ell$, trivial on $D$. Since $K/D$
has order prime to $\ell$, it is trivial on $K$. The $\ell$
primitive idempotents of the lifted $\C[\Delta]$ are therefore
central in $\C^\alpha[K]$, and $k_\alpha(K)\ge\ell$.
The other $t$ support cardinalities each contribute at least one.

In the second case, choose $w\ne0$. The stabilizer $H_w$ has
order prime to $\ell$, because $Z$ is scalar and is the unique
Sylow $\ell$-subgroup. Hence $H_w\le L$. Writing $\zeta$ for
a generator of $Z$, the sets $\zeta^a Lw$, $a\in\F_\ell$,
partition $W\setminus\{0\}$. Define
$\phi(\zeta^a u)=a$ for $u\in Lw$. The sum
\[
 \Phi(v_1,\ldots,v_t)=\sum_i\phi(v_i)
\]
on full-support vectors is shifted by the sum of the scalar
$Z$-components of an element of $K$. This shift is a homomorphism
$K\to\F_\ell$, zero on $D$ and therefore zero on $K$ by
coprimeness. All $\ell$ values of $\Phi$ occur and are
$K$-invariant. There are at least $\ell$ full-support orbits,
and each of the other $t$ support cardinalities contributes one.
This proves the same bound in both cases.
\end{proof}

\begin{theorem}\label{prop:q8-residual}
Suppose that $t\ge3$ and that the primitive local group contains
 a normal $Q_8$. Then
\[
 Q_\alpha(K,W^t)\ge2\sqrt{p-1}
\]
for every factor set on $K$.
\end{theorem}
\begin{proof}
Every nonzero local orbit has length at most $24(p-1)$, so
$p-1\le24n-2$. If $n\ge3$, then
\[
 \binom{t+n}{t}\ge\binom{n+3}{3}\ge6n>
                  2\sqrt{24n-2}\ge2\sqrt{p-1}.
\]
The middle strict inequality holds at $n=3$ and remains true as
$n$ increases. Thus assume that $n\le2$.

If $n=1$, transitivity gives $p+1\mid24$. Hence
$p\in\{3,5,7,11,23\}$. For $p=3,5$, the $t+1$ support
cardinalities suffice. For $p=7$, they suffice when $t\ge4$;
when $t=3$, the zero set has size one and the full-support set
has nonsquare size $48^3$. Lemma~\ref{lem:v30-square-profile}
gives at least five contributions.

For $p=11$, support cardinalities suffice for $t\ge6$.
At $t=5$, the same square-class argument with $120^5$ gives
seven. At $t=3,4$, apply Lemma~\ref{lem:q8-smallprime-phase}.
For $p=23$, support cardinalities suffice for $t\ge9$, and
that lemma covers $3\le t\le8$.

Suppose that $n=2$. Then $p\le47$. For $t\ge4$ there are at
least fifteen color multisets, which suffice. Let $t=3$.
The ten color multisets settle $p\le23$. If a local orbit has
size $a$ which is nonsquare, its homogeneous full-support set
has nonsquare size $a^3$. If $a$ is square, its one-summand set
has nonsquare size $3a$. In either case the zero set has square
size, so Lemma~\ref{lem:v30-square-profile} gives at least
eleven contributions. This settles $p=29,31$.

For $p=37,41,43$, let $M=24(p-1)$. Both local orbit lengths
are divisors of $M$, and their sum is $p^2-1$. But
\[
 \frac32M<p^2-1<2M.
\]
If both divisors are $M$ their sum is too large; otherwise one
is at most $M/2$ and their sum is too small. These primes cannot
have exactly two nonzero local orbits.

It remains to take $p=47$. The two orbit lengths must both be
$h=1104$, and $|H|=h$, so $H$ is regular on each of them.
Also $|K|$ divides $6h^3$. If $v_{23}(|K|)\le2$, then
$|K|\le6h^3/23$. The full-support color multiset using one
label twice and the other once has $3h^3$ vectors, and hence at
least twelve orbits. Together with the other nine multisets this
already suffices.

If $v_{23}(|K|)=3$, then $|K|$ is not a sum of one or two
integer squares, since $23\equiv3\pmod4$. The sum of the
squares of the irreducible projective degrees is $|K|$, so
$k_\alpha(K)\ge3$. This adds two to the ten basic contributions.
If $|K|=h^3$, the mixed full-support multiset has at least three
orbits and adds two more. Otherwise consider the two homogeneous
full-support multisets, each of size $h^3$. Each either has at
least two orbits, or is one orbit with stabilizer order greater
than one. The latter stabilizer embeds in $P\le S_3$, because
$H$ is regular on each local orbit. Its order is therefore
$2,3$, or $6$, which is nonsquare, so it contributes at least
two projective characters. Both homogeneous multisets add one,
and altogether
\[
 Q_\alpha(K,V)\ge14>2\sqrt{46}.
\]
This completes the proof without a finite matrix-group table.
\end{proof}

\subsection{Semilinear local actions}\label{sec:v27-fields}
Use the general semilinear notation of Subsection~\ref{subsec:general-support}.
Thus $q=p^d$, $V=\F_q^t$, and
$K\le\GammaL_1(q)\wr S_t$ has transitive coordinate image $P$.
The scalar kernel is $D=K\cap(\F_q^*)^t$, its common
coordinate image is $A$, and $C=\ker(K/D\to P)$ is the field
kernel. We write $a=|A|$, $c=(q-1)/a$, and $h=|C|$.

For a binary linear code $\mathcal C\le\F_2^\Lambda$, where
$\Lambda$ is a finite coordinate set, a \emph{word} is an element
of $\mathcal C$. Its weight is the size of its support, and the
\emph{minimum weight} of a nonzero code is the least weight of a
nonzero word. For $i\in\Lambda$, the coordinate functional is
$\lambda_i:\mathcal C\to\F_2$, $\lambda_i(u)=u_i$.
We write $\mathcal C^*=\Hom_{\F_2}(\mathcal C,\F_2)$ for the
dual space, $\mathcal C^\perp$ for the orthogonal code under the
standard dot product. For $S\subseteq\Lambda$, write
$\mathcal C^S=\pi_S(\mathcal C)$ for the coordinate projection. The zero code is $\{0\}$, the repetition
code is $\langle\mathbf1\rangle$, and the even-weight code consists
of the words whose coordinate sum is zero. A code is
\emph{separating} when its coordinate functionals are pairwise
distinct and nonzero.

Equality of the coordinate functionals partitions $\Lambda$ into
\emph{equality classes}. Keeping one coordinate from each class
gives the \emph{compressed code}. Words $u_1,\ldots,u_L$ isolate
$i\in\Lambda$ if their supports have intersection $\{i\}$.
For a separating code, the \emph{isolation depth} is the least
integer $L$ such that every coordinate can be isolated by at most
$L$ words. If $d$ is even, we identify the order-two field operations
$\{0,d/2\}$ with $\F_2$ when applying these definitions to $C$.

For a cyclic scalar group $A$ and a positive integer $e$,
a power-subgroup expression $A^e$ means $\{a^e:a\in A\}$; powers denoting coordinate products,
such as $A^t$, retain their product meaning. In additive notation
the corresponding image is written $eA$.

\subsubsection{Supported radicals and small numbers of blocks}
\begin{lemma}\label{lem:v27-field-radicals}
The following supported-radical statements hold.
\begin{enumerate}[label=\textup{(\roman*)},leftmargin=2.2em]
\item Suppose that $C$ contains the field operation $x\mapsto x^{q_0}$
supported on each individual coordinate, where $q_0$ is a power of
$p$ and $q=q_0^e$. Then the product of the coordinate groups
$A^{(q_0-1)^2}$ lies in $\rad(\beta|_D)$. If their order is $m$, then
\[
 cm\ge\frac{1+q_0+\cdots+q_0^{e-1}}{\gcd(e,q_0-1)}.
\]
\item Suppose $d$ is even. Regard $x\mapsto x^{p^{d/2}}$ as a
coordinate involution. If a binary subgroup of $C$ isolates every
coordinate with at most $L$ words, the corresponding supported
radical groups have order
\[
 m=\frac{a}{\gcd(a,2(p^{d/2}-1)^L)}.
\]
For $d=2$, $L=1$ gives $cm\ge(p+1)/2$, and $L=2$ gives
$cm\ge(p+1)/4$. For $d=4$ and $L\le2$, one has
$cm\ge(p^2+1)/2$.
\item Suppose $d=t=3$ and $C$ contains
$\{(u_1,u_2,u_3)\in\F_3^3:u_1+u_2+u_3=0\}$.
Then the supported groups
$A^{(p^2+1)(p-1)^2}$ lie in $\rad(\beta|_D)$; their order $m$
satisfies $cm\ge\Sigma_3(p)/3$.
\end{enumerate}
\end{lemma}
\begin{proof}
For (i), let $g$ induce the specified field operation at coordinate
$i$ and act trivially on the other scalar coordinates. Use additive
notation on $D$. Choose $u\in D$ whose $i$th coordinate generates
$A$, and set $z=(g-1)u$. This is a generator of the supported copy
of $A^{q_0-1}$. If $v_i=n u_i$, invariance of $\beta$ gives
\[
 \beta(z,v)=\beta(u,(g^{-1}-1)v)
           =\beta(u,z)^{-q_0^{-1}n},
\]
where $q_0^{-1}$ is interpreted modulo the exponent of $A$.
Setting $v=u$ and using alternation shows that
$\beta(u,z)^{q_0-1}=1$. Therefore $(q_0-1)z$ is in the global radical.
The coordinate groups obtained in this way have disjoint supports.
Finally,
\[
 \gcd(q_0^e-1,(q_0-1)^2)=(q_0-1)\gcd(e,q_0-1),
\]
which proves the numerical assertion.

For (ii), the commuting involutions are self-adjoint for $\beta$.
The product of the operators $1-g$ for isolating words has cyclic
image supported at the chosen coordinate. Self-adjointness and
alternation show that twice this image lies in the radical, as in
Lemma~\ref{lem:isolation}. The coordinate multiplier is
$(1-p^{d/2})^L$. The stated bounds follow by taking greatest common
divisors with $q-1$; for $d=4$, use $p^2\equiv1\pmod4$.

For (iii), at coordinate one choose field words $(1,-1,0)$ and
$(1,0,-1)$, with induced commuting operators $g_1,g_2$ on $D$.
The map $T=(1-g_1)(1-g_2)$ is supported at coordinate one and has
multiplier $(1-p)^2$ there. Its adjoint for $\beta$ is
$T^*=(1-g_1^{-1})(1-g_2^{-1})=p^{-2}T$ on $D$.
Choose $u$ as above and let $z=Tu$. If $Tv=nz$, then
\[
 \beta(z,v)=\beta(u,T^*v)=\beta(u,z)^{p^{-2}n}.
\]
At $v=u$ this gives $\beta(u,z)^{p^2+1}=1$, proving the radical
claim. Repeat on the other coordinates. Since
\[
 \gcd(p^2+p+1,p^2+1)=1,\qquad
 \gcd(p^2+p+1,p-1)=\gcd(3,p-1),
\]
the numerical bound follows. Only the actions on $D$ were used;
none of the lifts in $K$ was required to be a pure field map.
\end{proof}

\begin{theorem}\label{thm:v27-two-blocks}
Let $d\ge1$, and let $K\le\GammaL_1(p^d)\wr S_2$ be solvable
with transitive coordinate permutation image. For every factor set
$\alpha$ on $K$,
\[
 Q_\alpha(K,\F_{p^d}^2)\ge2\sqrt{p-1}.
\]
\end{theorem}
\begin{proof}
Lemma~\ref{lem:v27-small-primes} settles $p=3,5$, so assume
$p\ge7$. Since $|P|=2$ and $h\le d^2$,
\eqref{eq:v27-adjacent} gives
\[
 \frac{Q_\alpha(K,V)}{\sqrt{p-1}}
 \ge\frac2{d^2}\sqrt{\Sigma_d(p)}.
\]
For $d=1$ this suffices. For $d\ge4$, it suffices that
$7^{d-1}\ge d^4$. This holds at $d=4$, and persists since
$7(4/5)^4>1$. For $d=3$ the same estimate suffices at $p\ge11$.
At $p=7$, the possible orders of $C$ are $1,3,9$. For $h\le3$,
the adjacent estimate suffices. For $h=9$, the field kernel is full,
and Lemma~\ref{lem:v27-field-radicals}(i) gives $cm\ge19$.
By \eqref{eq:v27-hybrid}, the ratio to $\sqrt{p-1}$ is at least
$2\sqrt{19\cdot57}/9>2$.

Let $d=2$. If $h\le2$, the adjacent bound is at least
$\sqrt{p^2-1}$. If $h=4$, the field kernel is full, and
Lemma~\ref{lem:v27-field-radicals}(ii) gives $cm\ge(p+1)/2$.
The hybrid estimate gives
\[
 \frac{Q_\alpha(K,V)}{\sqrt{p-1}}
 \ge\frac{c+m}{4}\sqrt{p+1}
 \ge\frac{p+1}{2\sqrt2}>2
\]
for $p\ge7$. This proves the theorem.
\end{proof}

\begin{theorem}\label{thm:v27-three-blocks}
Let $d\ge2$, and let $K\le\GammaL_1(p^d)\wr S_3$ be solvable
with transitive coordinate permutation image. For every factor set
$\alpha$ on $K$,
\[
 Q_\alpha(K,\F_{p^d}^3)\ge2\sqrt{p-1}.
\]
\end{theorem}
\begin{proof}
Again assume $p\ge7$, since the smaller primes are covered by
Lemma~\ref{lem:v27-small-primes}. We have $|P|\le6$, so
\begin{equation}\label{eq:v27-three-basic}
 \frac{Q_\alpha(K,V)}{\sqrt{p-1}}
 \ge\frac4{3h}\sqrt{\Sigma_d(p)}.
\end{equation}
For $d\ge8$, use $h\le d^3$ and
\[
 4\cdot7^{d-1}>9d^6.
\]
The inequality holds at eight and persists since
$7(8/9)^6>1$. Thus only $2\le d\le7$ need attention.

If $C$ is full and $d\ge3$, part (i) of
Lemma~\ref{lem:v27-field-radicals} gives $cm\ge\Sigma_d(p)/d$.
The hybrid bound yields
\[
 \frac{Q_\alpha(K,V)}{\sqrt{p-1}}
 \ge\frac{4\Sigma_d(p)^{3/2}}{3d^4}
 \ge\frac{4p^{3(d-1)/2}}{3d^4}>2.
\]
At $d=3,p=7$ the last expression is $1372/243>2$; it increases
with $p$ and with integer $d\ge3$, since
$7^{3/2}(3/4)^4>1$.

For $d=5,7$, a proper field kernel has $h\le d^2$.
Equation~\eqref{eq:v27-three-basic} then suffices, using
$\Sigma_d(p)\ge7^{d-1}$. Together with the full-kernel case this
settles both degrees.

For $d=6$, the possible orders of $C$ divide $216$. If $h\le72$,
\eqref{eq:v27-three-basic} suffices at $p\ge7$.
Otherwise $h=108$ or $216$, and $C$ contains the full independent
subgroup of field operations of order three. Apply part (i) with
$q_0=p^2$ and $e=3$ to obtain
$cm\ge(p^4+p^2+1)/3\ge p^4/3$. The hybrid bound gives
\[
 \frac{Q_\alpha(K,V)}{\sqrt{p-1}}
 \ge\frac{p^4\sqrt{\Sigma_6(p)}}{486}
 \ge\frac{p^{13/2}}{486}>2\qquad(p\ge7).
\]

Let $d=4$. If $h\le8$, the adjacent bound suffices. Otherwise
$h\ge16$, and the binary subgroup
$C\cap(2\mathbb Z/4\mathbb Z)^3$ has dimension at least two:
a group of exponent four and binary rank at most one has order
at most four. This subgroup is invariant under a coordinate
three-cycle. It is therefore either the even-weight plane or the
whole binary space, and has isolation depth at most two. Part (ii),
with the field involution $x\mapsto x^{p^2}$, gives
$cm\ge(p^2+1)/2$. As $h\le64$, the hybrid bound implies
\[
 \frac{Q_\alpha(K,V)}{\sqrt{p-1}}
 \ge\frac{p^2+1}{96}\sqrt{\Sigma_4(p)}>2.
\]
At $p=7$ the last value is $125/12$; both its factors increase.

Let $d=3$. If $h\le3$, use \eqref{eq:v27-three-basic}. Otherwise
$C$ contains the plane $u_1+u_2+u_3=0$. Indeed, if its dimension
is two, its annihilator is a one-dimensional subspace invariant
under a three-cycle. That cycle acts trivially on the line, since
$\F_3^*$ has order two, so the line is generated by $(1,1,1)$.
Part (iii) gives $cm\ge\Sigma_3(p)/3$. Since $h\le27$, the
same hybrid comparison as for the full kernel proves the bound.

Finally let $d=2$. For $h\le2$,
\eqref{eq:v27-three-basic} is sufficient at $p\ge11$, while at
$p=7$ it is greater than $4/\sqrt6$, so integrality gives
$Q_\alpha\ge5$. For $h=4$ the code is the even-weight plane and
has isolation depth two. For $h=8$ it is full and has depth one.
Part (ii) and the hybrid bound give in both cases
\[
 \frac{Q_\alpha(K,V)}{\sqrt{p-1}}
 \ge\frac{(p+1)^{3/2}}{12}>2\qquad(p\ge11).
\]
At $p=7$, for $h=4$ we have $cm\ge2$, hence $c+m\ge3$,
and $Q_\alpha\ge3\sqrt{48}/4>2\sqrt6$. For $h=8$ we have
$cm\ge4$, hence $c+m\ge4$, and
$Q_\alpha\ge2\sqrt{48}/3>4$. Integrality again gives five.
All cases are covered.
\end{proof}

\begin{theorem}\label{thm:v27-full-field}
Suppose $d\ge3$ and $C=(\mathbb Z/d\mathbb Z)^t$.
Then $Q_\alpha(K,V)\ge2\sqrt{p-1}$ for every transitive solvable
coordinate image $P$, every scalar subgroup, and every factor
set on $K$.
\end{theorem}
\begin{proof}
Set $\delta=24^{1/3}$. Part (i) of
Lemma~\ref{lem:v27-field-radicals} gives
$cm\ge\Sigma_d(p)/d\ge p^{d-1}/d$. By
\cite[Theorem~3]{Dixon} and \eqref{eq:v27-hybrid},
\[
 Q_\alpha(K,V)\ge\frac2d
 \left(\frac{c+m}{d\delta}\right)^{t-1}\sqrt{p^d-1}.
\]
For $p\ge11,d\ge3$, one has
$4p^{d-1}/d^3>\delta^2$, and thus $c+m>d\delta$.
The inequality at $(p,d)=(11,3)$ follows by cubing, and it
persists with $d$, since $11(3/4)^3>1$.
Also $\Sigma_d(p)\ge d^2$. The displayed estimate consequently
implies the required bound.

For $p=3,5$ and $t\ge2$, use
Lemma~\ref{lem:v27-small-primes}. For $p=7$, the support count
suffices when $t\ge4$, and
Theorems~\ref{thm:v27-two-blocks} and
\ref{thm:v27-three-blocks} cover $t=2,3$.
When $t=1$, the adjacent bound is
$2\sqrt{p^d-1}/d\ge2\sqrt{p-1}$, since
$\Sigma_d(p)\ge d^2$. This completes the proof.
\end{proof}

\subsubsection{Non-self-inverse field characters}
The next argument treats coupled field kernels without requiring
independently supported field operations. For a nontrivial cyclic
scalar component, a field character means the homomorphism giving
its coordinate power action; it is not a complex character of $K$.

\begin{lemma}\label{lem:v28-paired-characters}
Retain the notation of this section. Let $m_0>1$ be a Hall divisor
of $q-1$, meaning $\gcd(m_0,(q-1)/m_0)=1$, and let $U\le C$
have order prime to $m_0$. Suppose that an integer $\omega$ and
an integer $v\ge3$ satisfy
\[
 \omega^v\equiv1\pmod{m_0},\qquad
 \gcd(m_0,\omega^j-1)=1\quad(1\le j<v).
\]
Suppose that the action of $U$ on the $m_0$-part of the $i$th
scalar coordinate is multiplication by $\omega^{\lambda_i(g)}$ for $g\in U$,
where $\lambda_i:U\to\mathbb Z/v\mathbb Z$ is a homomorphism
and $\lambda_i\ne-\lambda_i$. Let $u$ be the number of classes
of the distinct coordinate homomorphisms under the equivalence
$\lambda\sim-\lambda$. Set $m=\gcd(a,m_0)$. Then
\[
 Q_\alpha(K,V)\ge
 \frac{2^u(cm)^{t/2}}{h|P|},\qquad cm\ge m_0.
\]
\end{lemma}
\begin{proof}
Let $B$ be the Hall subgroup of $A$ of order $m$ and set
$D_B=D\cap B^t$. Scalar primary decomposition makes $D_B$
subdirect in $B^t$. The character projections
\[
 \frac1{|U|}\sum_{g\in U}\omega^{-\lambda(g)}g
\]
are defined on $D_B$: their coefficients are taken modulo $m$,
and $|U|$ is invertible there. The geometric sum for a nontrivial
character is zero because its nontrivial root differences are
units. These projections therefore give a direct product
of subgroups $D_\lambda$, supported on the coordinates with
homomorphism $\lambda$. Each $D_\lambda$ is subdirect on its
coordinates. If $m=1$, the same assertions refer to trivial groups.

Invariance of the commutator form implies
\[
 \beta(D_\lambda,D_\mu)=1\quad\hbox{unless }\mu=-\lambda.
\]
Indeed, if $\lambda+\mu$ is nonzero, choose an element of $U$
where it is nonzero and use the invertibility of the corresponding
$\omega^j-1$. Since no $\lambda$ is self-inverse, every
$D_\lambda$ itself is isotropic. Thus $D_B$ is an orthogonal
product of single classes and pairs of opposite classes.

Use the exact scalar-support sum in the proof of
Proposition~\ref{prop:v27-adjacent-radical}. The index and radical
factors from the other scalar primary components are positive
integers and may be discarded. On a single unpaired class with
$b$ coordinates and subgroup $L=D_\lambda$, retain only the
empty and full supports. Their weights are
\[
 |L|,\qquad \frac{(cm)^b}{|L|},
\]
whose sum is at least $2(cm)^{b/2}$. For a paired component
$L_1\times L_2$ on classes of sizes $b_1,b_2$, retain the two
supports that are full on one class and empty on the other.
Their weights are
\[
 (cm)^{b_1}\frac{|L_2|}{|L_1|},\qquad
 (cm)^{b_2}\frac{|L_1|}{|L_2|}.
\]
Their sum is at least $2(cm)^{(b_1+b_2)/2}$. The independent
orthogonal components make these retained sums multiply, giving
$2^u(cm)^{t/2}$. The remaining group $K/D$ has order $h|P|$,
which gives the denominator in the stated bound.
Finally, the part of $a$ coprime to $m_0$ divides
$(q-1)/m_0$, so $cm=(q-1)/(a/m)\ge m_0$.
\end{proof}

\begin{theorem}\label{thm:v28-field-image}
Let $p$ be odd, and let $K\le\GammaL_1(p^d)\wr S_t$ be
solvable with transitive coordinate image. Let
$C=\ker(K/D\to P)$ as above. Its coordinate projections have
a common order $f$, dividing $d$. If $f\ge3$, then, for every
factor set $\alpha$ on $K$,
\[
 Q_\alpha(K,\F_{p^d}^{\,t})\ge2\sqrt{p-1}.
\]
No independence of the field operations or scalar coordinates is
assumed.
\end{theorem}
\begin{proof}
Transitivity conjugates the coordinate projections of $C$, and
conjugation on the field quotient is coordinate permutation.
They are therefore the same subgroup of $\mathbb Z/d\mathbb Z$.
Identify $C$ with a subgroup of $(\mathbb Z/f\mathbb Z)^t$;
its exponent is $f$.

The cases $t=2,3$ follow from
Theorems~\ref{thm:v27-two-blocks} and \ref{thm:v27-three-blocks}.
For $t=1$, the adjacent estimate gives
$Q_\alpha\ge2\sqrt{p^d-1}/f\ge2\sqrt{p-1}$ because
$\Sigma_d(p)\ge d^2$. Assume $t\ge4$.
Lemma~\ref{lem:v27-small-primes} covers $p=3,5$, while the
$t+1$ support cardinalities give the result for $p=7$. Hence assume $p\ge11$
and set $\delta=24^{1/3}$, so $|P|\le\delta^{t-1}$ by
\cite[Theorem~3]{Dixon}.

Suppose first that an odd prime $\ell$ divides $f$. Write
$\ell^s$ for the $\ell$-part of $f$, let $C_\ell$ be the
Sylow $\ell$-subgroup of $C$, and let
$U=\Omega_1(C_\ell)=\{g\in C_\ell:g^\ell=1\}$, the subgroup
of elements of order dividing $\ell$.
Every coordinate of $U$ is nonzero: an element projecting to a
generator of a coordinate $C_{\ell^s}$ has order exactly
$\ell^s$, and its $\ell^{s-1}$st power has nonzero projection.
Thus the coordinate field characters of $U$ are nonzero linear
forms over $\F_\ell$.

Set
\[
 q_0=p^{d/\ell},\qquad
 m_0=\frac{1+q_0+\cdots+q_0^{\ell-1}}
              {\gcd(\ell,q_0-1)}.
\]
The integer $m_0$ is prime to $\ell$ and is a Hall divisor of
$q_0^\ell-1$. Indeed the two cyclotomic factors have greatest
common divisor $\gcd(\ell,q_0-1)$, and the $\ell$-valuation
of the second factor, when nonzero, is one. Every prime divisor
of $m_0$ gives $q_0$ multiplicative order $\ell$. Consequently
Lemma~\ref{lem:v28-paired-characters} applies with
$\omega=q_0$, $v=\ell$.

Let $k=\dim_{\F_\ell}U$. Choosing one coordinate character
from each class modulo sign determines all coordinates of $U$,
so $k\le u\le t$. A finite abelian $\ell$-group of exponent
$\ell^s$ and rank $k$ has order at most $\ell^{sk}$.
The other primary components of $C$ have order at most
$(f/\ell^s)^t$. Hence
\[
 \frac{2^u}{h}
 \ge\frac{2^u}{\ell^{sk}(f/\ell^s)^t}
 \ge\left(\frac2f\right)^t.
\]
As $m_0\ge p^{d(\ell-1)/\ell}/\ell$, the support estimate gives
\[
 \begin{split}
 Q_\alpha(K,V)
 &\ge\frac1{|P|}\left(\frac{2\sqrt{m_0}}f\right)^t\\
 &\ge\delta\left(
       \frac{2p^{d/3}}{d^{3/2}\delta}\right)^t
 \ge\delta\left(\frac{2p}{3\sqrt3\,\delta}\right)^t.
 \end{split}
\]
The last comparison holds for all integers $d\ge3$: the ratio
of consecutive $p^{d/3}/d^{3/2}$ is greater than one, since its
sixth power is at least $11^2(3/4)^9>1$. The final base is
larger than one at $p=11$. Since $t\ge4$, it follows that
\[
 Q_\alpha(K,V)\ge\frac{2p^4}{2187}>2\sqrt{p-1}.
\]
The last comparison at $11$ is $11^8>10\cdot2187^2$;
$p^8/(p-1)$ increases for $p\ge11$.

It remains that $f=2^s\ge4$. Then $4\mid d$ and $C$ is a
two-group. Set
\[
 m_0=\frac{p^{d/2}+1}{2},\qquad \omega=p^{d/f}.
\]
Since $d/2$ is even, $m_0$ is odd and is a Hall divisor of
$p^d-1$. At every prime divisor of $m_0$, the relation
$\omega^{f/2}=-1$ shows that $\omega$ has order exactly $f$.
The coordinate homomorphisms $C\to\mathbb Z/f\mathbb Z$
are surjective, so none is self-inverse. Choose one from each
class modulo sign. These $u$ homomorphisms separate the elements
of $C$, giving $h\le f^u$. Lemma~\ref{lem:v28-paired-characters}
therefore gives
\[
 Q_\alpha(K,V)\ge
 \frac1{|P|}\left(\frac{2\sqrt{m_0}}f\right)^t
 \ge\delta\left(\frac{\sqrt2\,p^{d/4}}{d\delta}\right)^t
 \ge\delta\left(\frac{p}{2\sqrt2\,\delta}\right)^t.
\]
Here $p^{d/4}/d$ increases with integer $d\ge4$, since the
fourth power of the consecutive ratio is at least
$11(4/5)^4>1$. The final base is greater than one at $11$,
and consequently
\[
 Q_\alpha(K,V)\ge\frac{p^4}{1536}>2\sqrt{p-1}.
\]
The endpoint is the exact comparison
$11^8>40\cdot1536^2$, and monotonicity finishes the proof.
\end{proof}

\begin{proposition}\label{prop:v28-small-field-images}
Suppose $d\ge3$ and the common coordinate projection order $f$
of $C$ is at most two. The desired bound holds if $c\ge2$,
and also if the coordinate functionals of $C$ are pairwise distinct.
When $f=2$, the latter are the binary functionals obtained by
identifying its coordinate subgroup with $C_2$.
\end{proposition}
\begin{proof}
For $t=1$, the adjacent estimate gives
$2\sqrt{p^d-1}/h\ge2\sqrt{p-1}$. The cases $t=2,3$ follow
from Theorems~\ref{thm:v27-two-blocks} and
\ref{thm:v27-three-blocks}. Assume $t\ge4$. The small-prime
lemma and support cardinalities settle $p=3,5,7$, so let $p\ge11$.

First suppose that $f=2$ and the coordinate functionals are
pairwise distinct. They are nonzero by transitivity. In particular
$d$ is even and $d\ge4$. Set $q_0=p^{d/2}$. Binary isolation
has depth $L\le\lceil\log_2t\rceil$. The commuting field
involutions, acting by $x\mapsto x^{q_0}$, give
\[
 m=\frac{a}{\gcd(a,2(q_0-1)^L)},\qquad
 cm\ge\frac{q_0+1}{2^L}.
\]
Their coordinate groups of order $m$ lie in the global radical
by Lemma~\ref{lem:v27-field-radicals}(ii). Using all supports
as in Proposition~\ref{prop:all-support-radical}, with
$h\le2^t$, yields
\[
 Q_\alpha(K,V)\ge
 \frac{(q_0+1)^{t/2}}{2^{Lt/2}|P|}
 \ge3\left(\frac{p^2+1}{18t}\right)^{t/2}.
\]
Only the induced field actions on $D$ are used here; field parts
of lifts of $P$ are unrestricted.
For $t=4,5$ the squared comparisons at $p=11$ are respectively
\[
 9\cdot122^4>40\cdot72^4,\qquad
 9\cdot122^5>40\cdot90^5.
\]
The ratio to $2\sqrt{p-1}$ increases with $p$.
For $t\ge6$, the support bound covers
$p\le p_0=(t+1)^2/4+1$. At $p=p_0$, the ratio of the
quantitative bound to $2\sqrt{p-1}$ is at least
\[
 \frac3{t+1}\left(\frac{(t+1)^4}{288t}\right)^{t/2}>1.
\]
At six this follows from $3\cdot2401^3>7\cdot1728^3$.
Writing $B(t)=(t+1)^4/(288t)$, the logarithmic derivative of
the displayed expression is
\[
 \frac12\log B(t)+\frac32-\frac3{t+1}>0\qquad(t\ge6).
\]
Monotonicity in $p$ then proves the assertion for every $t$.

It remains to take $c\ge2$ and repeated coordinate functionals,
including $C=0$. If $h\le2$, the adjacent estimate and
$|P|<3^{t-1}$ give
\[
 Q_\alpha(K,V)\ge\frac{2\cdot3^{t-1}}{h|P|}
                      \sqrt{p^d-1}\ge2\sqrt{p-1}.
\]
Otherwise $f=2$ and its equality classes have sizes $b\ge2$
and number $r\ge2$, with $t=br$ and $h\le2^r$.
Let $N$ be the kernel of $P$ on these classes and let $T=P/N$
be its induced permutation group on them.
Set $s(P)=|2^\Omega/P|$ and
$B=2(c+1)^{t-1}/(h|P|)$. The permutation calculation in the
proof of Theorem~\ref{thm:v25-repeated-proper} gives
$Bs(P)>4$. Here the kernel on the classes
has order at most $2^r$, $6^r$, or
$24^{(b-1)r/3}$ for $b=2$, $b=3$, or $b\ge4$,
respectively; the class quotient has order at most
$24^{(r-1)/3}$. Occupancy profiles give $(b+1)^r/|T|$
support orbits, with Lemma~\ref{lem:v24-permutation}(ii)
providing the stronger three-color bound when $b=2$.
These are permutation and code-size estimates, independent of
the local field degree. Since
\[
 Q_\alpha(K,V)\ge\max\{s(P),B\sqrt{p^d-1}\}
                 \ge\max\{s(P),B\sqrt{p^2-1}\},
\]
the same threshold comparison proves the desired inequality.
\end{proof}

\subsubsection{Subset orbits and permutation-group bounds}
For a permutation group $P$ of degree $t$, let
$s(P)=|2^{\{1,\ldots,t\}}/P|$ and define
\[
 \rho(P)=\frac{2^t s(P)^2}{|P|}.
\]
The next estimate uses only ordinary subset orbits.

\begin{lemma}\label{lem:v29-subset-square}
Let $P$ be a solvable transitive permutation group of degree $t\ge2$.
Then $\rho(P)\ge50/3$. If $P$ is imprimitive, then
$\rho(P)\ge24$.
\end{lemma}
\begin{proof}
We use the following order bounds from \cite[Theorem~3]{Dixon}
and \cite[Corollary~3.3]{Wolf}:
\[
 |T|^3\le24^{m-1},\qquad
 |H|<\frac7{20}b^{13/4}
 \quad\hbox{if $H$ is primitive of degree $b$},
\]
where $T$ is any solvable permutation group of degree $m$.
For the second inequality, the cited exponent is
$1+\log_9(48\cdot24^{1/3})<13/4$, and $24^{-1/3}<7/20$.

Suppose first that $H$ is primitive. The possible degrees below
eight are $2,3,4,5,7$. Using $s(H)\ge b+1$ and the order bounds
$2,6,24,20,42$, respectively, gives
\[
\begin{array}{c|rrrrr}
 b&2&3&4&5&7\\\hline
 \rho(H)\text{ at least}&18&64/3&50/3&288/5&4096/21.
\end{array}
\]
Here a solvable primitive group has prime-power degree, and in prime
degree $b$ its order is at most $b(b-1)$. For $b\ge8$,
\[
 \rho(H)>\frac{20\cdot2^b(b+1)^2}{7b^{7/2}}>24.
\]
The last inequality at eight is
$(20\cdot2^8\cdot81)^2>24^2\cdot49\cdot8^7$.
Its left-hand expression increases with integer $b\ge8$, since the
ratio of consecutive values is greater than $2(8/9)^4>1$.
Thus every primitive group has $\rho(H)\ge50/3$, and those of
degree at least five have $\rho(H)>24$.

Let $H$ have degree $b$ and let $T$ have degree $m$.
The subset orbits of $H\wr T$ correspond to the $T$-orbits on
$s(H)$-colorings. In particular,
\[
 s(H\wr T)\ge\frac{s(H)^m}{|T|},\qquad
 s(H\wr T)\ge\binom{s(H)+m-1}{m}.
\]
Consequently
\begin{equation}\label{eq:v29-wreath-rho}
 \rho(H\wr T)\ge\frac{\rho(H)^m}{|T|^3}.
\end{equation}
If $\rho(H)\ge24$, the order bound on $T$ shows that
$\rho(H\wr T)\ge24$.

It remains to consider a primitive bottom group $H$ of degree
$b\in\{2,3,4\}$ and one primitive top group $T$ of degree $m$.
For $m=2,3,4,5,7$, use the second coloring bound and
$|H|\le b!$. The minimum over $b=2,3,4$ of the resulting lower
bounds is as follows:
\[
\begin{array}{c|rrrrr}
 m&2&3&4&5&7\\\hline
 \rho(H\wr T)\text{ at least}&
 50&4900/81&9800/243&1568/15&774400/5103.
\end{array}
\]
Every entry exceeds $24$. For $m\ge8$, equation
\eqref{eq:v29-wreath-rho} gives
\[
 \rho(H\wr T)>
 \frac{(50/3)^m}{(7/20)^3m^{10}}>24.
\]
At eight the last inequality follows from
$50^8 20^3>24\cdot7^3\cdot3^8\cdot8^{10}$.
It persists because $(50/3)(8/9)^{10}>1$.

Finally, a solvable transitive permutation group embeds, in its
imprimitive action, in an iterated wreath product of solvable
primitive permutation groups. This follows by successively taking
a system of blocks of maximal proper size and applying the same construction
to the induced action inside a block. If there are at least two
primitive factors, the first two have $\rho\ge24$ by the preceding
paragraphs, and every further factor preserves this bound by
\eqref{eq:v29-wreath-rho}. For groups of the same degree,
passing to a subgroup increases the number of subset orbits and
does not increase the order, so it cannot decrease $\rho$.
This proves both assertions. The constant $50/3$ is attained by $S_4$.
\end{proof}

\begin{proposition}\label{prop:v29-small-kernel}
Suppose $d\ge3$ and $|C|\le2$. Then
$Q_\alpha(K,V)\ge2\sqrt{p-1}$, without any assumption on the
scalar image or on the field components of permutation lifts.
\end{proposition}
\begin{proof}
For $t=1$, Proposition~\ref{prop:v27-adjacent-radical} gives
$Q_\alpha\ge2\sqrt{p^d-1}/h\ge2\sqrt{p-1}$, since
$h\le2$ and $\Sigma_d(p)\ge1+p+p^2\ge4$.
Assume $t\ge2$ and set $s=s(P)$. If $s\ge2\sqrt{p-1}$,
the ordinary support bound suffices. Otherwise
$s^2<4(p-1)$, and $\sqrt{\Sigma_d(p)}>p-1>s^2/4$.
As $c\ge1$, Proposition~\ref{prop:v27-adjacent-radical} yields
\[
 \frac{Q_\alpha(K,V)}{\sqrt{p-1}}
 \ge\frac{2^t\sqrt{\Sigma_d(p)}}{h|P|}
 >\frac{\rho(P)}{4h}\ge\frac{25}{12}>2.
\]
Here the last bound uses Lemma~\ref{lem:v29-subset-square}.
No field lift has been replaced by a pure permutation.
\end{proof}

\subsubsection{Repeated involution codes over larger fields}
We extend the projected-radical estimate to an odd prime-power
parameter. Only the action of the field kernel on the scalar
subgroup is used, so additional field components in permutation
lifts cause no change in the argument.

\begin{lemma}\label{lem:v29-prime-power-projection}
Suppose $d$ is even, $q_0=p^{d/2}$, and
$A=\F_{q_0^2}^*$. Suppose that $C$ is a nonzero subgroup of
$\{0,d/2\}^t$, whose binary coordinate functionals have $r\ge2$
equality classes of size $b\ge2$. Let $L$ be an upper bound for
the isolation depth of the compressed code. Then
\begin{equation}\label{eq:v29-projected}
 Q_\alpha(K,V)\ge
 \frac{2^t(q_0+1)^{(r-1)/2}}{h|P|\,2^{(L+1/2)(r-1)}}
                       \sqrt{q_0^2-1}.
\end{equation}
In particular one may take $L=\lceil\log_2r\rceil$.
\end{lemma}
\begin{proof}
Write $\Delta_1,\ldots,\Delta_r$ for the equality classes and
let $\beta$ be the commutator form on $D$. The induced operations
from $C$ are commuting involutory isometries of $\beta$, acting
by exponent $q_0$ where the corresponding binary entry is one.
This assertion concerns conjugation on $D$ and requires no split lift.

Suppose first that $q_0\equiv3\pmod4$. Let $B$ be the Hall
subgroup of $A$ of order $n=2(q_0+1)$, and set
$D_B=D\cap B^t$ and $E_j=\pi_{\Delta_j}(D_B)$. Each $E_j$
is subdirect in $B^b$. Choose $L$ compressed codewords isolating
class $j$. The endomorphism
\[
 T_j=(1-u_1)\cdots(1-u_L)
\]
is self-adjoint for $\beta$ and is multiplication by
$(1-q_0)^L$ on $\Delta_j$, and zero elsewhere. For $v,w\in E_j$,
choose lifts $x,y\in D_B$ and set
\[
 \gamma_j(v,w)=\beta(T_jx,y)^2.
\]
Changing $x$ does not change $T_jx$. Self-adjointness shows that
changing $y$ by an element with zero $j$th projection does not
change the value either. Thus $\gamma_j$ is a well-defined
bicharacter. Also $\beta(T_jx,x)^2=1$, so it is alternating.

For $S\subseteq\{1,\ldots,t\}$, let $S_j=S\cap\Delta_j$.
If $v$ lies in the radical of the restriction of $\gamma_j$ to
$E_j\cap B^{S_j^c}$, then $2T_jx$ lies in the radical on
$D\cap A^{S^c}$ and is supported on $\Delta_j\setminus S$.
Indeed its pairing with any scalar supported outside $S$ is the
value of $\gamma_j$ on the corresponding $j$th projection;
its pairings with the other Hall components are trivial.
The multiplier $2(1-q_0)^L$ is $e=2^{L+1}$ times a unit modulo
$n$. The supported subgroup so obtained therefore has order
\[
 \bigl|e\,\rad(\gamma_j|_{E_j\cap B^{S_j^c}})\bigr|.
\]
Subgroups supported on distinct classes form an internal direct
product. Furthermore,
\[
 [A^S:\pi_S(D)]\ge
 \prod_j[B^{S_j}:\pi_{S_j}(E_j)].
\]
This inequality does not assert that $D_B$ is a product of its
class projections.

Fix a coordinate in $\Delta_1$ in the refined adjacent-support
inequality from the proof of Proposition~\ref{prop:v27-adjacent-radical}.
For each other class, Lemma~\ref{lem:v26-powered-sum} gives a
local sum at least
\[
 \frac{2^b\sqrt n}{e}
 =2^{b-L-1/2}\sqrt{q_0+1}.
\]
The first class contributes $2^{b-1}$. Multiplying these class
contributions by the factor $2\sqrt{q_0^2-1}/(h|P|)$ in the
adjacent-support inequality proves \eqref{eq:v29-projected}.

If $q_0\equiv1\pmod4$, take instead the odd Hall subgroup $B$
of order $(q_0+1)/2$. The action of $C$ on this component is by
signs, with distinct characters on distinct equality classes.
Averaging the sign characters decomposes $D_B$ as an orthogonal
product of its class subgroups. The same adjacent-support argument
then gives the stronger estimate
\[
 Q_\alpha(K,V)\ge
 \frac{2^t((q_0+1)/2)^{(r-1)/2}}{h|P|}\sqrt{q_0^2-1}.
\]
This implies \eqref{eq:v29-projected}.
Finally, conditioning on a prescribed nonzero coordinate functional,
each different functional takes value one on half the codewords.
Successive choices halve the remaining unwanted coordinates, giving
$L\le\lceil\log_2r\rceil$.
\end{proof}

\begin{proposition}\label{prop:v29-repeated-involutions}
Suppose $d\ge4$ is even, $A=\F_{p^d}^*$, and
$C\le\{0,d/2\}^t$ has repeated coordinate functionals. Then
$Q_\alpha(K,V)\ge2\sqrt{p-1}$ for every factor set on $K$.
\end{proposition}
\begin{proof}
Proposition~\ref{prop:v29-small-kernel} covers $|C|\le2$.
Otherwise the nonzero coordinate functionals have $r\ge2$
equality classes, each of size $b\ge2$. Thus $t=br$, $h\le2^r$,
and $P$ is imprimitive. Set $s=s(P)$ and
$L=\lceil\log_2r\rceil$. If $s\ge2\sqrt{p-1}$ there is nothing
to prove. Hence assume $s^2<4(p-1)$. The support-cardinality
bound gives $s\ge t+1\ge2r+1$, and therefore
\begin{equation}\label{eq:v29-prime-threshold}
 p>r^2+r+\frac54.
\end{equation}
Also $p\ge11$: the smaller odd primes are excluded by $s\ge5$.

Since $q_0=p^{d/2}\ge p^2$ and $\Sigma_d(p)>p^3$,
Lemma~\ref{lem:v29-prime-power-projection} gives
\[
 \frac{Q_\alpha(K,V)}{\sqrt{p-1}}
 >\frac{2^t p^{r+1/2}}{2^r|P|\,2^{(L+1/2)(r-1)}}.
\]
Lemma~\ref{lem:v29-subset-square} gives $\rho(P)\ge24$.
Using also $s^2<4p$, the preceding inequality implies
\begin{equation}\label{eq:v29-final-comparison}
 \frac{Q_\alpha(K,V)}{\sqrt{p-1}}
 >3\sqrt p\left(\frac{p}{2^{L+3/2}}\right)^{r-1}.
\end{equation}
For $r=2,3,4$, the expression on the right increases with $p$.
At $p=11$, the three required comparisons are
\[
 9\cdot11^3>4\cdot2^5,\qquad
 9\cdot11^5>4\cdot2^{14},\qquad
 9\cdot11^7>4\cdot2^{21},
\]
so the square of the right-hand side exceeds four in each case. If $r\ge5$, then $2^L<2r$, and
\eqref{eq:v29-prime-threshold} gives
\[
 p>r^2+r+\frac54>6r>4\sqrt2\,r>2^{L+3/2}.
\]
Thus the right side of \eqref{eq:v29-final-comparison} is greater
than $3\sqrt p>2$. This proves the proposition in all cases.
\end{proof}

\begin{theorem}\label{thm:v29-higher-field-complete}
Let $p$ be an odd prime, let $d\ge3$, and let
$K\le\GammaL_1(p^d)\wr S_t$ be solvable with transitive
coordinate permutation image. For every complex factor set
$\alpha$ on $K$,
\[
 Q_\alpha(K,\F_{p^d}^{\,t})\ge2\sqrt{p-1}.
\]
The scalar subgroup, the field kernel, and the field components of
permutation lifts are arbitrary. No splitting of $K/D$ is assumed.
\end{theorem}
\begin{proof}
Let $f$ be the common order of the coordinate images of $C$.
If $f\ge3$, apply Theorem~\ref{thm:v28-field-image}.
For $f=1$, the field kernel is trivial and
Proposition~\ref{prop:v29-small-kernel} applies.
For $f=2$, the degree $d$ is even. Proper scalar images and
separating coordinate functionals are covered by
Proposition~\ref{prop:v28-small-field-images}. The remaining
full-scalar repeated-functional case is
Proposition~\ref{prop:v29-repeated-involutions}.
These possibilities exhaust the coordinate images of $C$.
\end{proof}

\begin{corollary}\label{cor:v27-global-endpoint}
In Lemma~\ref{lem:v27-local-model}, suppose that the primitive local
space has dimension at least three over $\F_p$. Then
$Q_\alpha(G,V)\ge2\sqrt{p-1}$ for every factor set on $G$.
\end{corollary}
\begin{proof}
Theorem~\ref{thm:v27-nonsemilinear-local} proves its stated
nonsemilinear alternative. Otherwise the local action is
permutation-isomorphic to a subgroup of $\GammaL_1(p^d)$.
Applying the local equivariant bijection on all summands in the
wreath embedding gives a permutation isomorphism between the
action of $G$ and a solvable subgroup $K\le\GammaL_1(p^d)\wr S_t$.
Transport $\alpha$ by the resulting group isomorphism. Corresponding
stabilizers and restricted factor sets have the same projective
character counts. Theorem~\ref{thm:v29-higher-field-complete}
therefore proves the assertion. No factor set is required to
descend through the kernel of a local action.
\end{proof}

Theorem~\ref{thm:v29-higher-field-complete} completes the higher-field
part of the local reduction. Scalar, quadratic, and primitive linear
actions are treated separately below.

\section{Scalar coordinate actions}\label{sec:scalar-coordinate}
For scalar monomial actions, we distinguish primitive and imprimitive
coordinate images while keeping the scalar kernel throughout.

\subsection{Primitive coordinate images}\label{sec:v31-scalar-primitive}
An order criterion for scalar monomial actions is the first ingredient
for the cases with primitive coordinate image.

\subsubsection{A scalar monomial order criterion}\label{subsec:scalar-order}
For local dimension one, no field kernel is present. The following
consequence separates the proper scalar images from the remaining
full-scalar problem.

\begin{proposition}\label{prop:v30-scalar-order}
Let $K\le\F_p^*\wr S_t$ be solvable with transitive coordinate
image $P$. Let $D=K\cap(\F_p^*)^t$, let $A$ be its common
coordinate image, and set $c=(p-1)/|A|$. Then
\[
 Q_\alpha(K,\F_p^t)\ge
   \frac{2(c+1)^{t-1}}{|P|}\sqrt{p-1}.
\]
Consequently the desired bound holds if $c\ge2$, or if
$|P|\le2^{t-1}$. In particular, when $P$ is primitive it holds
for every $t\ge11$.
\end{proposition}
\begin{proof}
Use Proposition~\ref{prop:v27-adjacent-radical} with $d=1$
and $h=1$. If $c\ge2$, then
$|P|\le24^{(t-1)/3}\le3^{t-1}$ by
\cite[Theorem~3]{Dixon}. The second sufficient condition is
immediate from $c\ge1$. For primitive $P$,
\cite[Corollary~3.3]{Wolf} gives
$|P|<(7/20)t^{13/4}$. At $t=11$ this is less than $2^{t-1}$,
as follows from
\[
 (20\cdot2^{10})^4>7^4\cdot11^{13}.
\]
The ratio $2^{t-1}/t^{13/4}$ increases thereafter, since
$2(11/12)^4>1$. This proves the last assertion.
\end{proof}

The scalar affine degree-sixteen calculation is therefore not needed
for the bound. The full-scalar cases beyond this order criterion are
treated below and in Subsection~\ref{sec:v31-small-internal}.

Let $K\le\F_p^*\wr S_t$ have transitive coordinate image $P$.
The proper scalar images are covered by
Proposition~\ref{prop:v30-scalar-order}. We therefore assume for the rest of
this section that $D=K\cap(\F_p^*)^t$ is subdirect in $A^t$, where
$A=\F_p^*$ and $n=p-1$. The factor set $\alpha$ on $K$ induces a
$P$-invariant alternating bicharacter $\beta$ on $D$.
We use the scalar support notation of
Subsections~\ref{subsec:scalar-duality}--\ref{subsec:scalar-energy}; in
particular, $H=D^\perp\le A^t$ and $q=|H|=[A^t:D]$.

\subsubsection{Three coordinate factors}\label{subsec:scalar-three}
Assume $t=3$, and set
\[
 a=|H\cap A^{\{1,2\}}|.
\]
Transitivity gives the same value for each pair of coordinates.  If
$K_i=\{h\in H:h_i=0\}$, then $|K_i|=a$, and distinct $K_i$ intersect
trivially.  Consequently
\begin{equation}\label{eq:t3kernels}
 a^2\mid q,\qquad q/a\mid n.
\end{equation}
In particular $q=ar$, where $a\mid r$ and $r\mid n$.

We use the following elementary consequence of coordinate interchange.

\begin{lemma}\label{lem:swap}
Let $L\le A^2$ be invariant under the coordinate transposition
$\sigma$.  If $\beta$ is a $\sigma$-invariant alternating bicharacter
on $L$, then $\beta^2=1$ and
\[
 2L\le\rad\beta,\qquad |\rad\beta|\ge |L|/4.
\]
\end{lemma}

\begin{proof}
The interchange acts as inversion on $\bigwedge^2L$.
Thus $\beta=\beta^{-1}$, and $2L\le\rad\beta$.
As $L$ has at most two cyclic factors, $|L:2L|\le4$.
\end{proof}

Suppose first that $P=C_3$.  The zero and full supports contribute
at least $1$ and $q/3$; the pair supports contribute at least
$na^2/q$.  If $a\ge2$, a singleton support contributes at least
one, giving
\[
 Q_\alpha(K,V)\ge2+\frac q3+\frac{na^2}{q}
 \ge2+2a\sqrt{\frac n3}>2\sqrt n.
\]
If $a=1$, each coordinate projection of $H$ is injective.
Thus $H\cong C_q$ and, for suitable units $u_i$ modulo $q$,
\[
 D=\{(x_1,x_2,x_3)\in A^3:
       u_1x_1+u_2x_2+u_3x_3\equiv0\pmod q\}.
\]
For a singleton support its complementary scalar kernel is
$L\cong C_n\times C_{n/q}$.  An alternating bicharacter on this
group has radical of order at least $q$: its value on generators
has order dividing $n/q$, so the radical has index at most
$(n/q)^2$.  Hence the singleton supports contribute at least $q$.
The pair supports contribute at least $n/q$, and therefore
\[
 Q_\alpha(K,V)\ge1+\frac q3+q+\frac nq
 \ge1+2\sqrt{\frac{4n}{3}}>2\sqrt n.
\]

Now let $P=S_3$.  A singleton support has complementary scalar
kernel of order $n^2/q$, invariant under an interchange of its
coordinates.  Lemma~\ref{lem:swap}, together with the pair- and
full-support contributions, yields
\begin{equation}\label{eq:t3-interpolation-repaired}
 Q_\alpha(K,V)\ge
 1+\frac q6+\frac{n^2}{8q}+\frac{na^2}{2q}.
\end{equation}
If $a\ge4$, the second and fourth terms in
\eqref{eq:t3-interpolation-repaired} have sum at least
$a\sqrt{n/3}>2\sqrt n$.  If $a=3$, the right side is at least
\[
 1+\sqrt{\frac{n^2}{12}+3n}>2\sqrt n\qquad(n\ge12).
\]
Here $3\mid n$, and for $n=6$ the only possibilities in
\eqref{eq:t3kernels} are $q=9,18$, both of which satisfy the
required inequality directly.

Suppose $a=2$.  Then $q=2r$, where $2\mid r$ and $r\mid n$, and
\eqref{eq:t3-interpolation-repaired} reads
\begin{equation}\label{eq:t3-a2}
 Q_\alpha(K,V)\ge
 \left\lceil1+\frac q6+\frac{n^2+16n}{8q}\right\rceil.
\end{equation}
The arithmetic--geometric mean inequality proves the claim for
$n\ge32$.  For the even integers $n<32$, minimizing the ceiling
in \eqref{eq:t3-a2} over $q=2r$, $2\mid r\mid n$, gives
\[
\begin{array}{c|rrrrrrrr}
 n&2&4&6&8&10&12&14&16\\ \hline
 \min&3&4&5&6&6&7&8&8\\[1mm]
 n&18&20&22&24&26&28&30&\\ \hline
 \min&10&9&11&10&13&12&13&
\end{array}
\]
The only failure of $\lceil\cdots\rceil\ge2\sqrt n$ occurs
at $(n,q)=(10,20)$.  (The pair $(10,10)$ is ruled out already
by $a^2\mid q$.)  For $(n,q)=(10,20)$ a singleton support has
cyclic scalar kernel of order $5$, contributing at least $5/2$;
a pair support contributes at least $1$, and full support at
least $20/6$.  Including zero support gives
\[
 Q_\alpha(K,V)\ge1+\frac52+1+\frac{10}{3}
 =\frac{47}{6}>2\sqrt{10}.
\]

It remains to consider $a=1$.  The $S_3$-action on the cyclic
group $H$ factors through its abelianization, so a $3$-cycle
acts trivially.  Hence $H$ is diagonal and
\[
 D=\{(x_1,x_2,x_3)\in A^3:
                x_1+x_2+x_3\equiv0\pmod q\}.
\]
Set $v_1=e_1-e_3$, $v_2=e_2-e_3$ and $z=qe_3$.
These generate $D$, with $z$ of order $n/q$.  Let $\beta$ be
the $S_3$-invariant commutator bicharacter on $D$, and write
$b=\beta(v_1,v_2)$ and $c=\beta(v_i,z)$;
the value $c$ is independent of $i$, by $(12)$.
The same transposition gives $b^2=1$.  Since $(13)$ sends
$v_2$ to $v_2-v_1$ and $z$ to $z+qv_1$, invariance gives
\[
 c=\beta(v_2-v_1,z+qv_1)=b^{-q}.
\]
If $q$ is even, then $c=1$.  The complementary scalar kernel
of a singleton support is $\langle v_2,z\rangle$, so its
alternating bicharacter is trivial and its radical has order
$n^2/q$.  The full-support quotient is a $C_q$-torsor on
which the linear $S_3$-action is trivial.  Its affine action
factors through $S_3^{\mathrm{ab}}\cong C_2$, whence it has
at least $q/2$ orbits.  Therefore
\[
 Q_\alpha(K,V)\ge
 1+\frac q2+\frac{n^2}{2q}+\frac n{2q}
 \ge 1+n>2\sqrt n.
\]
If $q$ is odd, the affine action on the $C_q$-torsor is
trivial, as $\Hom(S_3,C_q)=0$.  The singleton radical has
size at least $n^2/(4q)$ by Lemma~\ref{lem:swap}.  Thus
\[
 Q_\alpha(K,V)\ge1+q+\frac{n^2}{8q}+\frac n{2q}
 \ge1+\frac n{\sqrt2}>2\sqrt n\qquad(n\ge6).
\]
For $n=2,4$, odd $q\mid n$ forces $q=1$, and the displayed
lower bound is respectively $7/2$ and $6$.  This completes
the degree-three case.

\begin{proposition}\label{prop:t3}
The scalar-subdirect case satisfies \eqref{eq:goal} for $t=3$.
\end{proposition}

\subsubsection{Other primitive coordinate images}\label{subsec:scalar-primitive}
\begin{lemma}\label{lem:v31-average}
Suppose that $F\le P$ has the following property: for every two distinct
coordinates $i,j$, some element of $F$ interchanges $i$ and $j$.
Then $\beta^{|F|}=1$ on $D$. Set $g=\gcd(n,|F|)$. Then
\begin{equation}\label{eq:v31-average-bound}
 Q_\alpha(K,\F_p^t)\ge
 \frac{2}{|P|}\sqrt{\left(1+\frac ng\right)^t-1}.
\end{equation}
\end{lemma}
\begin{proof}
Use additive coordinates on $A^t$, and let $L$ be the inverse image of
$D$ in $\mathbb Z^t$. Choose a basis of the lattice $L$ and lift the
values of $\beta$ on pairs of basis elements to rational numbers.
This gives an alternating rational bilinear form $B$ on $\mathbb Q^t$
whose reduction modulo $\mathbb Z$ on $L$ represents $\beta$.
The form
\[
 \sum_{x\in F} B(xu,xv)
\]
is $F$-invariant. It is zero: its value on two distinct coordinate
vectors is its own negative, by the hypothesis, and its diagonal
values vanish. Since each summand agrees with $B$ modulo $\mathbb Z$
on $L\times L$, it follows that $|F|B$ is integral there. This proves
$\beta^{|F|}=1$, and hence $gD\le\rad\beta$.

For $S\subseteq\Omega$, set
\[
 a_S=[A^S:\pi_S(D)],\qquad L_S=D\cap A^{S^c},\qquad
 q=[A^t:D],\qquad z=t-|S|.
\]
The group $gL_S$ lies in the radical of the restricted form. Its
kernel under multiplication by $g$ has order at most $g^z$, since
$L_S\le A^z$. Also $|L_S|=n^za_S/q$. Consequently the exact scalar
support weight is at least
\[
 a_S|\rad(\beta|_{L_S})|
 \ge \frac{(n/g)^z a_S^2}{q}.
\]
Keep the full-support weight $q$ exactly and use $a_S\ge1$ on all
proper supports. The support interpolation gives
\[
 Q_\alpha(K,V)\ge\frac1{|P|}
 \left(q+\frac{(1+n/g)^t-1}{q}\right).
\]
The arithmetic--geometric mean inequality proves the assertion.
\end{proof}

Using the square-class notation introduced in
Subsection~\ref{sec:v30-quaternion}, define
\[
 B_t(n)=2(t+1)-\max_\xi
   |\{j:0\le j\le t,\ [\binom tj n^j]=\xi\}|.
\]
\begin{lemma}\label{lem:v31-square-profiles}
For every $K$ as above, $Q_\alpha(K,V)\ge B_t(n)$.
\end{lemma}
\begin{proof}
The vectors with exactly $j$ nonzero coordinates form an invariant
set of size $\binom tj n^j$. If its contribution is one, it is one
orbit and the corresponding twisted stabilizer algebra has one simple
module. That stabilizer has square order. The set size therefore has
the square class of $|K|$. All other such invariant sets contribute at
least two. This proves the bound, including the set consisting of zero.
\end{proof}

\begin{lemma}\label{lem:v31-four-primary}
Suppose $t=4$ and $A_4\le P$. Let $\ell^e$ be the $\ell$-part of $n$
for an odd prime $\ell$. Then $D_\ell\le\rad\beta$. There are
$u,v\in\{0,\ldots,e\}$ with $\max(u,v)=e$ such that
$|D_\ell|=\ell^{u+3v}$ and its projection onto any $s$ coordinates
has order $\ell^{\pi_s}$, where $\pi_0=0$ and
\[
 \pi_s=\begin{cases}
 u+(s-1)v,&u\ge v,\ s\ge1,\\
 sv,&u<v,\ 1\le s\le3,\\
 u+3v,&u<v,\ s=4.
 \end{cases}
\]
In particular,
\begin{equation}\label{eq:v31-four-primary-sum}
 Q_\alpha(K,V)\ge\frac1{|P|}
  \sum_{s=0}^4\binom4s\ell^{se+u+3v-2\pi_s},
\end{equation}
and
\begin{equation}\label{eq:v31-four-primary-adjacent}
 Q_\alpha(K,V)\ge
 \frac{2(\ell^2+3\ell+4)}{|P|}\sqrt n.
\end{equation}
\end{lemma}
\begin{proof}
The normal Klein four group has four cyclic eigendirections over
$\mathbb Z/\ell^e\mathbb Z$, namely
\[
 (1,1,1,1),\quad(1,1,-1,-1),\quad
 (1,-1,1,-1),\quad(1,-1,-1,1).
\]
The character projections have denominator four, a unit on this
primary component, and preserve $D_\ell$. Distinct eigenspaces are
orthogonal for $\beta$, because an involution acts with opposite signs
on them. The form is trivial on each cyclic eigenspace. A three-cycle
permutes the three nontrivial eigenspaces, so their intersections have
a common order $\ell^v$; let the diagonal intersection have order
$\ell^u$. Subdirectness gives $\max(u,v)=e$. Primary components of
coprime orders are orthogonal, proving the global radical assertion.
If $u\ge v$, the subgroup is the sum of a full coordinate product of
exponent $\ell^v$ and a diagonal subgroup of order $\ell^u$.
If $u<v$, the nontrivial eigenspaces form the augmentation subgroup of
exponent $\ell^v$, which projects onto any three coordinates.
These descriptions give the projection orders and
\eqref{eq:v31-four-primary-sum} by support interpolation.

For \eqref{eq:v31-four-primary-adjacent}, use the refined adjacent
support sum with the fourth coordinate omitted. If all three
nontrivial eigenspaces are zero, the scalar projection on a nonempty
$s$-set has index at least $\ell^{s-1}$. Otherwise the radical contains
the order-$\ell$ augmentation subgroup. Its part supported on
$3-s$ of the other coordinates has order
$\ell^{\max(2-s,0)}$. The sums in the two cases are respectively
\[
 1+3+3\ell+\ell^2,
 \qquad \ell^2+3\ell+3+1.
\]
Both give the stated bound. No independence of other scalar components
is used.
\end{proof}

\begin{proposition}\label{prop:t4}
The scalar-subdirect case satisfies \eqref{eq:goal} for $t=4$.
\end{proposition}
\begin{proof}
If $|P|\le8$, Proposition~\ref{prop:v30-scalar-order} applies.
Otherwise $P=A_4$ or $S_4$. Its regular Klein four subgroup satisfies
Lemma~\ref{lem:v31-average}, with $|F|=4$ and $|P|\le24$.
Together with Lemma~\ref{lem:v31-square-profiles} and integrality,
this settles all primes except $17,29,37,41$; the complete integer
comparison is specified below.
For $p=29,41$, use \eqref{eq:v31-four-primary-adjacent} with
$\ell=7,5$, respectively. Its coefficient of $2\sqrt n$ exceeds one.
For $p=37$, take $\ell^e=9$. As $(u,v)$ runs over the five pairs
with maximum two, the sums in \eqref{eq:v31-four-primary-sum} are
\[
 1120,\ 3336,\ 1120,\ 648,\ 10000.
\]
Thus $Q_\alpha\ge648/24=27>12$.

Let $p=17$. The scalar group is a two-group, so $|K|=|D||P|$
has odd $3$-adic valuation. It is not a sum of two integer squares,
and the projective degree-square formula gives $k_\alpha(K)\ge3$.
The invariant sets with one, three, and four nonzero coordinates have
square sizes $64,16384,65536$. Each contributes at least two: a single
contribution would make its stabilizer square, whereas $|K|$ is not
square. The two-coordinate set contributes at least one. Hence
$Q_\alpha\ge10>8$, completing the proof.
\end{proof}

\begin{theorem}\label{thm:v31-primitive-scalar}
Let $K\le\F_p^*\wr S_t$ be solvable with primitive coordinate image.
Then $Q_\alpha(K,\F_p^t)\ge2\sqrt{p-1}$ for every factor set on $K$.
\end{theorem}
\begin{proof}
Proper scalar images and all degrees $t\ge11$ follow from
Proposition~\ref{prop:v30-scalar-order}. Degree one is the cyclic
scalar bound; degree two follows from the same proposition. Degree
three is Proposition~\ref{prop:t3}, and degree four is
Proposition~\ref{prop:t4}. In degree seven, $|P|\le42<2^6$.
A solvable primitive permutation group has prime-power degree, so
only $5,8,9$ remain.

In degree five, $P\le\AGL(1,5)$. Unless $P$ is the full affine group,
its order is at most ten and the order criterion applies. The full
group contains the dihedral group of order ten; its affine reflections
interchange any prescribed pair of coordinates.
In degree eight, the regular elementary abelian group of order eight
also interchanges every prescribed pair by a translation. We may use
$|P|\le224$: the primitive order bound
\cite[Corollary~3.3]{Wolf} gives $|P|<(7/20)8^{13/4}<304$, whereas
$|P|/8$ divides $|\GL(3,2)|=168$. Every divisor of $168$ below $38$
is at most $28$.
In degree nine, $|P|$ divides $9|\GL(2,3)|=432$. If $|P|\le256$,
the order criterion applies. Otherwise $P=\AGL(2,3)$ and contains
$\F_3^2\rtimes\langle-I\rangle$, of order eighteen. An affine
reflection again interchanges any two prescribed points.

Here are the exact finite comparisons used here and in the preceding
proposition. The parameters $M$ and $e_0$ are upper bounds on $|P|$
and the orders of the specified subgroups $F$, respectively.
\[
\begin{array}{c|r|r|r|l}
 t&M&e_0&N&\text{primes left by the two bounds}\\\hline
 4&24&4&48&17,29,37,41\\
 5&20&10&67&41,61\\
 8&224&8&42&\text{none}\\
 9&432&18&98&\text{none}
\end{array}
\]
For $n\ge N$, \eqref{eq:v31-average-bound} suffices, because
\[
 (N+e_0)^t-e_0^t\ge M^2N e_0^t
\]
in each row and $((1+n/e_0)^t-1)/n$ increases with $n$.
For each odd prime $p\le N$, set $n=p-1$, $g=\gcd(n,e_0)$, and
let $a$ be the least integer with $a^2\ge4n$. The two sufficient
integer comparisons are
\begin{equation*}
 B_t(n)\ge a
 \quad\hbox{or}\quad
 4\bigl((n+g)^t-g^t\bigr)>(a-1)^2M^2g^t.
\end{equation*}
Computing the square classes of the $t+1$ integers
$\binom tj n^j$ gives exactly the exceptions in the table.
This is a finite arithmetic calculation; no classification of groups is
involved. The two independent calculations in the supplementary material
give the same exceptional cases.

The degree-four exceptions were proved above. For $t=5$ and
$p=41,61$, the five-part of $n$ is exactly five. Thus $D_5$ is an
$\AGL(1,5)$-invariant subspace of $\F_5^5$.
Lemma~\ref{lem:v30-five-form} proves $\beta|_{D_5}=1$.
Lemma~\ref{lem:v31-average} already gives $\beta^{10}=1$ on $D$;
orthogonality of primary components now gives $\beta^2=1$.
The proof of \eqref{eq:v31-average-bound} therefore applies with
$g=2$, and
\[
 (n+2)^5-2^5>20^2n\,2^5\qquad(n=40,60).
\]
These last two cases are settled as well.
\end{proof}

\subsection{Imprimitive coordinate images}\label{sec:v31-small-internal}
Here $K\le\F_p^*\wr S_t$ is solvable with transitive coordinate
image $P$. Proper scalar images are already covered, so let
$D\le A^t$ be subdirect, with $A=\F_p^*$ and $n=p-1$.
All conjugation actions on $D$ induced by $P$ are ordinary coordinate
permutations, even when the monomial lifts have scalar components.

We use the following elementary observation. If $T$ is an endomorphism
of $D$, self-adjoint for its invariant alternating form, and $T(D)$ is
cyclic, then $2T(D)\le\rad\beta$. Indeed, choose $u$ such that $Tu=z$
generates the image. If $Tv=az$, then
$\beta(z,v)=\beta(u,z)^a$, and the case $v=u$ gives
$\beta(u,z)^2=1$.

\subsubsection{Coupled pair kernels}
Let $P$ preserve $r$ pairs, let $N$ be its kernel on the pairs, and let
$T$ be its induced group of degree $r$. We identify $N$ with a binary
code in $\F_2^r$: an entry one means that the corresponding pair is
interchanged. Write $\lambda_i:N\to\F_2$ for its coordinate
functionals. Conjugation by $P$ permutes these functionals through
$T$, even when the extension of $T$ by $N$ does not split.

\begin{lemma}\label{lem:v32-pair-small-order}
If $N=0$, or if two of its coordinate functionals coincide, then
$|P|\le2^{2r-1}$.
\end{lemma}
\begin{proof}
We use the consequence $|U|\le3^{m-1}$ of
\cite[Theorem~3]{Dixon} for a solvable permutation group $U$ of
degree $m$. If $N=0$, then $|P|=|T|\le3^{r-1}\le2^{2r-1}$.
Suppose that $N\ne0$. Transitivity implies that every $\lambda_i$
is nonzero. Their equality classes form a $T$-invariant partition
into $k$ classes of a common size $b$, with $r=bk$, and
$|N|\le2^k$. If two functionals coincide, then $b\ge2$.

For $b=2$, the kernel of $T$ on these classes has order at most
$2^k$, and the quotient has order at most $3^{k-1}$. Hence
\[
 |P|=|N||T|\le4^k3^{k-1}<2^{4k-1}=2^{2r-1}.
\]
For $b\ge3$, use $2\cdot3^b<4^b$ to obtain
\[
 |P|\le2^k3^{bk-1}
       =\frac{(2\cdot3^b)^k}{3}
       <\frac{4^{bk}}2=2^{2r-1}.
\]
This proves the lemma.
\end{proof}

\begin{lemma}\label{lem:v32-pair-radicals}
Suppose that $N\ne0$ and that its coordinate functionals are pairwise
distinct. Let $k=\dim N$, and let $L$ be a positive integer such that,
for each pair, the intersection of the supports of at most $L$
words of $N$ is that pair alone. One may take
$L=\lceil\log_2 r\rceil$ when $r\ge2$. Then
\[
 Q_\alpha(K,\F_p^{2r})\ge
 \frac{2^{r-k}}{|T|}
       \left(1+\sqrt{\frac{p-1}{2^L}}\right)^r.
\]
No scalar independence or independent pair swap is assumed.
\end{lemma}
\begin{proof}
Write $A=\F_p^*$ additively, set $n=p-1$, and let $\beta$ be
the commutator bicharacter of the global factor set on the
scalar subgroup $D\le A^{2r}$. Fix a pair $i$. Its difference
image on $D$ is a subgroup $J_i\le A$; transitivity gives a common
order $m=|J_i|$. Let $\sigma_i$ denote the coordinate interchange
on that pair, whether or not it belongs to $P$.

Choose isolating words $u_1,\ldots,u_L\in N$, repeating a word
when necessary. Their induced actions on $D$ are commuting
involutory isometries of $\beta$. Consequently
\[
 U_i=(1-u_1)\cdots(1-u_L)
\]
is self-adjoint for $\beta$. On the full coordinate module it is
zero outside pair $i$ and equals $2^{L-1}(1-\sigma_i)$ on that
pair. In particular,
\[
 U_i(D)=2^{L-1}J_i(1,-1).
\]
This is cyclic. The self-adjoint cyclic-image observation at the
start of this section now gives
\[
 2^LJ_i(1,-1)\le\rad(\beta|_D).
\]
These subgroups lie in $D$ and have disjoint supports. Their common
order is $R=|2^LJ_i|\ge m/2^L$; set $I=n/m$. Thus $IR\ge n/2^L$.

For a support $S$, let $f(S)$ and $z(S)$ be the numbers of fully
occupied and empty pairs. On a fully occupied pair, the difference
constraint gives a scalar projection index at least $I$. Such
constraints on disjoint pairs multiply. An empty pair supplies the
supported radical subgroup of order $R$. These subgroups multiply
as an internal direct product inside the radical of the scalar
stabilizer. Therefore
\[
 [A^S:\pi_S(D)]\,
 |\rad(\beta|_{D\cap A^{S^c}})|
       \ge I^{f(S)}R^{z(S)}.
\]
Using the exact scalar-support inequality from
Proposition~\ref{prop:v27-adjacent-radical}, and $|P|=2^k|T|$,
we obtain
\[
 Q_\alpha(K,V)\ge\frac{(I+2+R)^r}{2^k|T|}
       \ge\frac{2^{r-k}}{|T|}(1+\sqrt{n/2^L})^r.
\]
Here the denominator is the order of the action of $K/D$ on the
scalar orbits.

Finally, fix a nonzero functional $\lambda_i$. On the codewords
where $\lambda_i=1$, every distinct nonzero $\lambda_j$ equals
one exactly half the time. If the current intersection has $a$
coordinates, another word reduces it to at most $\lceil a/2\rceil$.
After at most $\lceil\log_2r\rceil$ choices only $i$ remains.
This proves the isolation assertion and the lemma.
\end{proof}

\begin{theorem}\label{thm:v32-all-pairs}
Let $p$ be an odd prime and let $K\le\F_p^*\wr S_{2r}$ be solvable.
Suppose that its coordinate permutation image is transitive and
preserves a partition into $r$ pairs. Then, for every complex
factor set $\alpha$ on $K$,
\[
 Q_\alpha(K,\F_p^{2r})\ge2\sqrt{p-1}.
\]
The scalar subgroup and the pair kernel are arbitrary; no splitting
of the monomial quotient is required.
\end{theorem}
\begin{proof}
Proper scalar coordinate images are covered by
Proposition~\ref{prop:v30-scalar-order}. Assume that the common
image is $\F_p^*$ and set $n=p-1$. For $r=1,2$, respectively,
$|P|\le2,8$, so that proposition again applies. We may assume
$r\ge3$. Lemma~\ref{lem:v32-pair-small-order} covers $N=0$
and all repeated coordinate functionals. Suppose henceforth that
the functionals are distinct and nonzero.

Let $k=\dim N$ and set
\[
 s_r=\binom{r+2}{2}.
\]
The unordered profiles of the numbers of occupied coordinates in
each pair give at least $s_r$ support orbits. Thus $Q_\alpha\ge s_r$,
which proves the theorem when $n\le s_r^2/4$.

First let $r=3$. If $k\le2$, then $|P|\le4\cdot6<2^5$,
and the scalar order criterion applies. Otherwise $N=\F_2^3$,
so we may take $L=1$. Lemma~\ref{lem:v32-pair-radicals} gives
\[
 Q_\alpha\ge(1+\sqrt{n/2})^3/6.
\]
At $n=s_3^2/4=25$, its ratio to $2\sqrt n=10$ exceeds
$(9/2)^3/60=729/480>1$, since $5/\sqrt2>7/2$.
The ratio increases for $n\ge25$.

Now assume $r\ge4$ and set $L=\lceil\log_2r\rceil$.
Lemma~\ref{lem:v32-pair-radicals}, $k\le r$, and
$|T|\le3^{r-1}$ give
\[
 Q_\alpha\ge\frac{(1+\sqrt{n/2^L})^r}{3^{r-1}}.
\]
For $x=\sqrt{n/2^L}$, the ratio to $2\sqrt n$ is increasing
whenever $(r-1)x>1$. This holds at $n=s_r^2/4$ and above, since
$2^L<2r$ and $s_r>2\sqrt{2r}$. It therefore suffices to prove
\begin{equation}\label{eq:v32-pair-endpoint}
 \frac{(1+s_r/(2\sqrt{2^L}))^r}{s_r3^{r-1}}>1.
\end{equation}
For $r=4$, this is $19^4>15\cdot27\cdot4^4$.
For $r=5$, use $\sqrt8<3$; the resulting sufficient comparison is
$9^5>21\cdot81\cdot2^5$.

For $r\ge6$, replace $2^L$ by $2r$ and define
\[
 B_r=1+\frac{s_r}{2\sqrt{2r}}.
\]
The sequence $B_r$ increases. At six, $\sqrt{12}<7/2$ gives
$B_6>5$, and $5^6>28\cdot3^5$. Moreover,
\[
 \frac{B_{r+1}^{r+1}/(s_{r+1}3^r)}
      {B_r^r/(s_r3^{r-1})}
 >\frac{B_r}{3}\frac{r+1}{r+3}
 >\frac53\frac79>1.
\]
Here $s_{r+1}/s_r=(r+3)/(r+1)\le9/7$.
Thus \eqref{eq:v32-pair-endpoint} holds for every $r\ge6$ as
well. This proves the theorem.
\end{proof}

In particular, the theorem applies to the even-weight pair kernel
$N=\{(u_1,\ldots,u_r):\sum_i u_i=0\}$ for every $r\ge3$.
It contains no individual pair swap, but two double swaps whose
supports intersect only at a prescribed pair give isolation depth
two. This example does not require a separate prime calculation.

\subsubsection{Four-point blocks}
\begin{lemma}\label{lem:v31-four-kernel}
Suppose that $P$ preserves $r\ge2$ four-point blocks and that the
stabilizer of a block induces $A_4$ or $S_4$. Let $N$ be the kernel on
the blocks. Then either $V_4^r\le N$ or $|N|\le24^{r/2}$.
\end{lemma}
\begin{proof}
Each projection $N_i$ is normal in its local group. If $N_i\le V_4$,
transitivity gives $|N|\le4^r$. Otherwise all $N_i$ contain $A_4$.
Let $E=N\cap V_4^r$ and $M=N/E\le S_3^r$. Each projection of $E$
is all of $V_4$. For if one projection were trivial, $N_i$ would be a
quotient of $M$. The normal three-group $J=M\cap C_3^r$ has two-group
quotient; its image in $N_i\in\{A_4,S_4\}$ must be trivial. This
would make $N_i$ a two-group, a contradiction.

Every projection of $J$ onto a local $C_3$ is nonzero. Regard the
local $V_4$ as an irreducible two-dimensional $\F_2J$-module. Partition
the coordinates into its $k$ isomorphism classes, of sizes $b_j$.
Equivalently, their nonzero functionals $J\to\F_3$ agree up to sign
within a class. Semisimplicity decomposes $E$ across these classes.
If $E$ contains one coordinate $V_4$, transitivity gives $E=V_4^r$.
Otherwise each isotypic part has dimension at most $2(b_j-1)$.
Subdirectness of $E$ rules out $b_j=1$, so $k\le r/2$ and
$|E|\le4^{r-k}$.
The coordinate functionals give $|J|\le3^k$. Every sign vector from
$M/J$ is constant on each isomorphism class, because it preserves the
relations between those functionals. Thus $|M/J|\le2^k$, and
\[
 |N|\le4^{r-k}6^k\le24^{r/2}.
\]
The argument does not require either extension to split.
\end{proof}

\begin{theorem}\label{thm:v31-four-blocks}
Suppose that $P$ preserves a system of four-point blocks whose block
stabilizers induce $A_4$ or $S_4$. Then
$Q_\alpha(K,\F_p^t)\ge2\sqrt{p-1}$.
In particular this holds when a minimal nontrivial permutation block
has size four.
\end{theorem}
\begin{proof}
One block is Proposition~\ref{prop:t4}. Suppose there are $r\ge2$
blocks and let $T$ be the induced group on them. Set $\delta=24^{1/3}$.
If $|N|\le24^{r/2}$, then
\[
 |P|\le24^{r/2}\delta^{r-1}<2^{4r-1},
\]
since $16^6>24^5$ and $\delta>2$. The scalar order criterion applies.
By Lemma~\ref{lem:v31-four-kernel}, only $V_4^r\le N$ remains.

First suppose that an odd prime $\ell$ divides $n$. On its scalar
primary component, the independently supported Klein four groups
have three nontrivial cyclic eigenspaces per block. These are
orthogonal to one another and to the fixed part, and lie in the global
radical. The normalizer permutes the three eigenspaces on a block
transitively. Thus either all scalars on that block are constant, or
the radical contains its supported order-$\ell$ augmentation subgroup.
The fixed scalar components on different blocks may remain correlated.
For $j\ge0$ set
\[
 F_j(\ell)=\frac{(\ell+1)^j+\ell-1}{\ell}.
\]
In the refined adjacent-support sum, a constant block contributes
index factors $\ell^{\max(s-1,0)}$, and an augmentation block contributes
radical factors $\ell^{\max(z-1,0)}$. Summing over the supports gives
$F_3(\ell)$ on the block containing the distinguished coordinate and
$F_4(\ell)$ on every other block. Consequently
\[
 Q_\alpha(K,V)\ge
 \frac{2F_3(\ell)F_4(\ell)^{r-1}}{24^r|T|}\sqrt n
 \ge2\frac{22}{24}\left(\frac{86}{24\delta}\right)^{r-1}\sqrt n
 >2\sqrt n.
\]
For the last inequality, $86^3>24^4$ and $473^3>144^3\cdot24$.
These verify respectively that the base exceeds one and that the
coefficient is already greater than one when $r=2$.

It remains that $n$ is a power of two. Identify $A$ additively with
$\mathbb Z/n\mathbb Z$. Fix a four-point block, let
$E\cong V_4$ be its supported regular group, and for each nontrivial
sign character $\chi$ set
\[
 T_\chi=\sum_{x\in E}\chi(x)x.
\]
These are self-adjoint endomorphisms of $D$ with cyclic images,
supported on the block. Each image is $J_\chi u_\chi$, where $u_\chi$
is its sign vector. The block normalizer makes the three ideals
$J_\chi$ equal; denote the common ideal by $J$.
Let $I$ be the ideal generated by all coordinate differences in the
projection of $D$ onto this block, and set $m=|I|$. Each signed sum is
a sum of coordinate differences, and twice each coordinate difference
is a sum or difference of two signed sums. Thus $J\le I$ and $2I\le J$.
The initial observation gives $2J u_\chi\le\rad\beta$. The three sign
vectors span a lattice containing twice every coordinate difference
vector. It follows that
\[
 8I\{(x_1,x_2,x_3,x_4):x_1+x_2+x_3+x_4=0\}
 \le\rad\beta
\]
with support on this block. Here $8I$ means multiplication of the
cyclic ideal by eight. Let $R=|8I|\ge m/8$ and $U=n/m$.
Transitivity makes these orders independent of the block.

On a support meeting the block in $s$ coordinates, the scalar index
is at least $U^{\max(s-1,0)}$, since all coordinates agree modulo $I$.
The supported radical subgroup contributes at least
$R^{\max(3-s,0)}$. Multiplying these legitimate bounds across blocks
and summing supports yields
\[
 Q_\alpha(K,V)\ge
 \frac{\bigl(R^3+4R^2+6UR+4U^2+U^3\bigr)^r}{24^r|T|}.
\]
Since $UR\ge n/8$, the expression in parentheses is at least
$2(UR)^{3/2}\ge n^{3/2}/(8\sqrt2)$. If $n\ge256$, the bound
$|T|<3^{r-1}$ gives
\[
 Q_\alpha(K,V)>
 3\left(\frac{n^{3/2}}{576\sqrt2}\right)^r
 \ge\frac{n^3}{221184}>2\sqrt n.
\]
The base exceeds one at $256$, and the last comparison follows from
$256^5>442368^2$, then persists.
If $p=n+1$ is prime and $n$ is a power of two below $256$, then
$n=2,4,16$: an exponent with an odd divisor would factor $n+1$.
The $4r+1\ge9$ support cardinalities settle these three values.
This completes the proof.
\end{proof}

\subsubsection{Eight-point blocks}
The same distinction between a small coupled kernel and independent
local normal subgroups also settles minimal blocks of size eight.

\begin{lemma}\label{lem:v32-eight-kernel}
Suppose that a solvable transitive permutation group $P$ preserves
$r\ge2$ blocks of size eight, and that the stabilizer of each block
induces a primitive group. Let $N$ be the kernel on the blocks, and
let $E_i\cong C_2^3$ be the regular normal subgroup of the local
primitive group on block $i$. Then
\[
 E_1\times\cdots\times E_r\le N
 \qquad\hbox{or}\qquad |N|\le168^{r/2}.
\]
\end{lemma}
\begin{proof}
A primitive solvable group $H$ of degree eight is $C_2^3\rtimes L$
with $L\le\GL(3,2)$ irreducible. The group $L$ has no nontrivial
normal two-subgroup, since its fixed space in characteristic two
would be nonzero and $L$-invariant. It has no nontrivial normal
three-subgroup either: such a subgroup would have order three,
and its one-dimensional fixed space would be $L$-invariant. Since $|\GL(3,2)|=168$ and
$L$ is solvable, its nontrivial Fitting subgroup must therefore have
order seven. The centralizer of this irreducible cyclic group is
$\F_8^*$ and its normalizer is $\GammaL_1(8)$, of order $21$.
Thus $L=C_7$ or $C_7\rtimes C_3$, and $|H|\le168$.

Let $N_i$ denote a coordinate projection of $N$. Each $N_i$ is
normal in its local primitive group. If $N_i$ is contained in its
regular subgroup $E_i$, transitivity gives $|N|\le8^r<168^{r/2}$.
Otherwise $N_i$ contains $E_i\rtimes C_7$. Indeed every nontrivial
normal subgroup contains $E_i$, and a nontrivial normal subgroup of
$C_7$ or $C_7\rtimes C_3$ contains $C_7$.

Set $E=N\cap\prod_i E_i$ and $M=N/E\le(C_7\rtimes C_3)^r$.
Every projection of $E$ is $E_i$: it is an invariant subspace of
$E_i$, and if it were zero then the even-order group $N_i$ would
be a quotient of the odd-order group $M$. Let
$J=M\cap C_7^r$. Every projection of $J$ is $C_7$, since $M/J$
is a three-group.

Over $\F_2$, each $E_i$ is an irreducible three-dimensional
$J$-module. Write its nonzero character over $\F_8$ as a functional
$\mu_i:J\to\F_7$, with the choices $\mu_i,2\mu_i,4\mu_i$
defining the same $\F_2J$-module. Partition the $r$ coordinates into
its $k$ isomorphism classes, of sizes $b_1,\ldots,b_k$.
As $|J|$ is odd, $E$ splits into its intersections with these
isotypic components. If $E$ contains one coordinate $E_i$,
transitivity gives $E=\prod_i E_i$. Otherwise each isotypic
intersection is proper and has order at most $8^{b_j-1}$.
Subdirectness rules out $b_j=1$. Hence
\[
 k\le r/2,\qquad |E|\le8^{r-k}.
\]
One $\mu_i$ from each class determines all the coordinates of $J$,
so $|J|\le7^k$. An element of $M/J\le C_3^r$ acts on the
functionals by coordinatewise powers of two. Preserving a relation
$\mu_i=2^a\mu_j$ forces its two powers to agree modulo three.
Consequently $|M/J|\le3^k$, and
\[
 |N|\le8^{r-k}21^k\le168^{r/2}.
\]
Neither kernel extension is required to split.
\end{proof}

\begin{theorem}\label{thm:v32-eight-blocks}
Suppose that the coordinate image of the scalar monomial action
preserves $r\ge2$ blocks of size eight, with primitive action induced
by every block stabilizer. Then
\[
 Q_\alpha(K,\F_p^{8r})\ge2\sqrt{p-1}
\]
for every global factor set. In particular, the conclusion holds
whenever a minimal nontrivial permutation block has size eight.
\end{theorem}
\begin{proof}
Proper scalar images satisfy
Proposition~\ref{prop:v30-scalar-order}. Assume that the
scalar subgroup $D$ is subdirect in $A^{8r}$, with $A=\F_p^*$
and $n=p-1$. Let $T$ be induced on the $r$ blocks. If
$|N|\le168^{r/2}$, then
\[
 |P|\le168^{r/2}3^{r-1}<2^{8r-1},
\]
since $3\sqrt{168}<256$. The scalar order criterion applies.
Lemma~\ref{lem:v32-eight-kernel} therefore leaves only the case
$\prod_i E_i\le N$.

Suppose that an odd prime $\ell$ divides $n$. On the $\ell$-primary
scalar component, the seven nontrivial sign projections of a
supported $E_i$ have cyclic images supported on block $i$.
Their denominators are eight, which is invertible on this component.
Distinct sign spaces are orthogonal for the invariant commutator
form, and its restriction to each cyclic space is trivial. Each
nontrivial sign image consequently lies in the global radical.
The local $C_7$ permutes the seven nontrivial sign characters
transitively. Thus either the scalar coordinates on this block
are constant, or the radical contains its supported order-$\ell$
augmentation subgroup. Fixed scalar parts on different blocks
may remain correlated.

With $F_j(\ell)=((\ell+1)^j+\ell-1)/\ell$, the refined
adjacent-support sum therefore gives
\[
 Q_\alpha(K,V)\ge
 \frac{2F_7(\ell)F_8(\ell)^{r-1}}{168^r|T|}\sqrt n.
\]
Here $F_7(\ell)\ge F_7(3)=5462>168$ and
$F_8(\ell)\ge F_8(3)=21846>3\cdot168$. Since
$|T|\le3^{r-1}$, the desired inequality follows.

It remains that $n$ is a power of two. Work additively in
$A=\mathbb Z/n\mathbb Z$. Fix a block, index its coordinates by
$E_i$, and for each nontrivial sign character $\chi$ define
\[
 U_\chi=\sum_{x\in E_i}\chi(x)x.
\]
This self-adjoint operator vanishes off its block and has a cyclic
image $J_\chi u_\chi$, where $u_\chi$ is the sign vector.
The local $C_7$ makes all seven ideals $J_\chi$ equal to an ideal
$J$. Let $I$ be generated by all coordinate differences of the
projection of $D$ onto this block, and set $m=|I|$.
The integer sign identities give
\[
 J\le I,\qquad4I\le J,\qquad
 4(e_a-e_b)\in\langle u_\chi:\chi\ne1\rangle_{\mathbb Z}
 \quad(a,b\in E_i).
\]
For example, subtracting the two sign-inversion formulas and dividing
the resulting integer identity by two gives
$4(v_a-v_b)$ as an integer sum of the seven signed sums.
The last inclusion follows from the same identity on coordinate
vectors. The cyclic-image observation gives
$2J u_\chi\le\rad\beta$. Therefore
\[
 32I\{(x_1,\ldots,x_8):\textstyle\sum_i x_i=0\}
       \le\rad(\beta|_D)
\]
with support on this block. Set $R=|32I|\ge m/32$ and $U=n/m$.
Transitivity makes these orders independent of the block.

For a support meeting a block in $s$ coordinates, the scalar
index is at least $U^{\max(s-1,0)}$, while the supported radical
subgroup has order at least $R^{\max(7-s,0)}$. Define
\[
 B=\sum_{s=0}^8\binom8s
         U^{\max(s-1,0)}R^{\max(7-s,0)}.
\]
In the refined adjacent-support sum, keep these factors on the
$r-1$ blocks not containing the distinguished coordinate, and
retain only one on the first block. Its other seven coordinates
supply $2^7$ choices. Thus
\[
 Q_\alpha(K,V)\ge
 2\sqrt n\,\frac{128}{168}
          \left(\frac{B}{3\cdot168}\right)^{r-1}.
\]
The two extreme terms give
\[
 B\ge U^7+R^7\ge2(UR)^{7/2}\ge2(n/32)^{7/2}.
\]
For $n\ge256$, this is greater than $2048$, and
$128\cdot2048>3\cdot168^2$. The coefficient of $2\sqrt n$
is therefore greater than one for every $r\ge2$.
If $n<256$ is a power of two and $n+1=p$ is prime, then
$n=2,4,16$. The $8r+1\ge17$ support cardinalities cover all
three possibilities. This proves the theorem.
\end{proof}

\begin{corollary}\label{cor:v31-scalar-remainder}
If a scalar monomial action satisfies
$Q_\alpha(K,\F_p^t)<2\sqrt{p-1}$, then its common scalar coordinate
image is $\F_p^*$, its coordinate image $P$ is imprimitive, and
any minimal nontrivial permutation block has size
\[
 3,\quad5,\quad\hbox{or }9.
\]
Moreover $|P|>2^{t-1}$ and $s(P)<2\sqrt{p-1}$.
\end{corollary}
\begin{proof}
The proper scalar images, primitive coordinate images, and the two
final inequalities follow from Proposition~\ref{prop:v30-scalar-order},
Theorem~\ref{thm:v31-primitive-scalar}, and the ordinary support
bound. Minimal blocks of sizes two, four, and eight are covered by
Theorems~\ref{thm:v32-all-pairs}, \ref{thm:v31-four-blocks}, and
\ref{thm:v32-eight-blocks}, respectively.

Let $H$ be the primitive group on a minimal block of size $b\ge5$,
where $b\notin\{5,8,9\}$, and let $r\ge2$ be the number of blocks.
We claim $3|H|<2^b$. For $b=7,11$ use $|H|\le b(b-1)$;
no other prime-power degree below thirteen lies in this range.
For $b\ge13$, use $|H|<(7/20)b^{13/4}$. The endpoint follows from
\[
 (20\cdot2^{13})^4>21^4\cdot13^{13},
\]
and $2^b/b^{13/4}$ increases for integers $b\ge13$, since
$2(13/14)^4>1$. If $T$ is induced on the blocks, the wreath
embedding gives
\[
 |P|\le |H|^r|T|<\left(\frac{2^b}{3}\right)^r3^{r-1}
 =\frac{2^t}{3}<2^{t-1}.
\]
The scalar order criterion proves the bound in this range also.
The three block sizes in the corollary are treated in the
remaining subsections.
\end{proof}

\subsubsection{Odd internal blocks}\label{sec:v33-odd}
Let $K\le\F_p^*\wr S_t$ be solvable with transitive coordinate image
$P$. Proper scalar images are covered by
Proposition~\ref{prop:v30-scalar-order}, so again let
$D=K\cap(\F_p^*)^t$ be subdirect in $A^t$, where $A=\F_p^*$ and
$n=p-1$. For a prime $\ell$, let $n_\ell$ be the largest power of
$\ell$ dividing $n$. We write the cyclic scalar group additively. The factor set
on $K$ gives one $P$-invariant alternating bicharacter $\beta$ on $D$.
For a block of size $b$, write
\[
 W_b(I)=\{(x_1,\ldots,x_b)\in I^b:\textstyle\sum_i x_i=0\}
\]
when $I\le A$. A subgroup supported on a block means a subgroup of
$D$ with that support, rather than merely a subgroup of the corresponding
projection.

\begin{lemma}\label{lem:v33-support-polynomial}
Suppose that $P$ preserves $r\ge2$ blocks of size $b\ge2$. On a fixed
scalar primary component of order $a$, suppose the coordinate
 differences of the projection of $D$ generate a subgroup $I$ of
order $m$, and a supported subgroup $W_b(R_0)$ lies in the global
radical, where $R_0\le I$ has order $R$. Suppose these statements
hold on every block, with the same orders. Set $U=a/m$ and
\[
 B_b(U,R)=\sum_{s=0}^b\binom bs
                 U^{\max(s-1,0)}R^{\max(b-1-s,0)}.
\]
Then
\begin{equation}\label{eq:v33-support-polynomial}
 Q_\alpha(K,V)\ge
 \frac{2^b B_b(U,R)^{r-1}}{|P|}\sqrt n.
\end{equation}
The same statement holds using the entire cyclic scalar group in
place of a primary component. Moreover, if $x=\sqrt{UR}$, then
\begin{equation}\label{eq:v33-polynomial-lower}
 B_b(U,R)\ge2x^{b-1}+(2^b-2)x^{b-2}.
\end{equation}
\end{lemma}
\begin{proof}
A support occupying $s$ coordinates of a block has scalar projection
index at least $U^{\max(s-1,0)}$: all projected coordinates agree
modulo $I$. The supported augmentation subgroup outside that support
has order $R^{\max(b-1-s,0)}$ and lies in the restricted radical.
The index constraints multiply on disjoint blocks, regardless of
further correlations in $D$. The radical subgroups multiply because
 their supports are disjoint.

Apply the refined adjacent-support inequality from
Proposition~\ref{prop:v27-adjacent-radical}, distinguishing one
coordinate in the first block. Retain these factors on the other
$r-1$ blocks. On the first block discard only positive integer
factors; its other coordinates give $2^{b-1}$ choices. This proves
\eqref{eq:v33-support-polynomial}. Pairing the terms for $s$ and
$b-s$ by the arithmetic--geometric mean inequality proves
\eqref{eq:v33-polynomial-lower}. For the two extreme terms the
product is $(UR)^{b-1}$; for each interior pair it is $(UR)^{b-2}$.
\end{proof}

\begin{lemma}\label{lem:v33-prime-kernel}
Let $\ell$ be prime and let $N\le\AGL(1,\ell)^r$ be normalized by
a subgroup of $\AGL(1,\ell)\wr S_r$ which permutes the $r$ factors
transitively. Then either
$C_\ell^r\le N$, or $|N|\le\ell^r$. For $\ell=3$ the latter
bound can be strengthened to $|N|\le2\cdot3^{r-1}$.
\end{lemma}
\begin{proof}
Set $J=N\cap C_\ell^r$ and $M=N/J\le C_{\ell-1}^r$.
Conjugation makes $J\le\F_\ell^r$ an $M$-module. If $J$ contains
one coordinate line, transitivity gives all coordinate lines.
Otherwise partition the coordinates into the $k\ge1$ classes of
identical coordinate characters of $M$. Semisimplicity, with all
characters defined over $\F_\ell$, decomposes $J$ across these
classes. Each intersection is proper, so $|J|\le\ell^{r-k}$.
The multiplier image is constant on each class, whence
$|M|\le(\ell-1)^k$. Thus
\[
 |N|\le\ell^{r-k}(\ell-1)^k\le\ell^r.
\]
For $\ell=3$, the expression decreases with $k$, giving the
stronger bound. This proof does not assume a split extension.
\end{proof}

\subsubsection{Three-point blocks with local group $S_3$}
\begin{lemma}\label{lem:v33-independent-three}
Suppose that $P$ preserves $r\ge2$ triples, induces $S_3$ on each
triple in its block stabilizer, and contains the independent local
three-cycles. Then $Q_\alpha(K,V)\ge2\sqrt n$.
\end{lemma}
\begin{proof}
Fix a supported three-cycle $\sigma$. Set $E=\pi_\Delta(D)$ and
$U_\Delta=(\sigma-1)D$, supported on its triple $\Delta$. Let $I$
be the ideal generated by the coordinate differences of $E$.
The subgroup $U_\Delta$ is in the augmentation group and is invariant
under the induced $S_3$. On the rational augmentation plane a
transposition has determinant $-1$. Lift the restriction of $\beta$
to an alternating rational form on the inverse-image lattice of
$U_\Delta$ in that plane. Averaging over the transposition gives
zero, so $\beta|_{U_\Delta}^2=1$.

For $y\in D$, its norm $(1+\sigma+\sigma^2)y$ is orthogonal to
$U_\Delta$, and $(3-1-\sigma-\sigma^2)y\in U_\Delta$. Hence
$\beta(U_\Delta,D)^6=1$. The coordinate entries of $U_\Delta$
generate $I$. Averaging a vector $x\in U_\Delta$ over the order-two
stabilizer of coordinate $i$ gives $x_i(3e_i-\mathbf1)$.
Subtracting a translate gives $3x_i(e_i-e_j)\in U_\Delta$.
Consequently
\[
 3W_3(I)\le U_\Delta,\qquad
 18W_3(I)\le\rad(\beta|_D).
\]
These are supported inclusions. Thus in
Lemma~\ref{lem:v33-support-polynomial} we may use
$U=n/|I|$ and $R=|18I|$, so that
\[
 UR\ge\frac{n}{\gcd(n,18)},\qquad
 B_3(U,R)\ge2UR+6\sqrt{UR}.
\]
Write $B=B_3(U,R)$ and $T$ for the group on the triples.
Since $|P|\le6^r|T|$ and $|T|\le3^{r-1}$ by
\cite[Theorem~3]{Dixon}, the ratio to $2\sqrt n$ is at least
\[
 \frac23\left(\frac B{18}\right)^{r-1}.
\]
There are at least $s_r=\binom{r+3}{3}$ occupancy profiles.
For $r\ge3$, these settle $n\le100$. Otherwise $UR>50/9$ and
$B>226/9>24$, so the displayed ratio is greater than
$(2/3)(4/3)^2=32/27$.

For $r=2$, use $|P|\le72$ rather than the preceding bound.
The ten profiles settle $n\le25$. If $n/\gcd(n,18)\ge4$, then
$B\ge20$ and $4B/72>1$. For even $n>25$ with $n+1$ prime,
the only remaining value is $n=36$: the alternative $n=54$ gives
$55$, not a prime. At $n=36$, let $\delta_{ij}$ be one for $i=j$ and zero otherwise.
The ten profile sizes
\[
 (2-\delta_{ij})\binom3i\binom3j n^{i+j},
 \qquad0\le i\le j\le3,
\]
have square classes $1,6,2$ with multiplicities $4,4,2$.
An invariant set contributing one must have the square class of
$|K|$. At least six profiles therefore contribute two, giving
$Q_\alpha\ge16>12$. This finishes the proof.
\end{proof}

\begin{theorem}\label{thm:v33-three-S3}
Suppose that the transitive coordinate image $P$ preserves a partition into $r$ triples
and that the stabilizer of each triple induces $S_3$. Then
\[
 Q_\alpha(K,\F_p^{3r})\ge2\sqrt{p-1}
\]
for every factor set. The permutation kernel on the triples and the
scalar subgroup may both be coupled.
\end{theorem}
\begin{proof}
One triple is Theorem~\ref{thm:v31-primitive-scalar}. For $r\ge2$,
let $N$ be the block kernel, $T=P/N$, and $J=N\cap C_3^r$.
If $J=C_3^r$, use Lemma~\ref{lem:v33-independent-three}.
Otherwise Lemma~\ref{lem:v33-prime-kernel} gives
\[
 |N|\le2\cdot3^{r-1}<3^r.
\]
For $r=2,3,4$, respectively, this implies
$|P|\le12,108,1296$, all at most $2^{3r-1}$. The scalar order
criterion settles them. Assume $r\ge5$.

If $N=1$, the order criterion again applies. Otherwise every
coordinate projection of $J$ is $C_3$: a nontrivial normal subgroup
of the local $S_3$ contains $C_3$, while $N/J$ is a two-group.
Let $\mu_i:J\to\F_3$ be the nonzero coordinate functionals.
If proportional functionals form $k$ classes of common size $b\ge2$,
then $r=bk$ and $|J|\le3^k$. Any sign vector in $N/J$ must be
constant on a proportionality class, so $|N/J|\le2^k$. Thus
\[
 |P|\le6^k3^{r-1}<2^{3r-1},
\]
since $6\cdot3^b<8^b$ for $b\ge2$. Hence we may assume that the
$\mu_i$ are pairwise nonproportional.

Fix a triple $i$. On the elements $u\in J$ with $\mu_i(u)=1$,
each other functional is uniformly distributed on $\F_3$.
If $a$ unwanted triples remain, some such $u$ leaves at most
$\lfloor2a/3\rfloor$ of them active. Let $L(r)$ be the number of
iterations of $a\mapsto\lfloor2a/3\rfloor$ needed to take $r-1$
to zero. We can therefore choose $L=L(r)$ words whose nonzero
supports intersect only at triple $i$.

For these words define the endomorphism
\[
 Z_i=\prod_{j=1}^L(2-u_j-u_j^{-1})
\]
of $D$. Each factor is self-adjoint, and the factors commute, so $Z_i$ is
self-adjoint. It vanishes outside triple $i$
and equals $3^{L-1}(3\mathrm{id}-\mathcal J)$ on that triple, where
$\mathrm{id}$ is the identity and $\mathcal J$ is the all-one matrix. In particular, this operator
commutes with its block stabilizer.

On $E_i=\pi_i(D)$, choose lifts $x,y\in D$ of $v,w$ and define
\[
 \gamma_i(v,w)=\beta(Z_ix,y)^2.
\]
Self-adjointness proves that this is well-defined and alternating.
It is invariant under the local $S_3$. The rational-lattice averaging
argument of Lemma~\ref{lem:v31-average}, applied to $E_i\le A^3$,
gives $\gamma_i^6=1$. Therefore $12Z_i(D)\le\rad\beta$.
Let $I_i$ be the difference ideal of $E_i$. Subtracting transposed
vectors shows $W_3(I_i)\le E_i$. Consequently
\[
 12\cdot3^L W_3(I_i)\le\rad(\beta|_D)
\]
with support on triple $i$. No individual three-cycle was assumed
in this construction.

Transitivity makes the relevant orders equal on all triples.
Lemma~\ref{lem:v33-support-polynomial} gives, with
$UR\ge n/(12\cdot3^L)$ and $B=B_3(U,R)$,
\[
 \frac{Q_\alpha(K,V)}{2\sqrt n}
 \ge\frac43\left(\frac B9\right)^{r-1}.
\]
The profiles settle $n\le s_r^2/4$, where $s_r=\binom{r+3}{3}$.
Above this threshold,
\[
 UR>\frac{s_r^2}{48\cdot3^{L(r)}}>\frac54.
\]
Here $L(5),L(6),L(7),L(8)=3,4,4,4$, so the last
inequality follows directly. For all $r$, $3^{L(r)}\le r^3$.
For $1\le r\le12$ this follows directly. For $r\ge13$, use
$L(r)=1+L(\lfloor(2r+1)/3\rfloor)$ together with
$(2r+1)^3\le9r^3$. For $r\ge9$, one has $s_r^2>60r^3$:
at nine it is $48400>43740$, and $s_r^2/r^3$ increases thereafter.
These observations prove the displayed lower bound on $UR$.
It follows that $B\ge2UR+6\sqrt{UR}>9$, proving the theorem.
\end{proof}

\subsubsection{Primary scalar subgroups on five- and nine-point blocks}
\begin{lemma}\label{lem:v33-affine-primary}
Let $b=5$ or $9$. Suppose that $P$ contains a supported regular
subgroup $E$ on a block of size $b$, where $E=C_5$ or $C_3^2$,
respectively. Suppose its block stabilizer contains the local affine
action $E\rtimes L_0$, with $L_0=C_4$ or $Q_8$, respectively.
For a scalar primary component of order $a=\ell^e$, let $I$ be the
difference ideal of the projected scalar subgroup on this block.
Then the following supported inclusions hold:
\[
 \begin{array}{c|c}
 \text{condition}&\text{subgroup contained in }\rad(\beta|_D)\\\hline
 \ell\nmid b,\ \ell\text{ odd}&W_b(I)\\
 \ell=2& W_b(2I)\\
 \ell\mid b& W_b(b^3I).
 \end{array}
\]
The local complement need not itself have a supported lift in $P$.
\end{lemma}
\begin{proof}
Let $D_\ell$ be the primary component and set $U=[D_\ell,E]$,
using additive commutators. This subgroup is supported on the block,
is contained in its augmentation group, and is invariant under its
block stabilizer. The ideal generated by its coordinate entries is
exactly $I$: the regular translations give all coordinate differences.

Suppose first that $\ell\nmid b$. Averaging over $E$ gives
$D_\ell=C_{D_\ell}(E)\oplus U$, and these summands are orthogonal.
The augmentation module modulo $\ell$ is irreducible for
$E\rtimes L_0$. Indeed, over a splitting field its nontrivial
$E$-character spaces are one-dimensional, and $L_0$ permutes them
transitively. Thus an invariant subgroup of the augmentation group
over $\mathbb Z/\ell^e\mathbb Z$ is an ideal times the whole
augmentation group. Explicitly, take the least coordinate valuation,
reduce after removing that power of $\ell$, and lift a basis whose
 determinant is a unit. It follows that $U=W_b(I)$.

Since $b$ is invertible on $I$, extend the alternating form on $U$
to $I^b$ by making the constant-coordinate summand orthogonal and
isotropic. The extension is invariant under the local affine group.
The subgroup $E\rtimes\langle-I\rangle$ interchanges any prescribed
pair of coordinates, so its invariance gives $\beta|_U^2=1$.
Orthogonality to $C_{D_\ell}(E)$ proves the first two assertions.
Primary components of coprime orders are orthogonal as well.

Now let $\ell\mid b$. On the rational augmentation space there is
no invariant alternating form for $E\rtimes\langle-I\rangle$:
extend such a form by zero on the constant line and interchange
coordinate pairs. Averaging a rational lift on the inverse-image
lattice of $U$ therefore gives $\beta|_U^{2b}=1$, and hence
$\beta|_U^b=1$, since $U$ is an odd-primary group.
Let $\mathcal N=\sum_{x\in E}x$. For $y\in D_\ell$,
$\mathcal Ny$ is fixed by $E$, while $(b-\mathcal N)y\in U$.
Thus $\beta(U,D_\ell)^{b^2}=1$ and $b^2U\le\rad\beta$.

Finally $L_0$ is regular on the $b-1$ other coordinates when it
fixes one coordinate. For $x\in U$, its average without division
under that point stabilizer is $x_i(be_i-\mathbf1)$. Subtracting a
translate gives $b x_i(e_i-e_j)\in U$. The coordinate entries
generate $I$, so $W_b(bI)\le U$. Combining the inclusions yields
$W_b(b^3I)\le\rad\beta$, as required.
\end{proof}

\begin{theorem}\label{thm:v33-five-blocks}
Suppose that $P$ preserves a system of $r$ five-point blocks and the block
stabilizers induce primitive groups. Then
\[
 Q_\alpha(K,\F_p^{5r})\ge2\sqrt{p-1}.
\]
In particular every minimal five-point block system is covered, with
arbitrary coupled permutation and scalar kernels.
\end{theorem}
\begin{proof}
One block is Theorem~\ref{thm:v31-primitive-scalar}. Let $r\ge2$,
let $N$ be the block kernel, and let $T=P/N$. The local primitive
group $H$ lies in $\AGL(1,5)$. If $|H|\le10$, then
$|P|\le10^r3^{r-1}<2^{5r-1}$, so the scalar order criterion applies.
Otherwise $H=\AGL(1,5)$. If the supported product $C_5^r$ is absent,
Lemma~\ref{lem:v33-prime-kernel} gives $|N|\le5^r$ and the same
criterion applies. We may assume $C_5^r\le P$.

Apply Lemmas~\ref{lem:v33-affine-primary} and
\ref{lem:v33-support-polynomial} to one primary scalar component.
Writing $B=B_5(U,R)$, they give
\[
 \frac{Q_\alpha(K,V)}{2\sqrt n}
 \ge\frac{16}{20}\left(\frac B{60}\right)^{r-1}.
\]
This exceeds one if $B>75$. By \eqref{eq:v33-polynomial-lower},
this holds as soon as $UR\ge3$; indeed then $B\ge18+90\sqrt3>75$.
An odd prime other than five dividing $n$ supplies $UR\ge3$.
The two-primary part supplies $UR\ge n_2/2$, so $8\mid n$ suffices.
The five-primary part supplies $UR\ge n_5/125$, so $5^4\mid n$
also suffices.

Outside these cases, $n=2^a5^b$ with $1\le a\le2$ and
$0\le b\le3$. The values for which $n+1$ is prime are
\[
 n=2,4,10,100,250.
\]
The at least $\binom{r+5}{5}\ge21$ profiles settle the first four,
and also $250$ when $r\ge3$. Thus only $n=250,r=2$ remains.

Here $C_5^2\le P\le\AGL(1,5)\wr S_2$, so $|P|\mid800$.
The group $P$ interchanges any two prescribed coordinates. Within
one block use its affine reflection; between blocks compose a
block-swapping element with the two independent translations.
If $P$ is proper, $|P|\le400$ and $\gcd(250,|P|)\le50$.
Lemma~\ref{lem:v31-average} with $F=P$ proves the assertion since
\[
 6^{10}-1>400^2\cdot250.
\]
If $P$ is the full wreath product, take the diagonal dihedral group
of order ten together with the pure block swap. Their product has
order twenty and interchanges any prescribed pair. The same lemma
applies with $g=\gcd(250,20)=10$, because
\[
 26^{10}-1>800^2\cdot250.
\]
This completes the proof for every odd prime.
\end{proof}

\subsubsection{Nine-point blocks}
\begin{lemma}\label{lem:v33-nine-kernel}
Suppose that $P$ preserves $r\ge2$ blocks of size nine with primitive
local group $H=\F_3^2\rtimes L$, where
$L=\SL(2,3)$ or $\GL(2,3)$. Let $N$ be the kernel on the blocks,
and write $E_i\cong C_3^2$ for the local regular subgroup. Then
\[
 \prod_i E_i\le N\qquad\text{or}\qquad |N|\le864^{r/2}.
\]
\end{lemma}
\begin{proof}
In $L$, every normal subgroup not contained in its scalar center
contains the normal $Q_8$. This follows from
$L/Z(L)=A_4$ or $S_4$ and the commutator argument of
Lemma~\ref{lem:v28-quaternion-normal}. The normal subgroups containing
$Q_8$ are $Q_8$, $\SL(2,3)$, and, when applicable, $\GL(2,3)$.
Each has trivial normal three-subgroup.

Each projection $N_i$ is normal in $H$. Every nontrivial normal
subgroup of $H$ contains $E_i$: otherwise it centralizes $E_i$
and is contained in $C_H(E_i)=E_i$, a contradiction. If its image in $L$ is
central, then $|N|\le18^r<864^{r/2}$. Otherwise every $N_i$
contains $E_i\rtimes Q_8$. Set $E=N\cap\prod_iE_i$ and
$M=N/E\le L^r$, and let $J=M\cap Q_8^r$.
Every subgroup of $S_3^r$ has a normal three-subgroup with elementary
abelian two-group quotient; its quotients have the same property.
We use this observation for $M/J\le S_3^r$.

The projection of $E$ on each $E_i$ is all of $E_i$. Otherwise its
irreducibility under the local group makes that projection zero, and
$N_i$ is a quotient of $M$. The image of the normal two-group $J$
would be trivial, since $N_i$ has no nontrivial normal two-subgroup.
It would follow that $N_i$ is a quotient of $M/J$, contrary to its
quotient containing $Q_8$ modulo its normal three-subgroup $E_i$.

Every projection of $J$ is $Q_8$ as well. If all projections of $M$
are $Q_8$, this is immediate. Otherwise they are $\SL(2,3)$ or
$\GL(2,3)$. A projection of $J$ contained in the scalar center would
make the corresponding quotient a quotient of $M/J$. But that
quotient has trivial normal three-subgroup and is not an elementary
abelian two-group. This is impossible.

The $E_i$ are therefore absolutely irreducible two-dimensional
$\F_3J$-modules, each with endomorphism ring $\F_3$: the quaternion
matrices span $M_2(\F_3)$. Partition them into $k$ isomorphism classes
of sizes $b_j$. Semisimplicity decomposes $E$ over these classes.
Unless $E$ contains one entire coordinate $E_i$, each intersection
has dimension at most $2(b_j-1)$. Subdirectness rules out $b_j=1$,
so $k\le r/2$ and $|E|\le9^{r-k}$. If a whole coordinate is
contained, transitivity gives $E=\prod_i E_i$ and we are done.

For the other case, choose one coordinate in each isomorphism class
and identify the $J$-actions within that class. If $m\in M$, its
coordinate matrices normalize these identical actions. After its
matrix on the chosen coordinate is specified, each other matrix in
that class differs from it by a scalar centralizing $Q_8$, hence by
one of the two elements of $\F_3^*$. There are at most $48$ choices
on each chosen coordinate. Consequently
\[
 |M|\le48^k2^{r-k},\qquad
 |N|\le18^{r-k}48^k\le864^{r/2}.
\]
No independence of either kernel was assumed.
\end{proof}

\begin{theorem}\label{thm:v33-nine-blocks}
Suppose that $P$ preserves $r$ nine-point blocks with primitive local
permutation groups. Then
\[
 Q_\alpha(K,\F_p^{9r})\ge2\sqrt{p-1}.
\]
In particular, this holds for every minimal nine-point block system.
\end{theorem}
\begin{proof}
One block is Theorem~\ref{thm:v31-primitive-scalar}. Suppose $r\ge2$.
A solvable primitive group of degree nine is $\F_3^2\rtimes L$ with
$L\le\GL(2,3)$ irreducible. If $|L|\le16$, then
$|P|\le144^r3^{r-1}<2^{9r-1}$ and the scalar order criterion applies.
The only larger divisors of $48$ are $24$ and $48$. An index-two
subgroup of $\GL(2,3)$ contains its order-three elementary matrices,
which generate $\SL(2,3)$; hence $L$ is $\SL(2,3)$ or $\GL(2,3)$.
Let $N$ be the block kernel. If $|N|\le864^{r/2}$, then again
\[
 |P|\le864^{r/2}3^{r-1}<2^{9r-1}.
\]
Lemma~\ref{lem:v33-nine-kernel} leaves only the independent local
regular groups $\prod_iE_i\le N$.

The local $Q_8$ acts regularly on the eight nonzero vectors of
$\F_3^2$, and also on its eight nonzero dual vectors. Thus
Lemma~\ref{lem:v33-affine-primary} applies. For
$B=B_9(U,R)$ the support estimate gives
\[
 \frac{Q_\alpha(K,V)}{2\sqrt n}
 \ge\frac{256}{432}\left(\frac B{1296}\right)^{r-1}.
\]
It suffices that $B>2187$. If $UR\ge2$, then
\[
 B\ge32+4080\sqrt2>4112>2187,
\]
and the coefficient is already greater than one at $r=2$ and
increases thereafter. An odd prime other than three dividing $n$
gives $UR\ge5$. If $4\mid n$, the two-primary part gives
$UR\ge n_2/2\ge2$. If $3^7\mid n$, the three-primary part gives
$UR\ge n_3/729\ge3$.

It remains that $n=2\cdot3^a$ with $0\le a\le6$. For $r\ge3$
the at least $\binom{r+9}{9}\ge220$ profiles exceed $2\sqrt n$.
For $r=2$, the $55$ profiles settle $a\le5$. Thus only $n=1458$
remains. No primality assertion about $n+1$ is needed for the
following bound.

Let $Q$ be a Sylow two-subgroup of $P$ and set $F=E_1E_2Q$.
Here the stabilizer of a block is $N$, so its projection onto each
block is the full local group. Thus $Q\cap N$ projects onto a Sylow
two-subgroup of that local group, and contains an element whose affine action on either prescribed
block has linear part $-I$. Also $Q$ contains a block-swapping
element. The independent translations then show that $F$ interchanges
any prescribed pair of coordinates: use $-I$ within a block, and
adjust the two images independently between blocks.
The three-part of $|F|$ is exactly $|E_1E_2|=81$, so
\[
 \gcd(1458,|F|)=162,\qquad |P|\le2\cdot432^2=373248.
\]
Lemma~\ref{lem:v31-average} therefore proves the required bound because
\[
 10^{18}-1>1458\cdot373248^2.
\]
This completes all nine-point cases.
\end{proof}

\begin{corollary}\label{cor:v33-scalar-remainder}
A scalar monomial action not covered by the proved statements must
have full scalar coordinate image $\F_p^*$ and an imprimitive
coordinate group $P$. Every minimal nontrivial permutation block
has size three, and its stabilizer induces the cyclic group $C_3$,
not $S_3$. Writing $t=3r$ for such a block system, one has
$r\ge12$, and the wreath embedding places $P$ inside $C_3\wr T$,
where $T$ is solvable and transitive of degree $r$. Moreover
\[
 |P|>2^{t-1},\qquad s(P)<2\sqrt{p-1}.
\]
\end{corollary}
\begin{proof}
Corollary~\ref{cor:v31-scalar-remainder} leaves only sizes three,
five, and nine. Theorems~\ref{thm:v33-five-blocks} and
\ref{thm:v33-nine-blocks} exclude the last two. In degree three the
local primitive group is $C_3$ or $S_3$, and
Theorem~\ref{thm:v33-three-S3} excludes $S_3$. The order and support
conditions were already necessary in that corollary.

To justify $r\ge12$, the following upper bounds apply to solvable
transitive groups $T$ of degree $r\le11$:
\[
\begin{array}{c|rrrrrrrrrr}
 r&2&3&4&5&6&7&8&9&10&11\\\hline
 |T|\text{ at most}&2&6&24&20&72&42&1152&1296&800&110.
\end{array}
\]
In prime degree use $r(r-1)$. The other bounds follow from the
primitive affine order bounds and the possible minimal block sizes:
for degrees $6,8,9,10$ these are, respectively, $2,3$; $2,4$;
$3$; and $2,5$. In degree eight the primitive bound is at most
$224$, and in degree nine it is at most $432$. Each table entry
satisfies $3^r|T|\le2^{3r-1}$. Since $P\le C_3\wr T$, this would
contradict the necessary order condition. One block is already covered
by the primitive-coordinate theorem.
\end{proof}

\subsubsection{Cyclic three-point blocks}
The cyclic augmentation plane need not have trivial alternating form.
Instead, we use the action on the set of triples and then form signed
sums on a system of four triples.

\begin{lemma}\label{lem:v34-cyclic-top}
Suppose that $P\le C_3\wr T$ is solvable and transitive on $3r$
points, where $T$ is its induced action on the $r$ triples. If
$|P|>2^{3r-1}$, then $T$ is imprimitive and the action induced by
the stabilizer of any minimal nontrivial block of $T$ is $S_4$
on four points.
\end{lemma}
\begin{proof}
The kernel of $P\to T$ has order at most $3^r$. We use
$|R|\le3^{a-1}$ for a solvable permutation group of degree $a$
\cite[Theorem~3]{Dixon}.
If $T$ is primitive of degree $r\in\{2,3,4,5,7\}$, use
$|T|\le2,6,24,20,42$, respectively. In each case
$3^r|T|\le2^{3r-1}$. Degree one is immediate.
For a primitive group $H$ of degree $b\ge8$,
\cite[Corollary~3.3]{Wolf} gives
\[
 |H|<\frac7{20}b^{13/4},\qquad 3|H|<(8/3)^b.
\]
The second inequality at $b=8$ follows from
$20^4 8^{32}>21^4 3^{32}8^{13}$; the ratio thereafter is greater
than $(8/3)(8/9)^4>1$. This also excludes primitive $T$ of larger
degree.

If $T$ is imprimitive, let $b$ be a minimal block size, let $H$ be
the primitive group induced on that block, and let $u=r/b$.
The inequality $3|H|<(8/3)^b$ holds for $b=2,3,5,7$, using the
same small-degree orders, and for all $b\ge8$. It holds at $b=4$
when $H=A_4$, but need not hold when $H=S_4$. In every case where
it holds, the wreath embedding gives
\[
 |P|\le3^{bu}|H|^u3^{u-1}
       <\frac{8^{bu}}3<2^{3r-1}.
\]
There is no other primitive solvable group of degree four. This
proves the lemma.
\end{proof}

\begin{lemma}\label{lem:v34-twelve-radical}
Let $P\le C_3\wr T$ act transitively on $12u$ coordinates, where
$u\ge2$. Suppose that $T$ preserves $u$ four-point blocks, induces
$S_4$ on each, and contains the product of their supported regular
Klein four groups. Write $J=P\cap C_3^{4u}$. Unless
$|P|\le2^{12u-1}$, the following conclusions hold after conjugating
by an element of the ambient $C_3^{4u}$.

For every block $\Delta$ consisting of four triples, $P$ contains
the pure regular Klein four group on those triples and the supported
rotation subgroup
\[
 J_\Delta=\{(a_1,a_2,a_3,a_4)\in\F_3^4:
                         a_1+a_2+a_3+a_4=0\}.
\]
Let $D\le(\mathbb Z/n\mathbb Z)^{12u}$ be an arbitrary
$P$-invariant subgroup and let $\beta$ be a $P$-invariant alternating
bicharacter on $D$. On $\Delta$ write $s_j(x)$ for the sum of the
three coordinates in its $j$th triple. Let $I$ be the subgroup of
$\mathbb Z/n\mathbb Z$ generated by all
$s_i(x)-s_j(x)$, for $x\in D$ and $i,j\in\{1,2,3,4\}$.
Then $D$ contains, in $\rad\beta$, the supported subgroup
\begin{equation}\label{eq:v34-supported-mean}
 \{(a_1,a_1,a_1,\ldots,a_4,a_4,a_4):
       a_j\in72I,\quad a_1+a_2+a_3+a_4=0\}.
\end{equation}
\end{lemma}
\begin{proof}
Let $E$ be the product of the regular Klein four groups in $T$.
The preimage of $E$ in $P$ has normal three-subgroup $J$ and
quotient $E$, so Schur--Zassenhaus supplies a complement. Its lift
to $C_3^{4u}\rtimes E$ is a cocycle with values in $\F_3^{4u}$.
Averaging over the two-group $E$ makes this cocycle a coboundary.
Conjugating by an ambient rotation therefore makes the whole
complement pure. This is a conjugation of the original permutation
action, not an enlargement of $P$.

Regard $J$ as an $E$-invariant subspace of $\F_3^{4u}$. The three
nontrivial sign projections for one local Klein four group are
one-dimensional and supported on its four positions. Their
coefficients have denominator four, invertible in $\F_3$.
The local $S_4$ permutes these three sign spaces transitively.
Consequently either $J$ is constant on that four-point block or
it contains all three sign lines, whose sum is $J_\Delta$.
Transitivity on the four-point blocks makes the alternative uniform.
If $J$ is constant on every block, then $|J|\le3^u$, whence
\[
 |P|\le3^u24^u3^{u-1}<2^{12u-1}.
\]
Thus only the second alternative needs consideration.

Index the four triples in $\Delta$ by its regular Klein four group
$E_\Delta$. For a nontrivial sign character $\chi$ define the
endomorphism of $D$
\[
 U_\chi=\left(\sum_{a\in J_\Delta}a\right)
               \left(\sum_{e\in E_\Delta}\chi(e)e\right).
\]
Both factors are self-adjoint for $\beta$, and they commute because
$E_\Delta$ normalizes $J_\Delta$. Thus $U_\chi$ is self-adjoint.
It vanishes off $\Delta$. On $\Delta$, if $v_\chi$ has value
$\chi(j)$ on all three positions of triple $j$, direct summation gives
\begin{equation}\label{eq:v34-rank-one-operator}
 U_\chi x=9\left(\sum_{j=1}^4\chi(j)s_j(x)\right)v_\chi.
\end{equation}
Indeed each coordinate has nine preimages under the $27$ rotations
in $J_\Delta$. In particular $U_\chi(D)$ is cyclic, so the
self-adjoint cyclic-image observation gives $2U_\chi(D)\le\rad\beta$.

Let $I_\chi$ be the image on $D$ of the signed sum in
\eqref{eq:v34-rank-one-operator}. The induced $S_4$-action on the
four triple sums makes all three $I_\chi$ equal; denote their
common value by $I_0$. Each signed sum is a sum of differences,
and twice each difference is a sum or difference of two signed
sums. Hence $I_0\le I$ and $2I\le I_0$. We have proved
$18I_0v_\chi\le\rad\beta$, and therefore
$36Iv_\chi\le\rad\beta$.
The three sign vectors on four positions generate a lattice
containing $2(e_i-e_j)$ for every $i,j$. Their triply repeated
versions consequently give \eqref{eq:v34-supported-mean}.
All these images lie in $D$, since their defining operators are
integer sums of the permutation operators arising from $P$.
\end{proof}

\begin{theorem}\label{thm:v34-cyclic-triples}
Let $p$ be odd and let $K\le\F_p^*\wr S_{3r}$ be solvable with
transitive coordinate image $P$. Suppose that $P$ preserves $r$
triples and each triple stabilizer induces $C_3$ on its triple.
Then
\[
 Q_\alpha(K,\F_p^{3r})\ge2\sqrt{p-1}
\]
for every global complex factor set $\alpha$ on $K$.
\end{theorem}
\begin{proof}
Proper scalar coordinate images satisfy
Proposition~\ref{prop:v30-scalar-order}. Thus let
$D=K\cap(\F_p^*)^{3r}$ be subdirect with full coordinate image,
and set $n=p-1$. The usual wreath embedding identifies
$P$ with a subgroup of $C_3\wr T$, where $T$ is induced on the
triples. The scalar order criterion covers $|P|\le2^{3r-1}$.
Otherwise Lemma~\ref{lem:v34-cyclic-top} gives a minimal block
system of $T$ with $u\ge2$ blocks of size four and local group
$S_4$. Thus $r=4u$.

Let $M$ be the kernel of $T$ on these four-point blocks.
Lemma~\ref{lem:v31-four-kernel} gives either the independent
regular groups $V_4^u\le M$ or $|M|\le24^{u/2}$.
In the second case
\[
 |P|\le3^{4u}24^{u/2}3^{u-1}<2^{12u-1},
\]
since $243^2\cdot24<4096^2$. Thus the first case holds, and
Lemma~\ref{lem:v34-twelve-radical} applies to the scalar
subgroup and its global commutator form. Conjugating $K$ by the
same coordinate permutation and transporting $\alpha$ preserves
$Q_\alpha$, so the conjugation in that lemma is harmless.

For one block of four triples, write $m=|I|$, $a=n/m$, and
$R=|72I|\ge m/72$. Transitivity makes these numbers independent
of the block. Hence $aR\ge n/72$. On a support $S$, let $f$ be
the number of fully occupied triples and $z$ the number of empty
triples in that block. The scalar projection index supplies a
factor at least $a^{\max(f-1,0)}$: the sums on fully occupied
triples agree modulo $I$. The subgroup
\eqref{eq:v34-supported-mean}, restricted to the empty triples,
supplies a radical factor $R^{\max(z-1,0)}$.
These index constraints multiply on disjoint blocks; the radical
subgroups multiply because they are supported on disjoint blocks.
No product decomposition of $D$ is asserted.

A partially occupied triple has six possible supports. Therefore,
setting
\[
 B(a,R)=\sum_{f+z+w=4}\frac{4!}{f!z!w!}\,
              6^w a^{\max(f-1,0)}R^{\max(z-1,0)},
\]
the exact scalar-support inequality gives
\begin{equation}\label{eq:v34-cyclic-support}
 Q_\alpha(K,V)\ge\frac{B(a,R)^u}{1944^u3^{u-1}}
             =3\left(\frac{B(a,R)}{5832}\right)^u.
\end{equation}
Here $|P|\le(3^4\cdot24)^u3^{u-1}$ bounds the order of the
remaining action after the scalar orbits have been formed.
The two extreme terms give
\[
 B(a,R)\ge a^3+R^3\ge2(aR)^{3/2}\ge2(n/72)^{3/2}.
\]

There are $\binom74=35$ unordered occupancy profiles on one
four-triple block. The multisets of these profiles on the $u$
blocks give at least $\binom{u+34}{u}\ge630$ support orbits.
They prove the theorem for $n\le315^2=99225$.
For $n\ge99225$, the last lower bound for $B$ exceeds $5832$.
Since $u\ge2$, \eqref{eq:v34-cyclic-support} yields
\[
 Q_\alpha(K,V)\ge
 \frac{12n^3}{72^3\,5832^2}>2\sqrt n.
\]
The strict comparison at $n=99225$ is the integer inequality
\[
 36\cdot99225^5>72^6\,5832^4;
\]
it persists because $n^{5/2}$ is increasing. This proves the
remaining cyclic case without a prime exception.
\end{proof}

\begin{theorem}\label{thm:v34-scalar-complete}
For every odd prime $p$, every solvable subgroup
$K\le\F_p^*\wr S_t$ with transitive coordinate image, and every
complex factor set $\alpha$ on $K$, one has
\[
 Q_\alpha(K,\F_p^t)\ge2\sqrt{p-1}.
\]
\end{theorem}
\begin{proof}
Proposition~\ref{prop:v30-scalar-order} and
Theorem~\ref{thm:v31-primitive-scalar} cover proper scalar images
and primitive coordinate images. For an imprimitive image,
Corollary~\ref{cor:v33-scalar-remainder} leaves only a minimal
triple with cyclic induced group. Apply
Theorem~\ref{thm:v34-cyclic-triples}.
\end{proof}

\begin{corollary}\label{cor:v34-imprimitive-linear}
Every faithful irreducible imprimitive solvable $p'$-linear action
satisfies the bound in \eqref{eq:goal}, for every complex factor set.
\end{corollary}
\begin{proof}
Use the maximal imprimitivity system in
Lemma~\ref{lem:v27-local-model}. Local dimension at least two is
covered by Corollary~\ref{cor:v30-local-dimension-two}.
In local dimension one the faithful wreath embedding is scalar
monomial, so Theorem~\ref{thm:v34-scalar-complete} applies to the
original acting group and its transported factor set.
\end{proof}

\section{Quadratic semilinear actions}\label{sec:quadratic-semilinear}
For two-dimensional semilinear local blocks, uniform radical estimates
lead to the primitive coordinate images and the small Frobenius codes.
The remaining cases involve repeated functionals and scalar correlations.

\subsection{General estimates}\label{sec:uniform-radical}
In this section let $F=\F_{p^2}$, where $p$ is odd, and let $K$ be a
solvable subgroup of $\GammaL_1(p^2)\wr S_t$ acting on $V=F^t$.
Let $P$ be its coordinate permutation image, assumed transitive, and let
\[
 D=K\cap(F^*)^t.
\]
The coordinate projections of $D$ are the same cyclic subgroup $A$ of
$F^*$: conjugation between coordinates induces either the identity or
Frobenius on scalar subgroups. Thus $D\le A^t$ is subdirect. Define
\[
 a=|A|,\qquad c=(p^2-1)/a.
\]
The kernel of $K/D\longrightarrow P$ is a binary Frobenius code
$C\le\F_2^t$, so $|K:D|=|C||P|$. This quotient need not split.
Let $\alpha$ be a factor set on $K$, and let $\beta$ be its commutator
bicharacter on $D$. Conjugation by homogeneous units in
$\C^\alpha[K]$ shows that $\beta$ is invariant under $K$.

\subsubsection{Frobenius codes and coordinate isolation}\label{sec:semi}
Consider next the primitive semilinear two-dimensional local action.  The blockwise Frobenius involutions define a binary code
\[
 C\le \F_2^\Omega.
\]
Let $D=K\cap(\F_{p^2}^*)^t$ be the scalar kernel, and let
$A$ be its common coordinate image, so that $D\le A^t$ is subdirect. Set
\[
 c=\frac{p^2-1}{|A|},\qquad x=p+1,\qquad k=\dim C.
\]
For a support $S\subseteq\Omega$, let $Y_S$ be the set of scalar
$D$-orbits on vectors of exact support $S$, and write $O_S=|Y_S|$.
Set $L_S=D\cap A^{S^c}$. Let $r_S$ be a lower bound for
$k_{\alpha|_{L_S}}(L_S)$, equivalently for the order of the radical
of the restricted commutator bicharacter. The field kernel $C$ acts
on $Y_S$ through the semilinear lifts in $K$ modulo $D$.

Apply Lemma~\ref{lem:general-support-sum} with $q=p^2$.
Since $O_S=c^{|S|}a_S$ and $r_S$ is a lower bound for the
restricted radical order, it gives
\[
 Q_\alpha^{[S]}(K,V)
 \ge \frac{O_Sr_S}{|C||P_S|}
 \ge \frac{c^{|S|}r_S}{2^k|P_S|}.
\]
Here $[S]$ denotes the $P$-orbit of $S$; the contribution includes
all vectors whose supports belong to $[S]$.

\begin{lemma}\label{lem:v35-scalar-orbit-bound}
For the induced action of the field kernel on scalar orbits,
\[
 \sum_{S\subseteq\Omega}|Y_S/C|
 \ge\frac{1}{|C|}\sum_{S\subseteq\Omega}O_S
 \ge\frac{(1+c)^t}{|C|}.
\]
\end{lemma}
\begin{proof}
Every $C$-orbit has at most $|C|$ elements, and
$O_S\ge c^{|S|}$. Sum these inequalities over all supports.
\end{proof}

An element of $C$ whose field entries vanish on $S$ may still act
nontrivially on $Y_S$ through the scalar parts of its lifts.
Consequently the division by $|C|$ above cannot in general be
replaced by division by the order of its projected code $C^S$.
The coding identity involving $|C^S|$ alone does not count this
possibly affine action on the scalar orbits.

A simple dichotomy controls the binary code in the primitive case.  Let $\lambda_i\in C^*$ be the $i$th coordinate functional.

\begin{lemma}\label{lem:codedichotomy}
Suppose that $P$ is primitive on $\Omega$ and $0\ne C\le\F_2^\Omega$ is $P$-invariant.  Then either
\[
 C=\langle\mathbf1\rangle,
\]
or the functionals $\lambda_1,\ldots,\lambda_t$ are pairwise distinct.
\end{lemma}

\begin{proof}
If $\lambda_i=\lambda_j$, then $e_i+e_j\in C^\perp$.  The orbital graph on the $P$-orbit of $\{i,j\}$ is connected by primitivity.  Its edge vectors span the even-weight code, so that code is contained in $C^\perp$.  Hence $C\le\langle\mathbf1\rangle$.
\end{proof}

Suppose that the coordinate functionals of $C$ are pairwise distinct
and nonzero, and let $\ell$ be the isolation depth defined in
Subsection~\ref{sec:v27-fields}. Fix a coordinate $i$. Among words
whose $i$th entry is one, every other coordinate takes value one
on exactly half the words. From an intersection containing $m$
coordinates, a further choice therefore leaves at most
$1+\lfloor(m-1)/2\rfloor=\lceil m/2\rceil$ coordinates.
Starting with all $t$ coordinates gives
\[
 \ell\le \lceil\log_2t\rceil.
\]

\begin{lemma}\label{lem:isolation}
Let $A\le\F_{p^2}^{\,*}$ be the cyclic scalar group, let
$D\le A^t$ be subdirect, and suppose that the binary semilinear
code is separating with isolation depth $\ell$.  Then
\[
 \bigl(A^{(p-1)^\ell}\bigr)^t\le D,
 \qquad
 \bigl(A^{2(p-1)^\ell}\bigr)^t\le\rad(\beta|_D).
\]
In particular, writing $a=|A|$, $c=(p^2-1)/a$, and $x=p+1$,
\[
 c\,\frac{a}{\gcd(a,2(p-1)^\ell)}\ge\frac{x}{2^\ell}.
\]
When $p\equiv1\pmod4$, the right side can be replaced by $x/2$.
\end{lemma}

\begin{proof}
Fix a coordinate $i$ and choose isolating codewords
$c_1,\ldots,c_\ell$.  On the additive group $D$ set
$T_i=(1-c_1)\cdots(1-c_\ell)$.  It is multiplication by
$(1-p)^\ell$ on coordinate $i$ and zero on every other
coordinate.  As each $c_j$ is an involutory isometry of the
commutator bicharacter and the $c_j$ commute on $D$, the operator
$T_i$ is self-adjoint:
\[
 \beta(T_i u,v)=\beta(u,T_i v)\qquad(u,v\in D).
\]
Choose $u\in D$ whose $i$th coordinate generates $A$, and
set $z=T_i u$.  Then $z$ generates the coordinate copy of
$A^{(p-1)^\ell}$, and for every $v\in D$ one has
$T_i v=m(v)z$ for some integer $m(v)$, with $m(u)=1$.
Consequently
\[
 \beta(z,v)=\beta(u,z)^{m(v)}.
\]
Taking $v=u$ and using alternation gives
$\beta(u,z)^2=1$, so $2z\in\rad(\beta|_D)$.
Varying $i$ proves both subgroup inclusions.

Since $a\mid(p-1)(p+1)$,
\[
\begin{split}
 \gcd(a,2(p-1)^\ell)
 &\le\gcd((p-1)(p+1),2(p-1)^\ell)\\
 &=(p-1)\gcd(p+1,2(p-1)^{\ell-1}).
\end{split}
\]
The last greatest common divisor is a power of $2$,
which is at most $2^\ell$ since $\gcd(p-1,p+1)=2$.
It is at most $2$ if $p\equiv1\pmod4$.
The numerical assertions follow.
\end{proof}

The estimates below use the quotient $K/D$ itself,
including scalar parts of field lifts. Their proofs require no
factorization of its action through a projected binary code.

\subsubsection{Uniform bounds from coordinate radicals}\label{subsec:coordinate-radicals}
The factor sets on vector stabilizers are restrictions of one factor set
on the acting group. This compatibility allows the coordinate radical
subgroups of Lemma~\ref{lem:isolation} to be used on every support, not
only the zero and full supports.

\begin{proposition}\label{prop:all-support-radical}
Suppose that every coordinate can be isolated by at most $\ell$ words
of $C$, in the sense preceding Lemma~\ref{lem:isolation}. Define
\[
 m=\frac{a}{\gcd(a,2(p-1)^\ell)}.
\]
Then
\begin{equation}\label{eq:all-support-radical}
 Q_\alpha(K,V)\ge
 \frac{(c+m)^t}{|C||P|}
 \ge \frac{(p+1)^{t/2}}{2^{\ell t/2}|P|}.
\end{equation}
If $p\equiv1\pmod4$, the last denominator can be replaced by
$2^{t/2}|P|$.
\end{proposition}

\begin{proof}
Repeating a word if necessary gives $\ell$ isolating words for each
coordinate. Lemma~\ref{lem:isolation} gives an independent product
of coordinate subgroups of order $m$ inside $\rad(\beta|_D)$.
For $S\subseteq\Omega$, let
\[
 a_S=[A^S:\pi_S(D)],\qquad L_S=D\cap A^{S^c}.
\]
There are exactly $c^{|S|}a_S$ scalar $D$-orbits of exact support $S$.
The radical of $\beta|_{L_S}$ contains the $t-|S|$ coordinate subgroups
of order $m$ supported outside $S$. Consequently
\[
 k_{\alpha|_{L_S}}(L_S)\ge m^{t-|S|}.
\]

Lemma~\ref{lem:general-support-sum}, applied to this lower bound
for the restricted radical, shows that the contribution from the
$P$-orbit of $S$ is at least
\[
 \frac{c^{|S|}a_Sm^{t-|S|}}{|C||P_S|}.
\]
Since $a_S\ge1$, summing over the $P$-orbits of all supports and
using orbit--stabilizer gives
\[
 Q_\alpha(K,V)\ge
 \frac1{|C||P|}\sum_{S\subseteq\Omega}c^{|S|}m^{t-|S|}
 =\frac{(c+m)^t}{|C||P|}.
\]
Finally $|C|\le2^t$ and $c+m\ge2\sqrt{cm}$, while
Lemma~\ref{lem:isolation} gives $cm\ge(p+1)/2^\ell$, or
$cm\ge(p+1)/2$ when $p\equiv1\pmod4$.
\end{proof}

The use of $D=K\cap(F^*)^t$ is important. If a previous calculation
starts with $K\cap A_0^t$ for a prescribed subgroup $A_0<F^*$, the
full scalar kernel must first be restored. The proof then uses its
common coordinate image $A$ and the corresponding index $c$.
It does not require prescribed scalar lifts or independent scalar
projections. Nor does it apply to unrelated factor sets chosen
separately on the stabilizers.

\subsubsection{Cyclic restrictions and adjacent supports}
The next estimate requires no assumption on the Frobenius code.
In particular, its coordinate functionals may coincide or vanish.

\begin{proposition}\label{prop:adjacent-supports}
Retain the notation of this section, and set $h=|C|$.
For every factor set $\alpha$ on $K$,
\begin{equation}\label{eq:adjacent-supports}
 Q_\alpha(K,V)\ge
 \frac{2(c+1)^{t-1}\sqrt{p^2-1}}{h|P|}.
\end{equation}
For a refinement, let $\Omega=\{1,\ldots,t\}$ and, for
$S\subseteq\Omega$, define
\[
 L_S=D\cap A^{S^c},\quad a_S=[A^S:\pi_S(D)],
 \quad R_S=\rad(\beta|_{L_S}).
\]
Then, for every $i\in\Omega$,
\begin{equation}\label{eq:adjacent-refined}
 Q_\alpha(K,V)\ge
 \frac{2\sqrt{p^2-1}}{h|P|}
 \sum_{S\subseteq\Omega\setminus\{i\}}
 c^{|S|}a_S|R_S\cap L_{S\cup\{i\}}|.
\end{equation}
Neither estimate requires a splitting of $K/D$ or independent
coordinate factors in $D$.
\end{proposition}
\begin{proof}
Let $w_S=c^{|S|}a_S|R_S|$.
Lemma~\ref{lem:general-support-sum} gives
\begin{equation}\label{eq:all-support-exact-weights}
 Q_\alpha(K,V)\ge\frac{1}{h|P|}\sum_{S\subseteq\Omega}w_S.
\end{equation}
After forming the scalar orbits, the remaining action is that of
$K/D$, of order $h|P|$.

Fix $i\notin S$ and write $T=S\cup\{i\}$. The quotient $L_S/L_T$
is cyclic: it is the image of the $i$th coordinate projection on
$L_S$. If its order is $d_S$, comparison of the projections of $D$
on $S$ and $T$ gives
\[
 a_T=\frac{a\,a_S}{d_S}.
\]
Lemma~\ref{lem:cyclic-index-radical} gives
\[
 |R_S||R_T|=d_S|R_S\cap L_T|^2.
\]
As $ca=p^2-1$, these two identities imply
\[
 w_Sw_T=(p^2-1)c^{2|S|}a_S^2|R_S\cap L_T|^2.
\]
Pair every support not containing $i$ with the support obtained by
adjoining $i$. The arithmetic--geometric mean inequality and
\eqref{eq:all-support-exact-weights} yield
\eqref{eq:adjacent-refined}. Finally,
$a_S|R_S\cap L_T|\ge1$ and
\[
 \sum_{S\subseteq\Omega\setminus\{i\}}c^{|S|}=(c+1)^{t-1},
\]
which proves \eqref{eq:adjacent-supports}.
\end{proof}

\begin{corollary}\label{cor:adjacent-order-criterion}
Let $s=|2^\Omega/P|$. If
\[
 (c+1)^{2t-2}(s^2+8)\ge4h^2|P|^2,
\]
then $Q_\alpha(K,V)\ge2\sqrt{p-1}$.
\end{corollary}
\begin{proof}
Every support orbit contributes at least one projective character,
so $Q_\alpha(K,V)\ge s$. This suffices when $p\le s^2/4+1$.
For larger $p$, the stated inequality and
\eqref{eq:adjacent-supports} give the result.
\end{proof}

\begin{theorem}\label{thm:depth-two-uniform}
In the setting of this section, suppose that $t\ge12$ and the
isolation depth is at most two. Then
\[
 Q_\alpha(K,V)>2\sqrt{p-1}
\]
for every odd prime $p$ and every factor set $\alpha$ on $K$.
\end{theorem}

\begin{proof}
Every support cardinality occurs, so $Q_\alpha(K,V)\ge t+1$.
This proves the assertion for $p\le43$. For $p\ge47$, the solvable
permutation-group bound \cite[Theorem~3]{Dixon} gives
\[
 |P|\le24^{(t-1)/3}<3^{t-1}.
\]
Proposition~\ref{prop:all-support-radical} now yields
\[
 Q_\alpha(K,V)\ge
 3\left(\frac{\sqrt{p+1}}6\right)^t
 \ge3\left(\frac{p+1}{36}\right)^6.
\]
At $p=47$ the last expression is $4096/243$, whose square is
strictly larger than $4\cdot46$. The ratio
$(p+1)^6/\sqrt{p-1}$ is increasing for $p\ge47$, proving the result.
\end{proof}

\begin{theorem}\label{thm:even-local-uniform}
Suppose that $P$ preserves a system of $r\ge2$ blocks, each of size
$b\ge3$, and that $C$ contains the direct sum of the even-weight
codes on these blocks. Then
\[
 Q_\alpha(K,V)>2\sqrt{p-1}
\]
for every odd prime $p$ and every factor set $\alpha$ on $K$.
There is no restriction on the scalar index $c$ or on the scalar
correlations in $D$.
\end{theorem}

\begin{proof}
For a coordinate $i$, choose distinct coordinates $j,k$ in its block.
The two words with supports $\{i,j\}$ and $\{i,k\}$ belong to $C$
and isolate $i$. Thus the isolation depth is at most two, and
Theorem~\ref{thm:depth-two-uniform} applies when $br\ge12$.

For the remaining smaller degrees, the unordered multiset of zero
counts in the $r$ blocks is an orbit invariant. Every multiset occurs, so
$Q_\alpha(K,V)\ge\binom{b+r}{r}$. The possible pairs with $br<12$
and the necessary bounds are
\[
\begin{array}{c|c|c|c}
 (b,r)&t&|P|\text{ at most}&Q_\alpha(K,V)\text{ at least}\\\hline
 (3,2)&6&72&10\\
 (3,3)&9&1296&20\\
 (4,2)&8&1152&15\\
 (5,2)&10&800&21
\end{array}
\]
The order bounds follow from the corresponding wreath products.
For $b=5$, a solvable transitive group of degree five has order at
most $20$, since its normal subgroup of order five is regular.

For $t=9,8,10$, the last column settles the primes up to $97,57,111$,
respectively. For the remaining primes, apply
\eqref{eq:all-support-radical} with $\ell=2$ and the third column.
At the first possible primes $101,59,113$, respectively, the exact
comparisons are
\[
\begin{array}{c|c|c}
 t&p&\displaystyle
 \frac{(p+1)^t}{2^{2t}|P|^2}>4(p-1)\\\hline
 9&101&102^9>400\cdot2^{18}\cdot1296^2\\
 8&59&60^8>232\cdot2^{16}\cdot1152^2\\
 10&113&114^{10}>448\cdot2^{20}\cdot800^2
\end{array}
\]
For fixed $t\ge2$, the function $(p+1)^t/(p-1)$ is increasing in
this range, so these comparisons cover all larger primes.

Now let $t=6$. The ten support types settle $p\le23$. For $p\ge41$,
\eqref{eq:all-support-radical} gives
\[
 Q_\alpha(K,V)\ge\frac{(p+1)^3}{4608}>2\sqrt{p-1};
\]
the inequality holds at $41$, since $42^6>160\cdot4608^2$, and
then persists by monotonicity. For $p=29,37$, use $cm\ge(p+1)/2$
to obtain $Q_\alpha(K,V)\ge(p+1)^3/576$, which suffices.
For $p=31$, the positive integers $c,m$ satisfy $cm\ge8$, so
$c+m\ge6$. Therefore
\[
 Q_\alpha(K,V)\ge\frac{6^6}{2^6\cdot72}=\frac{81}{8}.
\]
As $Q_\alpha(K,V)$ is an integer, it is at least $11>2\sqrt{30}$.
This completes the proof.
\end{proof}

\begin{corollary}\label{cor:three-five-uniform}
Suppose that $P$ preserves $r\ge2$ blocks of size $b\in\{3,5\}$,
contains a cycle supported on each individual block, and is
transitive. If $C$ is nonconstant on at least one of these blocks,
then $Q_\alpha(K,V)>2\sqrt{p-1}$ for every odd prime $p$ and every
factor set $\alpha$ on $K$.
\end{corollary}

\begin{proof}
Let $\sigma\in P$ be a cycle supported on a block where some
$u\in C$ is nonconstant. The nonzero word $u+u^\sigma$ is supported
on that block and has even weight. The even-weight module for
$\langle\sigma\rangle$ over $\F_2$ is irreducible: the polynomials
$X^2+X+1$ and $X^4+X^3+X^2+X+1$ are irreducible over $\F_2$.
Thus the $\sigma$-conjugates of $u+u^\sigma$ span the whole local
even-weight code. Transitivity carries this code to every block,
and their supports are disjoint. Theorem~\ref{thm:even-local-uniform}
applies.
\end{proof}

In particular, three five-coordinate blocks with independent local
five-cycles and a nonconstant Frobenius code require no exceptional
prime calculation. The same conclusion holds with any number of
such blocks and any solvable transitive action on the block system.
This includes both a full local scalar image and an index-two scalar
image. The requirement that the cycles be supported on individual
blocks is not implied by their occurrence in coordinate projections.

\begin{proposition}\label{prop:nonrepetition-large-general}
Suppose that the coordinate functionals of $C$ are pairwise distinct
and nonzero. If $t\ge80$, then
$Q_\alpha(K,V)>2\sqrt{p-1}$ for every odd prime $p$.
No primitivity assumption on $P$ is needed.
\end{proposition}

\begin{proof}
Conditioning on a fixed coordinate functional having value one,
each different nonzero coordinate functional has value one on
exactly half the codewords. At each step one can therefore choose
a word that removes at least half the remaining coordinates.
This gives isolation depth at most $\lceil\log_2t\rceil$.
Consequently \eqref{eq:all-support-radical} and
\cite[Theorem~3]{Dixon} give
\[
 Q_\alpha(K,V)\ge3\left(\frac{p+1}{18t}\right)^{t/2}.
\]
Let $p_0=(t+1)^2/4+1$. For $p<p_0$, the support-cardinality
bound $Q_\alpha(K,V)\ge t+1$ is strictly larger than
$2\sqrt{p-1}$.
For $p\ge p_0$, the ratio of the displayed lower bound to
$2\sqrt{p-1}$ is increasing in $p$. At $p=p_0$ it is larger than
\[
 \frac{3}{t+1}\left(\frac{t}{72}\right)^{t/2}>1.
\]
The last inequality holds at $t=80$, since $10^{40}>27\cdot9^{40}$,
and its left side is increasing for real $t\ge80$.
\end{proof}

\noindent\textbf{Scope of the isolation arguments.}
The isolation and local even-weight estimates require their stated
hypotheses on the group itself. The zero and repetition codes are
covered by Theorem~\ref{thm:v24-all-small-code}. Theorems
\ref{thm:v25-repeated-proper} and \ref{thm:v25-separating-imprimitive}
further settle every proper scalar image with imprimitive top and
every separating imprimitive code. The remaining cases have full scalar
image and repeated functionals. A local cycle in a projection must
still not be treated as an independently supported cycle.

\subsubsection{Binary code parameters}\label{subsec:binary-parameters}
We use the code terminology from Subsection~\ref{sec:v27-fields}.
The following bounds apply to every transitive coordinate action,
whether primitive or imprimitive.

\begin{lemma}\label{lem:v25-code-depth}
Suppose that $C$ is $P$-invariant, that $P$ is transitive, and that its
coordinate functionals are distinct and nonzero. Write $k=\dim C$ and
let $d$ be its minimum weight. Its isolation depth is at most
\[
 L(t,d)=\min\{\lceil\log_2t\rceil,\,1+\lfloor\log_2d\rfloor\}.
\]
Moreover, if
\[
 H(t,d)=\sum_{j=0}^{\lfloor(d-1)/2\rfloor}\binom tj,
\]
then
\begin{gather*}
 t\le2^k-1,\qquad k\le t-d+1,\qquad 2^kH(t,d)\le2^t,\\
 (2d-t)2^k\le2d\quad\hbox{if }2d>t.
\end{gather*}
\end{lemma}
\begin{proof}
Transitivity gives a word of weight $d$ containing any prescribed
coordinate $i$. Start with its support. If the current intersection
has size $m>1$, average over the codewords taking value one at $i$.
Every other coordinate in the intersection takes value one on exactly
half these words, since its functional is distinct from $\lambda_i$.
The starting word still takes value one on the whole intersection.
Thus a further word reduces the intersection size to at most
$\lfloor m/2\rfloor$: when $m$ is odd, the average of the other
$m-1$ entries is an integer, and the starting word is strictly above
that average. At most $\lfloor\log_2d\rfloor$ further words isolate
$i$. The other bound on the isolation depth was proved before
Lemma~\ref{lem:isolation}.

The $t$ distinct nonzero functionals belong to $C^*$, giving the first
inequality. Puncturing any $d-1$ coordinates is injective on $C$, giving
the second. The binary balls of radius $\lfloor(d-1)/2\rfloor$ around
the codewords are disjoint, giving the third. Finally, if $M=2^k$, the
sum of the distances over ordered pairs of codewords is at most
$tM^2/2$, whereas the distinct pairs contribute at least $dM(M-1)$.
Rearrangement proves the last inequality.
\end{proof}

For the finite comparisons, define $K(t,d)$ to be the
largest nonnegative integer permitted by the last three inequalities
in Lemma~\ref{lem:v25-code-depth}. Thus it is the minimum of
\[
 t-d+1,\qquad t-\lceil\log_2 H(t,d)\rceil,
\]
and, when $2d>t$, also
$\lfloor\log_2(2d/(2d-t))\rfloor$. Only pairs with
$K(t,d)\ge\lceil\log_2(t+1)\rceil$ need be considered.
For $14\le t\le79$, all these pairs satisfy
\begin{equation}\label{eq:v25-finite-code}
 2^{6(t-K(t,d))}\bigl((t+1)^2+8\bigr)^{3t}
 >3\cdot2^{3t(L(t,d)+2)}(t+1)^6\,24^{2(t-1)}.
\end{equation}
There are $1521$ pairs. The smallest ratio of the left side to the
right side without its factor $3$ occurs at $(t,d)=(14,4)$, with
$(K,L)=(10,3)$, and is greater than $3$. This is a finite integer inequality, not an enumeration of permutation
groups or codes. Among the $1521$ admissible pairs, the least ratio occurs
at $(t,d)=(14,4)$, as stated above. The supplementary file
\path{verify_mixed_v25.py} gives an independent exact-integer calculation
of these inequalities.

\subsection{Primitive coordinate images and small Frobenius codes}\label{sec:quadratic-cases}
We continue in the quadratic semilinear setting of
Subsection~\ref{sec:uniform-radical}. Primitive coordinate images are
treated first, followed by the zero and repetition Frobenius codes.

\subsubsection{Primitive coordinate images}\label{sec:v30-quadratic}
Throughout this subsection, the scalar kernel and the notation are those of
Subsection~\ref{sec:uniform-radical}. We treat non-repetition field codes
using the global commutator form.

\begin{lemma}\label{lem:v30-four-primary}
Suppose that $t=4$ and $A_4\le P$. Let $\ell$ be an odd prime
which divides $p-1$ and $a=|A|$, and write $\ell^e=a_\ell$.
Then the Sylow $\ell$-subgroup $D_\ell$ of $D$ lies in
$\rad(\beta|_D)$. More precisely, there are integers $u,v$ with
$0\le u,v\le e$ and $\max(u,v)=e$ such that
$|D_\ell|=\ell^{u+3v}$. Its projection onto any $s$ coordinates
has order $\ell^{\pi_s(u,v)}$, where $\pi_0=0$ and
\[
\begin{array}{c|c}
\text{condition}&\pi_s(u,v),\quad 1\le s\le4\\\hline
u\ge v&u+(s-1)v\\
u<v,\ s\le3&sv\\
u<v,\ s=4&u+3v.
\end{array}
\]
If supported coordinate subgroups of order $m$, prime to $\ell$,
lie in the global radical, then
\begin{equation}\label{eq:v30-four-primary}
 Q_\alpha(K,V)\ge\frac1{h|P|}
 \sum_{s=0}^4\binom4s c^s m^{4-s}
             \ell^{se+u+3v-2\pi_s(u,v)}.
\end{equation}
\end{lemma}
\begin{proof}
Frobenius acts trivially on the $\ell$-part of $A$, so conjugation
by $K$ induces the ordinary coordinate action of $P$ on $D_\ell$.
The normal Klein four subgroup of $A_4$ has four cyclic
eigendirections over $\mathbb Z/\ell^e\mathbb Z$:
\[
 (1,1,1,1),\quad(1,1,-1,-1),\quad
 (1,-1,1,-1),\quad(1,-1,-1,1).
\]
The corresponding projections have denominator four and preserve
$D_\ell$. A three-cycle permutes the three nontrivial
eigendirections. Their intersections with $D_\ell$ therefore have
the same order $\ell^v$; write $\ell^u$ for the order of the
diagonal intersection. Subdirectness gives $\max(u,v)=e$.

Distinct eigenspaces are orthogonal for $\beta$: an element of the
Klein four group acts on them with opposite signs. Invariance
forces their pairing to have order at most two, whereas that
order is odd. The restriction to each cyclic eigenspace is
trivial as well. Thus $\beta|_{D_\ell}=1$. Primary components
of coprime orders are orthogonal, proving the radical assertion.

If $u\ge v$, the subgroup is the sum of the full coordinate
product of order $\ell^{4v}$ and the diagonal subgroup of order
$\ell^u$. If $u<v$, its nontrivial eigenspaces form the
augmentation subgroup of exponent $\ell^v$, whose projection
onto any three coordinates is onto. These descriptions give the
stated projection orders. For a support of size $s$, its scalar
index is at least $\ell^{se-\pi_s}$, and its scalar stabilizer
has a radical subgroup of order $\ell^{u+3v-\pi_s}$.
The independent coordinate radical groups supply the additional
factor $m^{4-s}$. The exact support sum
\eqref{eq:all-support-exact-weights} now proves
\eqref{eq:v30-four-primary}.
\end{proof}

\begin{lemma}\label{lem:v30-five-form}
Let $P=\AGL(1,5)$ act on the permutation module $\F_5^5$.
Every $P$-invariant alternating form on a $P$-invariant subspace
is zero.
\end{lemma}
\begin{proof}
Let $\sigma:x\mapsto x+1$ and $\tau:x\mapsto2x$ on $\F_5$.
If $e_0$ is the coordinate vector at zero, set
$v_j=(\sigma-1)^j e_0$ for $0\le j\le4$.
The permutation module is the regular module
$\F_5[X]/(X^5)$, where $X=\sigma-1$. Its nonzero
$\langle\sigma\rangle$-submodules are precisely
$\langle v_a,\ldots,v_4\rangle$, for $0\le a\le4$.

In dimensions two and three, the eigenvalues of $\tau$ on the
subspace are respectively $3,1$ and $4,3,1$. None of the products
of two distinct eigenvalues equals one. Since $\tau$ has order
four, its action is semisimple, and invariance forces the
alternating form to vanish. Dimension one is immediate.
On the full permutation module, an affine reflection interchanges
any two prescribed coordinates, so invariance and odd
characteristic again force every pairing to vanish.

It remains to consider $\langle v_1,v_2,v_3,v_4\rangle$.
Write the form additively. Since
$\sigma v_j=v_j+v_{j+1}$ for $j<4$, invariance gives
\[
 B(v_2,v_4)=B(v_3,v_4)=0,\qquad
 B(v_1,v_3)=B(v_1,v_4)=-B(v_2,v_3).
\]
Thus it is determined by $x=B(v_1,v_2)$ and $y=B(v_1,v_4)$.
The formulas
\[
 \tau v_1=2v_1+v_2,\quad
 \tau v_2=4v_2+4v_3+v_4,\quad
 \tau v_3=3v_3+2v_4,\quad \tau v_4=v_4
\]
first give $y=2y$, and then $x=3x$. Hence $x=y=0$.
\end{proof}

\begin{theorem}\label{thm:v30-primitive-quadratic}
Let $p$ be odd, and let $K\le\GammaL_1(p^2)\wr S_t$ be
solvable with primitive coordinate image. Then
\[
 Q_\alpha(K,\F_{p^2}^{\,t})\ge2\sqrt{p-1}
\]
for every complex factor set $\alpha$ on $K$. The scalar subgroup,
the field kernel, and the field components of permutation lifts
are arbitrary.
\end{theorem}
\begin{proof}
Theorem~\ref{thm:primitive-small-code} covers $|C|\le2$.
Otherwise the coordinate functionals are distinct and nonzero,
by Lemma~\ref{lem:codedichotomy}. Degrees two and three follow
from Theorems~\ref{thm:v27-two-blocks} and
\ref{thm:v27-three-blocks}. Degree one has $|C|\le2$.

Write $k=\dim C$ and $d_0$ for its minimum weight. We use the
bounds of Lemma~\ref{lem:v25-code-depth}, whose proof involves
only the binary code and transitivity, not imprimitivity. If
$L=L(t,d_0)$ is the isolation-depth bound there, then
\begin{equation}\label{eq:v30-rank-depth}
 Q_\alpha(K,V)\ge
 \frac{2^{t-k}(p+1)^{t/2}}{2^{Lt/2}|P|}.
\end{equation}
For $t\ge80$, Proposition~\ref{prop:nonrepetition-large-general}
applies without a primitivity assumption. For $14\le t\le79$,
the integer inequalities \eqref{eq:v25-finite-code} apply as
well. Indeed $Q_\alpha\ge t+1$ suffices up to
$p=(t+1)^2/4+1$. At that endpoint the square of
\eqref{eq:v30-rank-depth}, followed by cubing and the bound
$|P|^3\le24^{t-1}$, is exactly the comparison in
\eqref{eq:v25-finite-code} with the factor $3$ omitted.
The ratio $(p+1)^t/(p-1)$ increases thereafter.
Direct evaluation of the $1521$ parameter pairs gives the stated
inequalities. The same conclusion holds for all $38089$ permitted triples
$(t,d_0,k)$.

A primitive solvable group has prime-power degree. The remaining
degrees and the bounds required in \eqref{eq:v30-rank-depth} are
as follows. The pair $(k_0,L_0)$ minimizes
$2^{2(t-k)-Lt}$ among all parameters allowed by
Lemma~\ref{lem:v25-code-depth}. The last column is an integer
$p_0$ at which the resulting squared bound already exceeds
$4(p_0-1)$.
\[
\begin{array}{c|r|r|r|r|r}
 t&|P|\text{ at most}&s(P)\text{ at least}&k_0&L_0&p_0\\\hline
 4&24&5&3&2&52\\
 5&20&6&4&2&24\\
 7&42&8&3&3&19\\
 8&224&9&4&3&27\\
 9&432&10&5&3&27\\
 11&110&12&7&3&16\\
 13&156&14&9&3&15
\end{array}
\]
The prime-degree orders are at most $t(t-1)$. In degree nine,
the affine bound is $9|\GL(2,3)|=432$. In degree eight,
\cite[Corollary~3.3]{Wolf} gives $|P|<304$; its point
stabilizer has order dividing $168$ and less than $38$, hence
at most $28$. This gives $|P|\le224$.
Every squared comparison in the table is an integer inequality:
\[
 2^{2(t-k_0)}(p_0+1)^t>
       4(p_0-1)2^{L_0t}|P|_{\max}^2.
\]
Together with $Q_\alpha\ge t+1$, these settle degrees
$7,9,11,13$. Degree eight leaves only $p=23$.

For the remaining small parameters we keep the scalar divisor,
rather than replacing it by a continuous minimum. For
$c\mid p^2-1$, set $a=(p^2-1)/c$. The exact available bound is
\begin{equation}\label{eq:v30-divisor-bound}
 Q_\alpha(K,V)\ge
 \left\lceil\frac{(c+m)^t}{2^k|P|}\right\rceil,
 \qquad m=\frac{a}{\gcd(a,2(p-1)^L)}.
\end{equation}
In degrees four and five, the non-repetition code is either the
even-weight code or the full code. For degree four, a
$P$-invariant code of dimension two would be fixed by the regular
normal Klein four group: its action factors through a homomorphism
$A_4\to\GL(2,2)$, which kills that Klein four group. Its fixed
space in the permutation module has dimension one, a
contradiction. An invariant hyperplane is the even-weight code.
For degree five, the nontrivial constituent of the cyclic
permutation module over $\F_2$ is irreducible of dimension four.
Thus the possible $(k,L)$ are $(t-1,2)$ and $(t,1)$.

Evaluation of \eqref{eq:v30-divisor-bound} for all divisors of
$p^2-1$ and all permitted code parameters leaves the following
pairs $(p,c)$. No parameter remains in degree eight.
\[
\begin{array}{c|r|l}
 t&p&c\\\hline
 4&11&1,2,3\\
 4&17&3\\
 4&19&1,2,5\\
 4&23&2,3,4\\
 4&31&2,4\\
 4&47&3,4\\
 5&11&1,2,3
\end{array}
\]
This finite divisor calculation consists of $936$ comparisons when
distinct $(k,L)$ pairs are counted once. If the repeated degree-eight
pair is also counted, there are $956$ comparisons, with the same
exceptional cases. The two preceding tables and
\eqref{eq:v30-divisor-bound} specify all bounds and ranges. The
supplementary material lists the complete remaining parameter tuples, not
merely their projections onto $(t,p,c)$.

In degree four at $p=17$, use the five invariant sets with a fixed
number of nonzero coordinates. Their cardinalities are
$\binom4s288^s$, for $0\le s\le4$, with square classes
\[
 1,\ 2,\ 6,\ 2,\ 1.
\]
If such a set contributes one to $Q_\alpha$, it is a single orbit
with a square-order stabilizer, so its square class equals that
of $|K|$. At most two of these five sets have any given square
class. Hence $Q_\alpha\ge8=2\sqrt{16}$.

For the other degree-four pairs, apply
Lemma~\ref{lem:v30-four-primary}. The prime $\ell$ and the
smallest bound in \eqref{eq:v30-four-primary}, over the complete
parameter tuples not already settled by \eqref{eq:v30-divisor-bound},
and all $u,v$ with $\max(u,v)=e$, are
\[
\begin{array}{c|r|l}
 p&\ell&Q_\alpha\text{ at least}\\\hline
 11&5&151/24\\
 19&3&307/6\\
 23&11&36395/192\\
 31&5&557/12\\
 47&23&1240583/192
\end{array}
\]
Here $e=v_\ell(a)$ is one, except for $p=19$, where it is two.
The coordinate radical order $m$ in \eqref{eq:v30-divisor-bound}
is prime to $\ell$. All the displayed bounds exceed the required value,
except $151/24$, whose ceiling is $7>2\sqrt{10}$.

Finally let $t=5$ and $p=11$. The exact remaining
$(c,k,L,m)$ are
\[
 (1,4,2,3),\quad(3,4,2,1),\quad
 (2,5,1,3),\quad(3,5,1,2).
\]
If $|P|\le10$, doubling the earlier bounds settles these cases.
Otherwise $P=\AGL(1,5)$. Its action on $D_5\le C_5^5$
is the ordinary coordinate action, because Frobenius acts trivially
on fifth roots of unity. Lemma~\ref{lem:v30-five-form} gives
$D_5\le\rad(\beta|_D)$. Let $z=\dim_{\F_5}D_5$, so
$1\le z\le5$. On an $s$-coordinate projection its rank is at
most $\min(s,z)$. Consequently the scalar index times the
complementary stabilizer order is at least $5^{|z-s|}$.
The coordinate radical groups of order $m$ are prime to five, and
therefore
\[
 Q_\alpha\ge\frac1{20\cdot2^k}
       \sum_{s=0}^5\binom5s c^s m^{5-s}5^{|z-s|}.
\]
The minimum numerator for the first two parameter choices is
$7720$, and for the last two it is $24805$. The resulting bounds
are respectively $193/8$ and $4961/128$, both greater than
$2\sqrt{10}$. This proves every remaining case.
\end{proof}

\begin{corollary}\label{cor:v30-quadratic-complete}
Let $p$ be odd, and let $K\le\GammaL_1(p^2)\wr S_t$ be
solvable with transitive coordinate image. Then
$Q_\alpha(K,\F_{p^2}^{\,t})\ge2\sqrt{p-1}$ for every factor
set on $K$.
\end{corollary}
\begin{proof}
Apply Theorem~\ref{thm:v30-primitive-quadratic} when the
coordinate image is primitive, and
Theorem~\ref{thm:v26-imprimitive-complete} otherwise.
\end{proof}

\begin{corollary}\label{cor:v30-local-dimension-two}
In Lemma~\ref{lem:v27-local-model}, suppose that the primitive
local space has dimension at least two over $\F_p$. Then
$Q_\alpha(G,V)\ge2\sqrt{p-1}$ for every factor set on $G$.
\end{corollary}
\begin{proof}
For local dimension at least three, use
Corollary~\ref{cor:v27-global-endpoint}. In dimension two, a
semilinear local action is covered by
Corollary~\ref{cor:v30-quadratic-complete}. Otherwise the local
structure established in the proof of
Theorem~\ref{thm:v28-two-nonsemilinear} supplies a normal $Q_8$.
Use that theorem for two summands, and
Theorem~\ref{prop:q8-residual} for at least three summands.
All applications retain the factor set of the original group.
\end{proof}

\subsubsection{Zero and repetition Frobenius codes}\label{sec:repetition}
The repetition code specifies simultaneous Frobenius action but does
not determine the scalar subgroup. The following example shows that
it does not imply the scalar-index divisibility considered below.

\begin{lemma}\label{lem:repetition-index-counterexample}
There is a faithful irreducible solvable $7'$-group with three
semilinear blocks, primitive permutation image, and repetition
Frobenius code for which $D=(\F_{49}^*)^3$. In particular, all
projection indices $a_S$ equal one.
\end{lemma}
\begin{proof}
On $V=\F_{49}^3$, let $D=(\F_{49}^*)^3$, let $f$ apply Frobenius
in every coordinate, and let $\sigma$ cyclically permute the
coordinates. Then
\[
 K=D\rtimes(\langle f\rangle\times\langle\sigma\rangle)
\]
is solvable of order $48^3\cdot6$, prime to seven. Its three
coordinate modules are pairwise nonisomorphic irreducible
$\F_7D$-modules and are permuted transitively by $\sigma$.
Thus $V$ is faithful and irreducible, the permutation image is
primitive, and the field code is $\langle(1,1,1)\rangle$.
Nevertheless $a_S=1$ for every support, so
$2^{|S|-1}\mid a_S$ fails when $|S|=2$.
\end{proof}

We use Proposition~\ref{prop:adjacent-supports} with the scalar
subgroup $D$ throughout.

\begin{lemma}\label{lem:four-odd-radical}
In the setting of Subsection~\ref{sec:uniform-radical}, suppose that
$t=4$, $P=S_4$, $c=1$, and $h\le2$. If an odd prime $r$ divides
$p-1$, then
\[
 Q_\alpha(K,V)\ge
 \frac{r^2+3r+4}{24}\sqrt{p^2-1}>2\sqrt{p-1}.
\]
\end{lemma}
\begin{proof}
Let $A_r$ be the Sylow $r$-subgroup of $A=\F_{p^2}^*$, and let
$D_r=D\cap A_r^4$. Since $r$ is odd and divides $p-1$, Frobenius
fixes $A_r$ pointwise. Thus the action of $K$ on $D_r$ factors
through the ordinary coordinate action of $S_4$, even when the
semilinear lifts are not split.

Let $E$ be the normal Klein four subgroup of $S_4$. Over the cyclic
$r$-group $A_r$, its four eigenspaces are the cyclic subgroups in the
directions
\[
 (1,1,1,1),\quad (1,1,-1,-1),\quad
 (1,-1,1,-1),\quad (1,-1,-1,1).
\]
The associated projections have denominator four, which is invertible
on $A_r$. They preserve $D_r$, so $D_r$ is the direct sum of its
intersections with these four cyclic eigenspaces. An alternating
bicharacter is trivial on each cyclic summand. Distinct summands
are orthogonal: some element of $E$ acts with opposite signs on
them, and invariance forces the value of their pairing to have
order dividing two. The group has odd order, so the value is one.
Hence $\beta|_{D_r}=1$. Bicharacters are trivial between primary
components of coprime orders, and therefore
\[
 D_r\le\rad(\beta|_D).
\]

The group $S_4$ permutes the three nontrivial eigenspaces transitively.
If their intersections with $D_r$ are all trivial, subdirectness
forces $D_r=\Delta(A_r)$. In that case
$a_S\ge r^{|S|-1}$ for every nonempty support $S$.
The sum in \eqref{eq:adjacent-refined}, with $i=4$, is at least
\[
 1+3+3r+r^2.
\]
Otherwise $D_r$ contains the order-$r$ subgroup in each of the three
nontrivial eigenspaces. Their sum is
\[
 U=\{(x_1,x_2,x_3,x_4)\in C_r^4:
                    x_1+x_2+x_3+x_4=0\}.
\]
For $S\subseteq\{1,2,3\}$, the subgroup
$U\cap A^{(S\cup\{4\})^c}$ has order
$r^{\max\{2-|S|,0\}}$ and lies in
$R_S\cap L_{S\cup\{4\}}$. Consequently the same sum is at least
\[
 r^2+3r+3+1.
\]
Since $h|P|\le48$, \eqref{eq:adjacent-refined} proves the displayed
bound. Finally $r\ge3$ and $p\ge7$, and
\[
 \left(\frac{r^2+3r+4}{24}\right)^2(p+1)
 \ge\left(\frac{11}{12}\right)^2\cdot8>4.
\]
\end{proof}

\begin{theorem}\label{thm:primitive-small-code}
In the setting of Subsection~\ref{sec:uniform-radical}, suppose that
$P$ is primitive and $|C|\le2$. Then
\[
 Q_\alpha(K,V)\ge2\sqrt{p-1}
\]
for every odd prime $p$ and every factor set $\alpha$ on $K$.
The scalar subgroup is arbitrary, and no splitting of $K/D$ is
assumed. Thus both the repetition and the zero Frobenius-code
cases are covered.
\end{theorem}
\begin{proof}
The support-cardinality bound and
Proposition~\ref{prop:adjacent-supports} give
\begin{equation}\label{eq:small-code-two-bounds}
 Q_\alpha(K,V)\ge t+1,
 \qquad
 Q_\alpha(K,V)\ge
 \frac{2^{t-1}}{|P|}\sqrt{p^2-1}.
\end{equation}

First suppose that $t\ge8$. By \cite[Corollary~3.3]{Wolf},
\[
 |P|\le24^{-1/3}t^\eta<\frac7{20}t^{13/4},
 \qquad
 \eta=1+\log_9(48\cdot24^{1/3})<\frac{13}{4}.
\]
For every integer $t\ge8$,
\begin{equation*}
 2^{2t-2}\bigl((t+1)^2+8\bigr)>
 \frac{49}{25}t^{13/2}>16|P|^2.
\end{equation*}
At $t=8$, the first inequality is equivalent, after squaring, to
\[
 (25\cdot2^{14}\cdot89)^2>49^2\cdot8^{13}.
\]
The quantity $2^{2t-2}((t+1)^2+8)/t^{13/2}$ increases with
integer $t\ge8$, since the ratio of successive values is greater than $4(8/9)^{13/2}>4(8/9)^7>1$.
Corollary~\ref{cor:adjacent-order-criterion}, using $c\ge1$,
$h\le2$, and $s\ge t+1$, now proves the assertion.

A solvable primitive group has prime-power degree. The degrees below
eight are therefore $2,3,4,5,7$; degree one follows directly from
\eqref{eq:adjacent-supports}. In prime degree $t$, the order is at
most $t(t-1)$. For $t=2$, the second bound in
\eqref{eq:small-code-two-bounds} is at least $\sqrt{p^2-1}$,
which suffices. For $t=3$, it is at least
$\frac23\sqrt{p^2-1}$, which suffices for $p\ge11$.
The four support cardinalities cover $p=3,5$. At $p=7$ the same
quantitative bound is greater than four, so integrality gives
$Q_\alpha(K,V)\ge5>2\sqrt6$.
For $t=5$, the quantitative bound is
$\frac45\sqrt{p^2-1}$ and suffices for $p\ge7$; the support bound
covers $p=3,5$. For $t=7$, the bound
$\frac{32}{21}\sqrt{p^2-1}$ suffices for every odd $p$.

It remains to treat $t=4$. If $|P|\le12$, the bounds
$Q_\alpha\ge5$ and $Q_\alpha\ge\frac23\sqrt{p^2-1}$ cover all
odd primes. Otherwise $P=S_4$. When $c\ge2$,
\eqref{eq:adjacent-supports} gives
\[
 Q_\alpha(K,V)\ge\frac98\sqrt{p^2-1}>2\sqrt{p-1}.
\]
Hence assume $c=1$. The bounds $Q_\alpha\ge5$ and
$Q_\alpha\ge\frac13\sqrt{p^2-1}$ cover $p\le7$ and $p\ge37$.
For $p\in\{11,13,19,23,29,31\}$, an odd prime divides $p-1$,
so Lemma~\ref{lem:four-odd-radical} applies.

Finally let $p=17$. For $0\le j\le4$, the $K$-invariant set of
vectors with exactly $j$ nonzero coordinates has size
\[
 N_j=\binom4j288^j.
\]
If one such set contributes exactly one to $Q_\alpha$, it is one
$K$-orbit and the corresponding twisted stabilizer algebra has one
simple module. The stabilizer order is therefore a square, so
$N_j$ has the same square class as $|K|$ in
$\mathbb Q_{>0}^*/(\mathbb Q_{>0}^*)^2$.
The square classes of $N_0,\ldots,N_4$ are
\[
 1,\ 2,\ 6,\ 2,\ 1.
\]
At most two of the five sets can contribute one. Each of the other
three contributes at least two, and hence
\[
 Q_\alpha(K,V)\ge2+3\cdot2=8=2\sqrt{17-1}.
\]
This completes the proof.
\end{proof}

\subsubsection{Small Frobenius codes with imprimitive coordinate image}
We retain the notation of Subsection~\ref{sec:uniform-radical}. In the
remainder of this subsection, $h=|C|\le2$. Transitivity implies that $C$
is either zero or the span of the all-one word. Write
\[
 \delta=24^{1/3},\qquad
 s(P)=|2^\Omega/P|,\qquad B_P=\frac{2^{t-1}}{|P|}.
\]
The support bound and Proposition~\ref{prop:adjacent-supports} give
\begin{equation}\label{eq:v24-basic}
 Q_\alpha(K,V)\ge s(P),\qquad
 Q_\alpha(K,V)\ge B_P\sqrt{p^2-1}.
\end{equation}
In particular, $B_Ps(P)\ge4$ suffices for \eqref{eq:goal}: if
$p-1>s(P)^2/4$, then $B_P\sqrt{p+1}>B_Ps(P)/2\ge2$.

\begin{lemma}\label{lem:v24-permutation}
The following permutation estimates hold.
\begin{enumerate}[label=\textup{(\roman*)},leftmargin=2.2em]
\item If $H$ is a solvable primitive permutation group of degree
$b\ge5$, then $9|H|<2^b(b+1)$.
\item If $T$ is a solvable transitive permutation group of degree
$r\ge2$, and $f_3(T)$ is its number of orbits on three-colorings,
then $2^rf_3(T)\ge10|T|$.
\item Suppose that $P$ preserves $r\ge2$ blocks of size $b$, and
let $N$ be the kernel on the blocks. If
\[
 |N|\le\left(\frac{2^b(b+1)}9\right)^r,
\]
then \eqref{eq:goal} holds. It also holds whenever $b=2$, without
any further hypothesis on $N$.
\end{enumerate}
\end{lemma}
\begin{proof}
We use \cite[Theorem~3]{Dixon} and
\cite[Corollary~3.3]{Wolf} in the forms
\[
 |T|\le\delta^{r-1},\qquad
 |H|<\frac7{20}b^{13/4}
 \quad\hbox{when $H$ is primitive}.
\]
For (i), the prime degrees five and seven give respectively
$|H|\le20$ and $|H|\le42$. In degree eight, $H$ is affine, so
$|H|=8|H_0|$ with $|H_0|$ dividing $|\GL(3,2)|=168$.
The displayed bound is less than $304$, so $|H_0|<38$ and hence
$|H_0|\le28$. Thus $|H|\le224<2^8\cdot9/9$.
There is no primitive solvable group of degree six. For $b\ge9$, it
suffices to check
\[
 \frac{20\,2^b(b+1)}{7b^{13/4}}>9.
\]
At $b=9$ this follows from the integer inequality
\[
 (20\cdot2^9\cdot10)^4>63^4\cdot9^{13}.
\]
The ratio of successive terms is greater than
$2(9/10)^4>1$.

For primitive $H$ of degree $b\ge2$, color multiplicities give
$f_3(H)\ge\binom{b+2}{2}$. In degrees $2,3,4,5,7$, the order
bounds $2,6,24,20,42$, respectively, give
\[
 2^bf_3(H)\ge10|H|.
\]
For $b\ge8$, the same assertion follows from the primitive order
bound. At eight, the required integer comparison is
\[
 (2\cdot2^8\cdot45)^4>7^4\cdot8^{13};
\]
the ratio thereafter is greater than $2(8/9)^4>1$.
Now suppose that $T$ is imprimitive. A minimal nontrivial block has
size $b\ge2$, its induced group $H$ is primitive, and there are
$u\ge2$ blocks with induced group $R$. The standard permutation
embedding gives $T\le H\wr R$. For ordinary coloring orbits this
implies
\[
 f_3(T)\ge\frac{f_3(H)^u}{|R|},\qquad
 |T|\le |H|^u|R|.
\]
Consequently
\[
 \frac{2^rf_3(T)}{|T|}
 \ge\frac{10^u}{|R|^2}
 \ge10\left(\frac{10}{\delta^2}\right)^{u-1}\ge10,
\]
since $10^3>24^2$. This proves (ii). Only ordinary coloring orbits,
not twisted class numbers, were compared with the wreath product.

For (iii), let $T=P/N$ act on the $r$ blocks. The number of nonzero
coordinates in each block gives $b+1$ colors, so
\[
 s(P)\ge\frac{(b+1)^r}{|T|},\qquad |P|=|N||T|.
\]
The assumed bound therefore gives
\[
 B_Ps(P)\ge\frac{9^r}{2|T|^2}
 \ge\frac92\left(\frac9{\delta^2}\right)^{r-1}>4.
\]
If $b=2$, use instead $|N|\le2^r$ and $s(P)\ge f_3(T)$.
Part (ii) gives
\[
 B_Ps(P)\ge\frac{2^{r-1}f_3(T)}{|T|}\ge5.
\]
In both cases \eqref{eq:v24-basic} proves the assertion.
\end{proof}

The next lemma distinguishes small coupled kernels from kernels
containing independent local normal subgroups. All groups in this
lemma are ordinary permutation groups.

\begin{lemma}\label{lem:v24-coupled}
\begin{enumerate}[label=\textup{(\roman*)},leftmargin=2.2em]
\item Let $M\le S_3^r$ be normalized by a subgroup of $S_3\wr S_r$
which is transitive on the $r$ factors. Then either
$C_3^r\le M$ or $|M|\le3^r$.
\item Let $P\le S_4\wr T$ be transitive on the $r$ four-point
blocks, let $N$ be its kernel on these blocks, and assume that every
coordinate projection $N_i$ contains $A_4$. Set
$E=N\cap V_4^r$, using the normal Klein four subgroup in each factor.
Then either $E=V_4^r$ or $|N|\le6^r$.
\end{enumerate}
\end{lemma}
\begin{proof}
For (i), set $J=M\cap C_3^r$ and let $A=M/J\le C_2^r$ be the
coordinate sign image. Regard $J$ as an $A$-invariant subspace of
$\F_3^r$. If $J$ contains a coordinate line, transitivity of the
normalizer gives all coordinate lines. Otherwise partition the
coordinates according to equality of their sign characters on $A$,
and let the $k$ classes have sizes $b_1,\ldots,b_k$.
Since $|A|$ is prime to three, $J$ is the direct sum of its
intersections with these character spaces. Each intersection is
proper, since a full character space contains a coordinate line.
Thus $|J|\le3^{r-k}$. The sign image is constant on each class, so
$|A|\le2^k$, and
\[
 |M|\le3^{r-k}2^k\le3^r.
\]
This argument includes the trivial sign character and does not assume
that $M$ splits over $J$.

For (ii), let $M=N/E\le S_3^r$ under the quotient
$S_4^r/V_4^r\cong S_3^r$, and set $J=M\cap C_3^r$.
Every coordinate projection of $J$ is $C_3$: the corresponding
projection of $M$ is $C_3$ or $S_3$, whereas $M/J$ is a two-group.
The action of $J$ on each coordinate $V_4$ is therefore an
irreducible two-dimensional $\F_2J$-module. Its character over
$\F_4$ is specified by a nonzero linear functional
$\lambda_i:J\to\F_3$, up to replacing $\lambda_i$ by $-\lambda_i$.
Let the $k$ equivalence classes have sizes $b_1,\ldots,b_k$.

If $E$ contains one full coordinate $V_4$, conjugation by $P$ gives
$E=V_4^r$. Assume otherwise. The group $J$ has odd order, so $E$
is the direct sum of its intersections with the $k$ isotypic
components. In a component of multiplicity $b_j$, every submodule
has even dimension; a full component contains a coordinate $V_4$.
Its intersection with $E$ consequently has dimension at most
$2(b_j-1)$. Hence $|E|\le4^{r-k}$.

The functionals in one class agree up to sign, and together all
coordinate functionals separate the elements of $J$. Thus
$|J|\le3^k$. A coordinate sign vector from $M/J$ acts on these
functionals by sign changes. Since it preserves every relation
$\lambda_i=\pm\lambda_j$, its entries are constant on each class.
Therefore $|M/J|\le2^k$, and
\[
 |N|=|E||M|\le4^{r-k}6^k\le6^r.
\]
\end{proof}

\begin{lemma}\label{lem:v24-product}
Suppose that $c=1$, that $P$ preserves $r$ blocks of size $b$, and
that an odd prime $\ell$ divides $|A|$. Write $D_\ell$ for the
Sylow $\ell$-subgroup of $D$. Suppose that on each block one of the
following holds:
\begin{enumerate}[label=\textup{(\roman*)},leftmargin=2.2em]
\item every element of $D_\ell$ is constant on that block;
\item the subgroup of $C_\ell^b$ whose coordinate product is one,
supported on that block, lies in $\rad(\beta|_D)$.
\end{enumerate}
For $m\ge0$ define
\[
 F_m(\ell)=\frac{(\ell+1)^m+\ell-1}{\ell}.
\]
Then
\begin{equation}\label{eq:v24-product}
 Q_\alpha(K,V)\ge
 \frac{2\sqrt{p^2-1}}{h|P|}
 F_{b-1}(\ell)F_b(\ell)^{r-1}.
\end{equation}
No independence is assumed between the constant parts on different
blocks.
\end{lemma}
\begin{proof}
Fix a coordinate $i$ in the first block and use
\eqref{eq:adjacent-refined}. If $S$ meets a block of type (i) in
$s$ coordinates, constancy of the Sylow projection forces a factor
at least $\ell^{\max\{s-1,0\}}$ in $a_S$. These factors multiply
over all type (i) blocks: the projected subgroup lies in the product
of the corresponding constant-coordinate subgroups, regardless of
any further correlations.

On a type (ii) block with $z$ coordinates outside
$S\cup\{i\}$, the supported augmentation subgroup contributes
$\ell^{\max\{z-1,0\}}$ to
$|R_S\cap L_{S\cup\{i\}}|$. These subgroups have disjoint supports,
so their orders multiply. Finally,
\[
 \sum_{s=0}^m\binom ms\ell^{\max\{s-1,0\}}=F_m(\ell).
\]
Complementation gives the same sum for a block of type (ii).
Summing over $S\subseteq\Omega\setminus\{i\}$ therefore gives
$F_{b-1}(\ell)$ from the first block and $F_b(\ell)$ from every
other block. Substitution proves \eqref{eq:v24-product}.
\end{proof}

The following lemma supplies the field lifts needed for the three- and
four-point blocks. A conjugation by a coordinatewise Frobenius map changes
neither the orbit sum nor any of the scalar projection indices.
Write $\overline K=K/D\le C_2^t\rtimes P$.

\begin{lemma}\label{lem:v24-lifts}
Suppose that $h\le2$.
\begin{enumerate}[label=\textup{(\roman*)},leftmargin=2.2em]
\item Suppose that $P$ preserves $r\ge2$ triples, contains the
independent local subgroups $C_3^r$, and induces $S_3$ in the
stabilizer of each triple. If $c=1$ and $\ell\ge5$ divides
$p^2-1$, then the alternatives of Lemma~\ref{lem:v24-product}
hold on all triples.
\item Suppose that $P$ preserves $r\ge2$ four-point blocks.
Let $N$ be its block kernel. Assume either that $A_4^r\le N$, or
that $r\ge3$, $V_4^r\le N$, and every projection $N_i$ contains
$A_4$. If $c=1$ and $\ell$ is any odd prime dividing $p^2-1$, the
same alternatives hold on all four-point blocks.
\end{enumerate}
\end{lemma}
\begin{proof}
The field kernel $C$ is contained in the diagonal $C_2$, which is
central in $C_2^t\rtimes P$.

For (i), the inverse image of a local $C_3$ in $\overline K$
has a unique subgroup of order three. Its elements have no field
component outside their triple, since the field group has exponent
two. On the triple the permutation action is regular. Its field
cocycle can be removed by coordinatewise Frobenius conjugation:
choose a reference coordinate and transport its field label to the
other coordinates. There is no nontrivial point stabilizer, so these
choices are consistent. The different triples can be treated
independently. Their local three-cycles are now pure permutations.

The stabilizer of a triple normalizes this pure $C_3$, by uniqueness
of the order-three lift. It follows that the field component of
any such element is constant on the triple. On a cyclic Sylow
$\ell$-subgroup of $\F_{p^2}^*$, Frobenius is either the identity
or inversion. Hence an element inducing a transposition acts on the
triple as a transposition, possibly multiplied by the common sign
$-1$.

Use additive notation on $D_\ell$ and identify the cyclic Sylow
subgroup with $R=\mathbb Z/\ell^e\mathbb Z$. Since three is a unit
in $R$, the local three-cycle $\sigma_i$ gives
\[
 D_\ell=C_{D_\ell}(\sigma_i)\oplus U_i,
 \qquad U_i=[D_\ell,\sigma_i].
\]
The subgroup $U_i$ is supported on its triple and lies in the
augmentation module $W_i=\{(x_1,x_2,x_3):x_1+x_2+x_3=0\}$.
It is invariant under the ordinary $S_3$ action, since the possible
common sign does not affect subgroup invariance. In fact
$U_i=\ell^aW_i$ for some $a$. To see this, let $I$ be the ideal
generated by all coordinate differences in $U_i$. Subtracting a
transposed vector and permuting coordinates gives $IW_i\le U_i$.
Conversely, $3x_i=(x_i-x_j)+(x_i-x_k)$ gives $U_i\le IW_i$.

On $U_i$, a transposition has determinant $-1$, so invariance forces
the alternating bicharacter to equal its inverse. Its values have
odd order, and hence $\beta|_{U_i}=1$. Also
$[U_i,\sigma_i]=U_i$, so $U_i$ is orthogonal to
$C_{D_\ell}(\sigma_i)$. Thus $U_i\le\rad(\beta|_{D_\ell})$.
Primary components of coprime orders are orthogonal, giving
$U_i\le\rad(\beta|_D)$. If $U_i=0$, all scalar coordinates on
the triple agree. Otherwise $U_i$ contains the order-$\ell$
augmentation subgroup. This proves (i).

For (ii), first suppose that $A_4^r\le N$. The inverse image of a
local $A_4$ in $\overline K$ splits over $C$ by evaluating the
field component at one coordinate outside its block. If $C=1$,
no splitting is needed; if $|C|=2$, the kernel of this evaluation
maps isomorphically onto the local $A_4$. Every other outside
coordinate also has zero field component on this complement,
since $\Hom(A_4,C_2)=0$. Its action on the four-point block is a
permutation action with a binary field cocycle. Such a cocycle is a
coboundary because the point stabilizer is $C_3$ and has no
homomorphism to $C_2$. Explicitly, transport a field label from one
coordinate to the others; the only ambiguity belongs to that point
stabilizer and has zero field value. This makes the local $A_4$
pure after a coordinatewise Frobenius conjugation.

Now assume instead that $r\ge3$ and only $V_4^r\le N$ is given.
Let $E_i$ be one local Klein four group and let $\widetilde E_i$
be its inverse image in $\overline K$. The square of any element
of $\widetilde E_i$ has zero field component outside its block.
Since the square lies in $C$, it is the identity. Thus
$\widetilde E_i$ is elementary abelian. For $i\ne j$, the
commutator $[\widetilde E_i,\widetilde E_j]$ lies in $C$ and has
zero field component outside their two blocks. A third block exists,
so this commutator is trivial.

Consequently the field component of an element of
$\widetilde E_i$ is constant on every other block: commutation
with $\widetilde E_j$ makes it invariant under the regular action
of $E_j$. If $|C|=2$, select the complement $E_i^0$ on which this
constant is zero at one chosen other block; if $C=1$, set
$E_i^0=\widetilde E_i$. This complement is normalized by the
inverse image of $N$, because $N$ fixes each block and field
components outside the $i$th block are constant on blocks.
Each outside field evaluation is therefore an invariant
homomorphism $E_i^0\to C_2$. An element of $N_i$ of order three
permutes the three nonzero elements of $E_i$, so these
homomorphisms are all zero. Thus $E_i^0$ is supported on its own
block. Its regular permutation action allows its field cocycle to
be removed, as above. These conjugations are independent on the
blocks and make all local $E_i$ pure. An element of $N$ normalizing
such a pure regular $E_i$ has field component constant on its block.

In either case the local Klein four groups are pure. On
$D_\ell$, each has the four cyclic eigendirections
\[
 (1,1,1,1),\quad(1,1,-1,-1),\quad
 (1,-1,1,-1),\quad(1,-1,-1,1).
\]
The corresponding projections have denominator four, invertible
on the Sylow $\ell$-subgroup, and preserve $D_\ell$. Each
nontrivial eigenspace is supported on its block and is cyclic.
Distinct eigenspaces are orthogonal: a suitable element acts on
them with opposite signs, forcing their pairing to have order at
most two. The cyclic eigenspaces themselves have trivial alternating
form. Hence all nontrivial eigenspace intersections with $D_\ell$
lie in $\rad(\beta|_D)$.

The normalizing action on each block contains a three-cycle on the
three nontrivial eigendirections. A possible common Frobenius sign
does not change these directions. Either all three intersections
are zero, in which case the scalar coordinates are constant on the
block, or all three contain their order-$\ell$ subgroups. Their
sum is the full order-$\ell$ augmentation subgroup on the block.
This proves (ii).
\end{proof}

\begin{proposition}\label{prop:v24-small-blocks}
Suppose that $h\le2$ and that $P$ has a block system with block
size two, three, or four. Then \eqref{eq:goal} holds for every
odd prime $p$ and every factor set on $K$.
\end{proposition}
\begin{proof}
If $c\ge2$, Proposition~\ref{prop:adjacent-supports} and
\cite[Theorem~3]{Dixon} give
\[
 Q_\alpha(K,V)\ge
 \frac{3^{t-1}}{|P|}\sqrt{p^2-1}
 \ge\sqrt{p^2-1}\ge2\sqrt{p-1}.
\]
Hence assume $c=1$. Let $r\ge2$ be the number of blocks, let
$N$ be the kernel on them, and set $T=P/N$. Block size two is
already covered by Lemma~\ref{lem:v24-permutation}(iii).

Suppose the block size is three. If $|N|\le3^r$, the same lemma
applies, since $2^3\cdot4/3=32/3>9$. Otherwise
Lemma~\ref{lem:v24-coupled}(i) gives $C_3^r\le N$.
The group induced by the stabilizer of a triple is $C_3$ or $S_3$.
In the first case $|N|\le3^r$, so only the second case remains.
If an odd prime $\ell\ge5$ divides $p^2-1$,
Lemmas~\ref{lem:v24-lifts} and \ref{lem:v24-product} give
\[
 \begin{split}
 Q_\alpha(K,V)
 &\ge\frac{F_2(\ell)F_3(\ell)^{r-1}}{6^r|T|}
           \sqrt{p^2-1}\\
 &\ge\frac43\left(\frac{44}{6\delta}\right)^{r-1}
           \sqrt{p^2-1}>2\sqrt{p-1}.
 \end{split}
\]
Here $F_2(5)=8$, $F_3(5)=44$, and $44>6\delta$.

The only odd primes for which $p^2-1$ has no prime divisor at least
five are $3,5,7,17$. Indeed, since $\gcd(p-1,p+1)=2$, such a prime
satisfies either $3^v-1=2^u$ or $3^v+1=2^u$. Reduction modulo eight
settles odd $v$; for even $v$, factor $3^v-1$ into the two consecutive
even factors $3^{v/2}-1$ and $3^{v/2}+1$, or use
$3^v+1\equiv2\pmod8$. These give exactly the four stated primes.
The unordered zero-count profiles on the triples give
$Q_\alpha\ge\binom{r+3}{3}\ge10$, which covers all four.

Finally suppose the blocks have size four. If their stabilizer
induces $C_4$, $V_4$, or $D_8$, then $|N|\le8^r$.
Otherwise it induces $A_4$ or $S_4$. Its normal subgroup $N_i$
is either contained in the local $V_4$ or contains $A_4$.
The former case again gives $|N|\le8^r$. In the latter case,
Lemma~\ref{lem:v24-coupled}(ii) either gives $|N|\le6^r$ or
$E=V_4^r\le N$. All the small-kernel cases satisfy
Lemma~\ref{lem:v24-permutation}(iii), since $2^4\cdot5/8=10>9$.

Assume $E=V_4^r$. If $r\ge3$, Lemma~\ref{lem:v24-lifts}(ii)
applies. For $r=2$, let $M=N/E\le S_3^2$. If $C_3^2\le M$,
then $A_4^2\le N$, so that lemma still applies. Otherwise
Lemma~\ref{lem:v24-coupled}(i) gives $|M|\le9$, and hence
$|P|\le2\cdot16\cdot9=288$. In degree eight there are at least
$\binom62=15$ unordered zero-count profiles. Thus
$B_Ps(P)\ge128\cdot15/288=20/3>4$, which settles this case.

It remains to use the scalar alternatives. If $p=3$, the support
bound suffices. If $p\ge5$, the prime three divides $p^2-1$ and
\eqref{eq:v24-product} gives
\[
 Q_\alpha(K,V)\ge
 \frac{22\cdot86^{r-1}}{24^r|T|}\sqrt{p^2-1}
 \ge\frac{11}{12}\left(\frac{86}{24\delta}\right)^{r-1}
        \sqrt{p^2-1}>2\sqrt{p-1}.
\]
Indeed, $86^3>24^4$ and
$(11/12)^2(p+1)\ge121/24>4$. This completes the proof.
\end{proof}

\begin{theorem}\label{thm:v24-all-small-code}
Let $p$ be an odd prime and let $K$ be a solvable subgroup of
$\GammaL_1(p^2)\wr S_t$ with transitive coordinate permutation
image. Let $D=K\cap(\F_{p^2}^*)^t$ and let $C$ be the kernel
of $K/D$ on the coordinates. If $|C|\le2$, then
\[
 Q_\alpha(K,\F_{p^2}^{\,t})\ge2\sqrt{p-1}
\]
for every factor set $\alpha$ on $K$. In particular, the zero and
repetition Frobenius-code cases are proved for every solvable
transitive permutation image, whether primitive or imprimitive.
No independence of the scalar subgroup or splitting of $K/D$ is
assumed.
\end{theorem}
\begin{proof}
The case $c\ge2$ follows from the first inequality in the proof of
Proposition~\ref{prop:v24-small-blocks}. Suppose that $c=1$.
A primitive permutation image is covered by
Theorem~\ref{thm:primitive-small-code}; degree one also follows
directly from \eqref{eq:adjacent-supports}.

If $P$ is imprimitive, choose a minimal nontrivial block of size
$b\ge2$, with $r\ge2$ conjugate blocks. The induced group $H$ on
that block is primitive. If $b\le4$, apply
Proposition~\ref{prop:v24-small-blocks}. If $b\ge5$, the block
kernel satisfies $|N|\le|H|^r$, and
Lemma~\ref{lem:v24-permutation}(i) gives
\[
 |N|<\left(\frac{2^b(b+1)}9\right)^r.
\]
Part (iii) of the same lemma proves the assertion.
\end{proof}

The zero and global repetition codes are covered by
Theorem~\ref{thm:v24-all-small-code}. Codes with several equality classes
are treated in Subsection~\ref{sec:v25-mixed}, without assuming that the
scalar subgroup factors across those classes.

\subsection{Repeated functionals and scalar correlations}\label{sec:v25-mixed}
Throughout this subsection, $K$, $P$, $D$, $A$, $C$, $a$, and $c$ have the
meaning fixed in Subsection~\ref{sec:uniform-radical}. In particular,
$D=K\cap(\F_{p^2}^*)^t$, and $A$ is its common coordinate image.
Let $h=|C|$ and $s(P)=|2^\Omega/P|$. All factor sets are restrictions of
one factor set $\alpha$ on $K$.

\subsubsection{Repeated functionals and proper scalar images}
For $i\in\Omega$, let $\lambda_i:C\to\F_2$ be the $i$th coordinate
functional. Equality of these functionals defines a $P$-invariant
partition. If there are $r$ classes of size $b$, then $t=br$ and
$h\le2^r$. This bound concerns only the field code; it imposes no
additional scalar index on $D$.

\begin{theorem}\label{thm:v25-repeated-proper}
Suppose that $c\ge2$ and that the coordinate functionals of $C$ are
not pairwise distinct. Then
\[
 Q_\alpha(K,V)\ge2\sqrt{p-1}.
\]
No independence of the permutation kernel on the equality classes is
assumed.
\end{theorem}
\begin{proof}
If there is only one equality class, then $h\le2$ and
Theorem~\ref{thm:v24-all-small-code} applies. Assume that $r,b\ge2$.
Let $N$ be the kernel of $P$ on the classes and let $T=P/N$, of degree
$r$. Set $\delta=24^{1/3}$ and
\[
 B=\frac{2(c+1)^{t-1}}{h|P|}.
\]
Proposition~\ref{prop:adjacent-supports} gives
$Q_\alpha\ge B\sqrt{p^2-1}$, while $Q_\alpha\ge s(P)$. Consequently
$Bs(P)\ge4$ suffices: below $p-1=s(P)^2/4$ use the second bound,
and above it use $B\sqrt{p+1}>Bs(P)/2$.

The number of occupied coordinates in each class is invariant under
$N$, so
\[
 s(P)\ge\frac{(b+1)^r}{|T|}.
\]
Also $|T|\le\delta^{r-1}$ by \cite[Theorem~3]{Dixon}.
For $b\ge4$, the action induced on a class is solvable, whence
$|N|\le\delta^{(b-1)r}$. Since $c+1\ge3$ and $h\le2^r$,
\[
 Bs(P)\ge\frac{2\delta^2}{3}
 \left(\frac{3^b(b+1)}{2\delta^{b+1}}\right)^r>4.
\]
Indeed, $2\delta^2/3>4$, the expression in parentheses increases with
$b$, and at $b=4$ its cube is greater than one because
$405^3>8\cdot24^5$.

For $b=3$, use $|N|\le6^r$ instead. This gives
\[
 Bs(P)\ge\frac{2\delta^2}{3}
                  \left(\frac9{\delta^2}\right)^r>4.
\]
For $b=2$, we have $|N|\le2^r$ and $s(P)\ge f_3(T)$, where $f_3(T)$
counts the orbits on three-colorings. Lemma~\ref{lem:v24-permutation}(ii)
gives $2^rf_3(T)\ge10|T|$. Therefore
\[
 Bs(P)\ge\frac{20}{3}\left(\frac98\right)^r>4.
\]
This proves the assertion in every case.
\end{proof}

\subsubsection{Separating codes with an imprimitive permutation image}
We use the binary-code parameters and finite comparisons established
in Subsection~\ref{subsec:binary-parameters}.

\begin{lemma}\label{lem:v25-four-pairs}
If $P$ is transitive of degree four and preserves a partition into two
pairs, then $Q_\alpha(K,V)\ge9$. If the coordinate functionals of $C$
are distinct and nonzero, then \eqref{eq:goal} holds for every odd $p$.
\end{lemma}
\begin{proof}
Let $n=p^2-1$. The six unordered profiles of the numbers of nonzero
coordinates in the two pairs define invariant sets of sizes
\[
 1,\quad4n,\quad2n^2,\quad4n^2,\quad4n^3,\quad n^4.
\]
An invariant set contributing exactly one to $Q_\alpha$ must be a
single orbit whose twisted stabilizer algebra has one simple module.
Its stabilizer order is a square. Hence the square class of the set
size must equal that of $|K|$. The integer $n$ is not a square, and the
six square classes above have multiplicity at most three, even when
$n$ has square class two. At least three of the six sets consequently
contribute at least two, proving $Q_\alpha\ge9$.

For separating coordinate functionals, $\dim C\ge3$. A transitive
invariant hyperplane in $\F_2^4$ is the even-weight code. Thus either
$C=\F_2^4$, of isolation depth one, or $C=E_4$, of isolation depth at
most two. Since $|P|\le8$, Proposition~\ref{prop:all-support-radical}
gives, respectively,
\[
 Q_\alpha\ge\frac{(p+1)^2}{32},\qquad
 Q_\alpha\ge\frac{(p+1)^2}{64}.
\]
The weaker bound proves the assertion for $p\ge29$, and $Q_\alpha\ge9$
covers $p\le19$. At $p=23$, only $E_4$ needs a further observation:
the positive integers $c,m$ in that proposition satisfy $cm\ge6$, so
$c+m\ge5$. Hence $Q_\alpha\ge625/64>2\sqrt{22}$.
\end{proof}

\begin{theorem}\label{thm:v25-separating-imprimitive}
Suppose that $P$ is imprimitive and the coordinate functionals of $C$
are pairwise distinct and nonzero. Then \eqref{eq:goal} holds for every
odd prime and every factor set on $K$.
\end{theorem}
\begin{proof}
For $t\ge80$, use Proposition~\ref{prop:nonrepetition-large-general}.
For $14\le t\le79$, let $k,d,L,K$ be as in
Lemma~\ref{lem:v25-code-depth}. Retaining $|C|=2^k$ in the proof of
Proposition~\ref{prop:all-support-radical} gives
\begin{equation}\label{eq:v25-rank-depth}
 Q_\alpha(K,V)\ge
 \frac{2^{t-k}(p+1)^{t/2}}{2^{Lt/2}|P|}.
\end{equation}
The support bound $Q_\alpha\ge t+1$ covers
$p\le(t+1)^2/4+1$. For larger $p$, the ratio of the right side of
\eqref{eq:v25-rank-depth} to $2\sqrt{p-1}$ is increasing. Its
comparison at $p=(t+1)^2/4+1$, using
$|P|\le24^{(t-1)/3}$, follows by raising the squared comparison to the third power:
the resulting inequality is \eqref{eq:v25-finite-code} with its
factor $3$ removed. Thus the stated integer inequalities settle this range.

The imprimitive degrees below fourteen are $4,6,8,9,10,12$.
Degree four is Lemma~\ref{lem:v25-four-pairs}. For the other degrees,
minimal block systems give the following bounds. The last two columns
are the worst possible pair $(k,L)$ for
\eqref{eq:v25-rank-depth}, among the parameters permitted by
Lemma~\ref{lem:v25-code-depth}.
\[
\begin{array}{c|r|r|r|r}
 t&|P|\text{ at most}&s(P)\text{ at least}&k&L\\\hline
 6&72&10&5&2\\
 8&1152&15&4&3\\
 9&1296&20&5&3\\
 10&800&21&6&3\\
 12&82944&28&8&3
\end{array}
\]
For example, the block sizes for degree twelve are two, three, or four;
the corresponding order bounds are $2^6\cdot72$, $6^4\cdot24$, and
$24^3\cdot6$. The unordered block occupancy profiles give at least
$28,35,35$ support orbits. The other rows follow in the same way; a
solvable transitive group of degree five has order at most twenty.

For $t=8,9,10,12$, let $M,s,k,L$ be the respective entries of the table.
The exact comparisons
\[
 2^{2(t-k)}(s^2+8)^t>2^{t(L+2)}s^2M^2
\]
hold in all four rows. As above, use $Q_\alpha\ge s$ up to
$p=s^2/4+1$ and monotonicity of \eqref{eq:v25-rank-depth} above it.
For degree six, the elementary code bounds leave only $d=1,2,3$, and
in every case
\[
 Q_\alpha\ge\frac{(p+1)^3}{2304}.
\]
The ten support profiles cover $p\le23$. At the next prime, $p=29$,
$30^6>112\cdot2304^2$, and the same comparison persists for larger
$p$. This proves the theorem.
\end{proof}

\begin{corollary}\label{cor:v25-mixed-reduction}
For imprimitive $P$, \eqref{eq:goal} holds whenever $c\ge2$, and also
whenever the coordinate functionals of $C$ are distinct. Consequently
any case not covered by the proved mixed semilinear results must have
\[
 A=\F_{p^2}^*,\qquad \dim C\ge2,
\]
and at least two equality classes, each containing at least two
coordinates.
\end{corollary}
\begin{proof}
If $C=0$ or has only one equality class, use
Theorem~\ref{thm:v24-all-small-code}. Otherwise transitivity makes
all coordinate functionals nonzero. Apply
Theorems~\ref{thm:v25-repeated-proper} and
\ref{thm:v25-separating-imprimitive}.
\end{proof}

\subsubsection{The odd norm-one scalar component}
The component on which Frobenius acts as inversion admits a classwise
decomposition. The Frobenius-fixed component need not have
one and is not decomposed in the next argument.

\begin{proposition}\label{prop:v25-odd-component}
Suppose that $C\ne0$ has $r$ equality classes of size $b$. Let $B$ be
the subgroup of $A$ formed by its odd primary components whose primes
divide $p+1$, and write $m=|B|$. Then
\begin{equation}\label{eq:v25-odd-component}
 Q_\alpha(K,V)\ge
 \frac{2^r(c+1)^{t-r}(cm)^{(r-1)/2}}{h|P|}
                 \sqrt{p^2-1}.
\end{equation}
All other scalar components may remain correlated across the classes.
\end{proposition}
\begin{proof}
Let $D_B=D\cap B^t$. It is subdirect in $B^t$. Frobenius acts as
inversion on $B$, and the coordinate characters of $C$ on $B^t$
are the distinct sign characters indexed by the equality classes.
Since $|C|$ is invertible modulo the exponent of $B$, the character
projections
\[
 \frac1{|C|}\sum_{u\in C}\chi(u)u
\]
are well-defined endomorphisms of $D_B$. They are precisely the
coordinate projections onto the corresponding equality classes.
Thus $D_B$ is the direct product of its subgroups $D_j$ supported on
these classes, and each $D_j\le B^b$ is subdirect. Different $D_j$
are orthogonal for $\beta$: some codeword has opposite signs on the
two classes, so invariance forces a pairing value to have order
dividing two, and that value also has odd order.

Fix $i$ in the first class and use \eqref{eq:adjacent-refined}.
The scalar indices and radicals factor over the coprime primary
components of $A$. In the summand belonging to $S$, discard the
factors from the complement of $B$, which are positive integers.
On each class $j\ne1$, the factor retained is
\[
 c^{|S_j|}[B^{S_j}:\pi_{S_j}(D_j)]
       |\rad(\beta|_{D_j\cap B^{S_j^c}})|.
\]
Pairing adjacent supports inside this class, by the same cyclic-index
identity used in Proposition~\ref{prop:adjacent-supports}, shows that
its sum over $S_j$ is at least
$2(c+1)^{b-1}\sqrt{cm}$. This is an identity and inequality for
abelian groups; no local acting group or local factor set is introduced.
On the first class it suffices to retain $c^{|S_1|}$, whose sum over
$S_1$ avoiding $i$ is $(c+1)^{b-1}$. Multiply these class sums in
\eqref{eq:adjacent-refined} to obtain \eqref{eq:v25-odd-component}.
\end{proof}

\begin{corollary}\label{cor:v25-small-classes}
Suppose that $c=1$, that $r\ge2$, and that the equality classes have
size $b\in\{2,3,4,5\}$. Set $m=(p+1)_{2'}$, the largest odd divisor
of $p+1$. The desired inequality holds under the following conditions:
\[
\begin{array}{c|rrrr}
 b&2&3&4&5\\\hline
 m\text{ at least}&9&19&75&15
\end{array}
\]
It also holds for all these class sizes whenever $p\equiv1\pmod4$,
without an additional numerical hypothesis.
\end{corollary}
\begin{proof}
Let $g_b$ be $2,6,24,20$ for $b=2,3,4,5$, respectively, and set
$u_b=2^{b-1}/g_b$. The kernel on the equality classes has order at most
$g_b^r$, and the action $T$ on the classes satisfies
$|T|\le\delta^{r-1}$. Proposition~\ref{prop:v25-odd-component} and
$h\le2^r$ give
\[
 Q_\alpha\ge u_b
       \left(\frac{u_b\sqrt m}{\delta}\right)^{r-1}
       \sqrt{p^2-1}.
\]
At each listed value of $m$, the exact comparison
$u_b^6m^3>24^2$ holds. Also $p+1\ge2m$, so
$u_b^2(p+1)>2\delta^2>4$. The bound therefore exceeds
$2\sqrt{p-1}$.

If $p\equiv1\pmod4$, then $m=(p+1)/2$. For $b=2$, the threshold
covers $p\ge17$. At $p=5,13$, the support profiles suffice when
$r\ge3$, and Lemma~\ref{lem:v25-four-pairs} covers $r=2$.
For $b=3$, the threshold covers $p\ge37$ and the profiles cover
$p\le23$. The only intervening prime congruent to one modulo four is
$29$. If $r\ge3$ there are at least twenty profiles; for $r=2$, use
$|T|\le2$ in \eqref{eq:v25-odd-component} to obtain
$Q_\alpha\ge(2/9)\sqrt{p^2-1}\sqrt m>2\sqrt{p-1}$ at $29$.

For $b=4$, the threshold covers $p\ge149$. If $r\ge3$, there are at
least $35$ profiles, which cover all smaller primes. If $r=2$, the
fifteen profiles cover $p\le57$, whereas
\[
 Q_\alpha\ge\frac1{18}\sqrt{p^2-1}\sqrt{(p+1)/2}
             >2\sqrt{p-1}\qquad(p\ge53).
\]
For $b=5$, the threshold covers $p\ge29$, and the at least twenty-one
profiles cover every smaller prime. This completes the proof.
\end{proof}

\subsubsection{Coupled three- and five-coordinate blocks}
The next statement includes the diagonal and non-diagonal translation
kernels. Local cycles are not assumed to be independently supported.

\begin{theorem}\label{thm:v25-coupled-small-packets}
Suppose that $P$ is a transitive subgroup of
\[
 \AGL(1,\ell)\wr S_r,
 \qquad \ell\in\{3,5\},\quad r\in\{2,3\},
\]
in its imprimitive action of degree $t=\ell r$. Then
\[
 Q_\alpha(K,V)\ge2\sqrt{p-1}
\]
for every odd prime $p$, every scalar subgroup, every
Frobenius code, and every factor set on $K$. The semilinear extension
need not split.
\end{theorem}
\begin{proof}
Let $U=P\cap C_\ell^r$ be the intersection with the translation base.
This is a normal elementary abelian $\ell$-subgroup of $P$. Every
coordinate projection of $U$ is nontrivial. Indeed, a block stabilizer
is transitive on its $\ell$ points, and its action on the other at
most two blocks has order prime to $\ell$. Its local Sylow
$\ell$-subgroup therefore lies in the translation base.

Write $\mu_j:U\to\F_\ell$ for the nonzero translation functional of
block $j$. If $\dim_{\F_\ell}U\ge2$, these functionals are pairwise
nonproportional. For $r=2$ this follows from independence; for $r=3$,
proportionality is a $P$-invariant equivalence relation on three
blocks. Transitivity would make one proportional pair imply that all
three are proportional, contradicting the dimension of $U$.

The binary permutation module on a block is the sum of a trivial
line and its even-weight module. The latter is an irreducible
$\F_2U$-module of dimension $\ell-1$, since two has order $\ell-1$
modulo $\ell$. The modules on different blocks are nonisomorphic:
their nontrivial characters are the scalar multiples of the
respective $\mu_j$. Semisimplicity of $\F_2U$ consequently implies
that, if $C$ is nonconstant on one block, it contains that entire
supported even-weight module. Transitivity then gives the direct
sum of all local even-weight codes. Theorem~\ref{thm:even-local-uniform}
settles this case.

Suppose instead that $\dim U=1$. After rescaling the affine
coordinates, $U$ is diagonal. A normalizing multiplier vector must
be constant, and $P/U$ embeds in $C_{\ell-1}\times S_r$. Hence
\[
 |P|\le\ell(\ell-1)r!.
\]
Separating codes are covered by
Theorem~\ref{thm:v25-separating-imprimitive}. For repeated functionals,
$h$ is at most $8,8,32,32$ in degrees $6,9,10,15$, respectively.
Proposition~\ref{prop:adjacent-supports}, with $c\ge1$, therefore gives
coefficients of $\sqrt{p^2-1}$ at least
\[
 \frac23,\quad\frac{16}{9},\quad\frac45,\quad\frac{128}{15},
\]
respectively. Together with $Q_\alpha\ge t+1$, these prove the desired
bound for every odd prime.

We may now assume $\dim U\ge2$ and that $C$ is constant on every
natural block, so $h\le2^r$. For $\ell=5$, the full wreath products and the unordered occupancy
profiles give
\[
\begin{array}{c|r|r}
 r&|P|\text{ at most}&s(P)\text{ at least}\\\hline
 2&800&21\\
 3&48000&56
\end{array}
\]
The two sufficient products
\[
 \frac{2^{10}\cdot21}{4\cdot800}>4,
 \qquad \frac{2^{15}\cdot56}{8\cdot48000}>4
\]
apply directly to the adjacent-support estimate.

Let $\ell=3$. If $r=3$ and $\dim U=2$, then $U$ is the kernel of a
linear relation with all three coefficients nonzero. A diagonal
multiplier preserving this plane is determined, up to a common
multiplier, by its permutation of the three coordinates. Thus
$|P|\le3^2\cdot2\cdot6=108$. The twenty occupancy profiles give
$2^9\cdot20/(8\cdot108)>4$, proving the result.
It remains that $U=C_3^r$. If each block stabilizer induces only $C_3$
on its block, then $|P|\le3^rr!$; the ten or twenty profiles again
satisfy the adjacent-support criterion. We can therefore assume that
the induced local group is $S_3$.

If $c\ge2$, Theorem~\ref{thm:v25-repeated-proper} applies. Assume
$c=1$. The field kernel $C$, although not necessarily diagonal on all
coordinates, is constant on the triples. It is therefore central in
the inverse image of each local $C_3$ in $K/D$. A lift of a generator,
together with this central kernel, generates that inverse image, which
is abelian. Its Sylow three subgroup is consequently unique. Its outside field components
are zero, and its field cocycle on its own regular triple is removed
by coordinatewise Frobenius conjugation. The normalizer of the pure
local $C_3$ has constant field component on that triple. These are
exactly the lift properties used in
Lemma~\ref{lem:v24-lifts}(i); they do not require $h\le2$ here.

For any prime $q\ge5$ dividing $p^2-1$, the remainder of that proof
now applies unchanged: on each triple the $q$-primary scalars are
either constant, or the supported order-$q$ augmentation subgroup
lies in the global radical. Lemma~\ref{lem:v24-product}, whose
support calculation is valid for arbitrary $h$, gives
\[
 Q_\alpha\ge
 \frac{2F_2(5)F_3(5)^{r-1}}{2^r6^rr!}\sqrt{p^2-1}.
\]
Here $F_2(5)=8$ and $F_3(5)=44$. The coefficients for $r=2,3$ are
$22/9$ and $242/81$, respectively, so the desired bound follows.
If no prime at least five divides $p^2-1$, the elementary argument
in Proposition~\ref{prop:v24-small-blocks} gives
$p\in\{3,5,7,17\}$, and the occupancy profiles suffice.
\end{proof}

The full-scalar repeated-functional case left by
Corollary~\ref{cor:v25-mixed-reduction} is treated in
Subsection~\ref{sec:v26-full-scalar}.
The Frobenius-fixed component is not assumed to split there either.

\subsubsection{Full scalar images and repeated functionals}\label{sec:v26-full-scalar}
We retain the notation of Subsection~\ref{sec:uniform-radical}.
In this subsection the common scalar image is $A=\F_{p^2}^*$.
The nonzero Frobenius code $C$ has $r\ge2$ distinct coordinate
functionals, each repeated $b\ge2$ times. Thus $t=br$ and
$h=|C|\le2^r$. Its compressed code is the code of length $r$
obtained by keeping one coordinate from each equality class.
This code has distinct nonzero coordinate functionals. Its isolation
depth is denoted by $\ell$.

\paragraph{Isolating an equality class.}
For integers $b\ge2$ and $\ell\ge1$, define the positive rational number
\[
 \vartheta_b(\ell)=
 \max\left\{2^{2b-2\ell-1},\,
 2^{2-\ell}(1+2^{-\ell-1})^{2b-2}\right\}.
\]

\begin{proposition}\label{prop:v26-class-projection}
For the full scalar image and the equality classes described above,
\begin{equation}\label{eq:v26-projection}
 Q_\alpha(K,V)\ge
 \frac{2^b\bigl((p+1)\vartheta_b(\ell)\bigr)^{(r-1)/2}}
      {h|P|}\sqrt{p^2-1}.
\end{equation}
In particular,
\begin{equation}\label{eq:v26-simple-projection}
 Q_\alpha(K,V)\ge
 \frac{2^{br}(p+1)^{(r-1)/2}}
 {h|P|\,2^{(\ell+1/2)(r-1)}}\sqrt{p^2-1}.
\end{equation}
The two-primary scalar subgroup need not be a product across the
classes.
\end{proposition}
\begin{proof}
First suppose that $p\equiv3\pmod4$. Let $B$ be the Hall subgroup
of $A$ of order $n=2(p+1)$, and let $D_B=D\cap B^t$.
It is subdirect in $B^t$. Write $\Delta_j$ for equality class $j$
and set $E_j=\pi_{\Delta_j}(D_B)\le B^b$.

Choose $\ell$ compressed codewords isolating $j$, repeating a word
when necessary. Their actions $u_1,\ldots,u_\ell$ on $D_B$ are
commuting involutory isometries of $\beta|_{D_B}$. The endomorphism
\[
 T_j=(1-u_1)\cdots(1-u_\ell)
\]
is multiplication by $(1-p)^\ell$ on $\Delta_j$ and zero elsewhere.
It is self-adjoint for $\beta$:
\[
 \beta(T_jx,y)=\beta(x,T_jy)\qquad(x,y\in D_B).
\]
For $v,w\in E_j$, choose lifts $x,y\in D_B$ and define
\[
 \gamma_j(v,w)=\beta(T_jx,y)^2.
\]
Changing $x$ does not change $T_jx$. Changing $y$ by an element
with zero $j$th projection does not change the value, by
self-adjointness. Thus $\gamma_j$ is well-defined and bilinear.
Self-adjointness and alternation give
$\beta(T_jx,x)^2=1$, so $\gamma_j$ is alternating.

Let $S$ be a support and let $S_j=S\cap\Delta_j$. If
\[
 v\in\rad\bigl(\gamma_j|_{E_j\cap B^{S_j^c}}\bigr),
\]
then $2T_jx$ is supported on $\Delta_j\setminus S$ and belongs to
$D$. It is orthogonal to $D_B\cap B^{S^c}$, since its pairing
with $y$ is $\gamma_j(v,\pi_{\Delta_j}y)$. It is also orthogonal
to the other Hall components, whose orders are coprime to $|B|$.
Consequently $2T_jx$ belongs to the radical on the full scalar
stabilizer $L_S=D\cap A^{S^c}$.

Set $d=2^{\ell+1}$. The integer
$2(1-p)^\ell/d$ is a unit modulo $|B|$: here $v_2(p-1)=1$, and
no odd prime dividing $p+1$ divides $p-1$. Thus the radical
subgroup obtained on class $j$ has the same order as
\[
 d\,\rad\bigl(\gamma_j|_{E_j\cap B^{S_j^c}}\bigr).
\]
Subgroups obtained on different classes have disjoint supports.
Moreover, regardless of correlations between the classes,
\[
 [A^S:\pi_S(D)]\ge
 \prod_j[B^{S_j}:\pi_{S_j}(E_j)].
\]

Fix $i\in\Delta_1$ in \eqref{eq:adjacent-refined}. On every class
$j\ne1$, the subgroups just constructed lie in both $R_S$ and
$L_{S\cup\{i\}}$. Lemma~\ref{lem:v26-powered-sum} shows that
the sum of the retained local factors is at least
$\sqrt{(p+1)\vartheta_b(\ell)}$. On $\Delta_1\setminus\{i\}$,
retain only one for each of the $2^{b-1}$ subsets. These independent
sums give \eqref{eq:v26-projection}. Notice that this argument
constructs supported powers of projected radicals; it never asserts
that $D_B$ itself splits.

If $p\equiv1\pmod4$, Proposition~\ref{prop:v25-odd-component}
with $m=(p+1)/2$ gives a stronger bound, since
$\vartheta_b(\ell)\le2^{2b-1}$. The first entry in the maximum
defining $\vartheta_b$ gives \eqref{eq:v26-simple-projection}.
\end{proof}

\paragraph{Small equality classes.}
\begin{lemma}\label{lem:v26-square-profiles}
Suppose that $P$ preserves two blocks of size $b$. For $b=2,4,8$,
respectively,
\[
 Q_\alpha(K,V)\ge9,\quad21,\quad73.
\]
These conclusions do not require a scalar or field-code hypothesis.
\end{lemma}
\begin{proof}
Write $n=p^2-1$. For $0\le i\le j\le b$, the unordered profile
$(i,j)$ of occupied coordinates defines a $K$-invariant set of size
\[
 (2-\delta_{ij})\binom bi\binom bj n^{i+j}.
\]
If such a set contributes one to $Q_\alpha$, it is one orbit with
a twisted stabilizer algebra having one simple module. The stabilizer
order is a square. Hence its size has the square class of $|K|$.
The integer $n$ is not a square. Counting the possible coincidences
of the displayed square classes gives
\[
\begin{array}{c|r|r|r}
 b&\text{profiles}&\text{maximum multiplicity}&
        \text{lower bound for }Q_\alpha\\\hline
 2&6&3&9\\
 4&15&9&21\\
 8&45&17&73
\end{array}
\]
After removing the common square factor $n^{i+j}$, separate the cases in
which $i+j$ is even or odd. For $b=8$, the even square classes, with multiplicities,
are $(1,9),(14,8),(35,2),(2,4),(5,2)$; the odd ones are
$(1,8),(7,8),(70,2),(10,2)$. Multiplication of the latter classes
by any nonsquare class gives maximum combined multiplicity seventeen.
For $b=4$ the two lists are $(1,5),(3,2),(2,2)$ and
$(2,4),(3,2)$; for $b=2$ they are $(1,3),(2,1)$ and $(1,2)$.
Every other profile contributes at least two, proving the table.
\end{proof}

\begin{theorem}\label{thm:v26-small-classes}
If the equality-class size satisfies $2\le b\le11$, then
\[
 Q_\alpha(K,V)>2\sqrt{p-1}
\]
for every odd prime $p$ and every factor set on $K$.
There is no restriction on the number of classes or on the coupled
permutation kernel.
\end{theorem}
\begin{proof}
Let $T$ be the action on the $r$ equality classes. The following
numbers bound the order of the transitive group induced on one class:
\[
\begin{array}{c|rrrrrrrrrr}
 b&2&3&4&5&6&7&8&9&10&11\\\hline
 g_b&2&6&24&20&72&42&1152&1296&800&110.
\end{array}
\]
The prime degrees use the affine bound $b(b-1)$. The composite
degrees follow from the minimal block systems and the corresponding
wreath products; in degrees eight and nine, the primitive bounds
are smaller. Thus $|P|\le g_b^r|T|$, where
$|T|\le\delta^{r-1}$ and $\delta=24^{1/3}$.
Unordered occupancy profiles give
$Q_\alpha\ge s=\binom{b+r}{r}$. Replace $s$ by $9,21,73$ for
$(b,r)=(2,2),(4,2),(8,2)$, respectively, using
Lemma~\ref{lem:v26-square-profiles}.

The compressed code has dimension $k$ and minimum weight $d_0$.
Apply Lemma~\ref{lem:v25-code-depth} with length $r$. Let
$K(r,d_0)$ and $L(r,d_0)$ be the bounds defined in
Subsection~\ref{subsec:binary-parameters}, so
$k\le K(r,d_0)$ and $\ell\le L(r,d_0)$.
For $2\le r\le32$ the following finite rational inequalities hold
for every permitted pair $(r,d_0)$ and every $b$ in the table:
\begin{equation}\label{eq:v26-finite}
 \left(
 2^{2b-2-2K}\vartheta_b(L)^{r-1}
        \left(\frac{s^2+8}{4}\right)^r
 \right)^3>g_b^{6r}M_r,
\end{equation}
where $M_2=2^6$, $M_3=6^6$, and
$M_r=24^{2(r-1)}$ for $r\ge4$.
There are exactly $2600$ comparisons. After clearing positive
powers of two, they are integer comparisons. For $b=2,3,4,8$, the
ratios of the two sides are greater than $40,7/5,5/4,9$,
respectively; for every other row the ratio is greater than ten.
For each $b=2,\ldots,11$, $r=2,\ldots,32$, and
$d_0=1,\ldots,r$, let $K,L$ be as in
Lemma~\ref{lem:v25-code-depth}. The cases with $2^K<r+1$ do not
occur; in every remaining case, direct comparison of the two sides of
\eqref{eq:v26-finite} gives the required inequality. All $2600$
comparisons are exact integer or rational inequalities.

The bound $Q_\alpha\ge s$ is strict for $p<s^2/4+1$.
At and above this value, the ratio of \eqref{eq:v26-projection} to
$2\sqrt{p-1}$ increases with $p$. Its squared comparison at the
endpoint, cubed to eliminate $\delta$, is exactly
\eqref{eq:v26-finite}. This proves the result for $r\le32$.

For $r\ge33$, use $k\le r$ and
$\ell\le\lceil\log_2r\rceil$, so $2^\ell<2r$.
Let $a_b=2^{b-1}/g_b$. The ten elementary comparisons at $r=33$
show that
\[
 a_b\binom{b+r}{r}\ge\binom{r+2}{2}\ge18r.
\]
The first comparison persists with increasing $r$, since
$\binom{b+r}{r}/\binom{r+2}{2}$ is nondecreasing; the second
is immediate for $r\ge33$.
At $p=s^2/4+1$, the ratio in
\eqref{eq:v26-simple-projection} is strictly greater than
\[
 \delta\,2^{\ell-1/2}
 \left(\frac{a_bs}{2^{\ell+3/2}\delta}\right)^r>1,
\]
because $2^{\ell+3/2}\delta<18r$. Monotonicity in $p$ and the
support bound complete the proof.
\end{proof}

\paragraph{An orbit-count criterion for an equality class.}
For a permutation group $H$, let $s(H)$ be its number of orbits on
subsets of its domain. Let $T$ be the group induced by $P$ on the
$r$ equality classes, and set $\delta=24^{1/3}$.

\begin{lemma}\label{lem:v26-class-orbits}
Let $H$ be the group induced by the stabilizer of an equality class.
If $s(H)\ge7$ and
\[
 \frac{2^b s(H)}{|H|}\ge9,
\]
then $Q_\alpha(K,V)>2\sqrt{p-1}$.
\end{lemma}
\begin{proof}
Write $s=s(H)$, $g=|H|$, and $f=2^bs/g$.
The ordinary permutation embedding $P\le H\wr T$ gives
\[
 |P|\le g^r|T|,\qquad s(P)\ge s^r/|T|.
\]
This compares ordinary subset orbits only, not twisted class numbers.
Use $h\le2^r$ and $\ell\le\lceil\log_2r\rceil$ in
\eqref{eq:v26-simple-projection}.
For $r=2$, use $|T|=2$ and $s(P)\ge s^2/2$.
At the endpoint of this support bound, the ratio of the quantitative
bound to $2\sqrt{p-1}$ is greater than
\[
 \frac{f^2s^2}{512\sqrt2}\ge
 \frac{81\cdot49}{512\sqrt2}>1.
\]

For $r\ge3$, use $|T|\le\delta^{r-1}$.
At the endpoint of $Q_\alpha\ge s^r/\delta^{r-1}$, the same ratio
is greater than
\[
 \frac12\left(\frac f4\right)^r
 \left(\frac{(s/\delta)^r}{2^{\ell+1/2}\delta}\right)^{r-1}
 >\frac12\left(\frac94\right)^r
       \left(\frac{(7/3)^r}{9r}\right)^{r-1}.
\]
For $r=3$ the last quantity is $117649/93312>1$; for $r=4$
it is also greater than one by direct integer multiplication.
For $r\ge5$, $(7/3)^r/(9r)>1$ and increases with $r$.
The support bound below the endpoint and monotonicity above it
prove the result.
\end{proof}

\paragraph{Three- and four-point internal blocks.}
The next lifting argument allows a field code that is constant on
large blocks, rather than constant on the entire coordinate set.

\begin{lemma}\label{lem:v26-refined-lifts}
Suppose that $P$ preserves the equality classes and a refinement
into blocks of size $d\in\{3,4\}$, with each equality class a union
of at least three refined blocks. Let $u$ be the number of refined
blocks, and let $N$ be the kernel on these blocks.
\begin{enumerate}[label=\textup{(\roman*)},leftmargin=2.2em]
\item If $C_3^u\le N$ and every refined-block stabilizer induces
$S_3$, then the scalar alternatives of Lemma~\ref{lem:v24-product}
hold on the refined blocks for every prime $q\ge5$ dividing $p^2-1$.
\item If $V_4^u\le N$ and every coordinate projection $N_i$
contains $A_4$, the same alternatives hold on the four-point blocks.
\end{enumerate}
\end{lemma}
\begin{proof}
Work first in $\overline K=K/D\le\F_2^t\rtimes P$.
The field kernel is constant on each equality class, and is therefore
central in the inverse image of $N$.

For (i), the inverse image of an individual supported $C_3$ is
abelian: it is generated by the central elementary abelian kernel
and one lift. Its Sylow three subgroup is unique, so it is preserved
by its normalizer. An element of order three has zero field component
outside its triple. On the triple its regular permutation action
allows the field cocycle to be removed by coordinatewise Frobenius
conjugation. All these conjugations have disjoint supports.
The normalizer of the resulting pure three-cycle has constant field
component on the triple.

We give the additional argument needed in (ii). Let $E_i$ be an
individual supported $V_4$ and let $\widetilde E_i$ be its inverse
image. The square of any element of $\widetilde E_i$ is a field-code
word supported on its four-point block. It is zero, since a codeword
is constant on the larger equality class. Hence
$\widetilde E_i$ is elementary abelian. For $i\ne j$ the commutator
$[\widetilde E_i,\widetilde E_j]$ lies in $C$ and is supported on
the union of their two blocks. This union contains no whole equality
class, so the commutator is trivial. Commutation with the regular
$E_j$ implies that the field component of an element of
$\widetilde E_i$ is constant on every refined block other than $i$.

Choose, in every equality class, one refined block different from
$i$. Evaluation of these outside field components gives a linear
map from $\widetilde E_i$ to $\F_2^r$. Its restriction to $C$ is
injective and has image the compressed code. Each evaluation is
invariant under the inverse image of $N$, which fixes all refined
blocks. A linear retraction of the image onto the image of $C$
therefore gives an invariant retraction $\widetilde E_i\to C$.
Its kernel $E_i^0$ is an invariant complement and maps isomorphically
to $E_i$.

Every outside field evaluation on $E_i^0$ is now an invariant
homomorphism $E_i\to C_2$. Conjugation from $N_i$ contains an
order-three automorphism cycling the nonidentity elements of $E_i$.
Such a homomorphism must be zero. Thus $E_i^0$ is supported on its
own block. Its regular permutation action has a trivial point
stabilizer, so its binary cocycle is a coboundary: transport the
field label from a fixed coordinate to each of the other coordinates.
Coordinatewise Frobenius conjugation makes $E_i^0$ pure. The
normalizer from the inverse image of $N$ consequently has constant
field component on this block.

It remains to explain the scalar consequence, in either case.
On an odd Sylow $q$-subgroup of $\F_{p^2}^*$, Frobenius is the
identity or inversion. The common field component on a refined
block therefore contributes only a common sign.
For a triple, the supported augmentation subgroup
$U_i=[D_q,C_3]$ is either zero or $q^a$ times the full augmentation
module over the cyclic $q$-power ring. This follows by subtracting
transposed vectors to obtain all coordinate differences; three is
invertible. A transposition has determinant minus one on that
rank-two module, so the invariant alternating form is trivial.
The subgroup is orthogonal to the fixed complement under $C_3$.
Hence $U_i$ lies in the global radical. It either vanishes, forcing
constant scalar coordinates on the triple, or contains the
order-$q$ augmentation subgroup.

For a four-point block, the pure $V_4$ has four cyclic eigenspaces.
The three nontrivial eigenspaces are supported on that block.
Different eigenspaces are orthogonal, since an element acts on them
with opposite signs; each individual cyclic eigenspace has trivial
alternating form. The normalizing three-cycle permutes the three
nontrivial eigenspaces. Thus their intersections with $D_q$ are
all zero, giving constant coordinates, or each contains its
order-$q$ subgroup. In the latter case their sum is the full
order-$q$ augmentation subgroup in the global radical. This proves
both assertions, including orthogonality to all other primary
components.
\end{proof}

\begin{proposition}\label{prop:v26-refined-small-blocks}
Suppose that the equality classes admit a $P$-invariant refinement
into blocks of size three or four, at least three in each equality
class, and that the stabilizer of a refined block acts primitively
on it. Then $Q_\alpha(K,V)>2\sqrt{p-1}$.
\end{proposition}
\begin{proof}
Write $d$ for the refined-block size, $u$ for their number,
$N$ for their permutation kernel, and $T$ for the action on them.
Since there are at most $u/3$ equality classes,
$h\le2^{u/3}$, and $|T|\le\delta^{u-1}$.
The adjacent-support estimate gives
\[
 Q_\alpha\ge B\sqrt{p^2-1},\qquad
 B=\frac{2^{du}}{h|N||T|}.
\]
Occupancy profiles give $s(P)\ge(d+1)^u/|T|$.
As before, $Bs(P)>4$ suffices.

For $d=3$, Lemma~\ref{lem:v24-coupled}(i) gives either
$C_3^u\le N$ or $|N|\le3^u$. The small-kernel alternative gives
\[
 Bs(P)\ge\delta^2
       \left(\frac{32}{3\,2^{1/3}\delta^2}\right)^u>4,
\]
since $32^3>2\cdot3^3\cdot24^2$.
If the induced local group is only $C_3$, its kernel also has order
at most $3^u$. Otherwise the local group is $S_3$ and
Lemma~\ref{lem:v26-refined-lifts}(i) applies.

For $d=4$, the primitive induced local group is $A_4$ or $S_4$.
Its normal subgroup $N_i$ is contained in $V_4$ or contains $A_4$.
Transitivity makes this alternative uniform. In the first case
$|N|\le4^u$. In the second,
Lemma~\ref{lem:v24-coupled}(ii) gives $|N|\le6^u$ or
$V_4^u\le N$. Both small-kernel cases follow from
\[
 Bs(P)\ge\delta^2
       \left(\frac{80}{6\,2^{1/3}\delta^2}\right)^u>4.
\]
The other alternative satisfies
Lemma~\ref{lem:v26-refined-lifts}(ii).

In either large-kernel case, choose a prime $q\ge5$ dividing
$p^2-1$. Lemma~\ref{lem:v24-product}, applied to the refined blocks,
gives
\[
 Q_\alpha\ge
 \frac{2F_{d-1}(5)}{2^{1/3}g_d}
 \left(\frac{F_d(5)}{2^{1/3}g_d\delta}\right)^{u-1}
 \sqrt{p^2-1},\qquad g_3=6,\quad g_4=24.
\]
Here $F_2(5)=8$, $F_3(5)=44$, and $F_4(5)=260$.
Both factors preceding $\sqrt{p^2-1}$ are greater than one
for both values of $d$. Since
$\sqrt{p^2-1}\ge2\sqrt{p-1}$, this proves the assertion.
The only odd primes with no prime divisor at least five in $p^2-1$
are $3,5,7,17$, as shown in
Proposition~\ref{prop:v24-small-blocks}. For these,
$Q_\alpha\ge t+1\ge19>8$ suffices.
\end{proof}

\paragraph{The complete imprimitive permutation case.}
\begin{theorem}\label{thm:v26-imprimitive-complete}
Let $p$ be an odd prime and let
$K\le\GammaL_1(p^2)\wr S_t$ be solvable. Suppose that its
coordinate permutation image is transitive and imprimitive.
Then, for every factor set $\alpha$ on $K$,
\[
 Q_\alpha(K,\F_{p^2}^{\,t})\ge2\sqrt{p-1}.
\]
The scalar subgroup may have arbitrary correlations, the Frobenius
code is arbitrary, and no splitting of the semilinear quotient is
assumed.
\end{theorem}
\begin{proof}
Corollary~\ref{cor:v25-mixed-reduction} leaves only the full scalar
image, a code of dimension at least two, and $r\ge2$ equality
classes of size $b\ge2$. Let $H$ be the transitive group induced
on one equality class. If $b\le11$, apply
Theorem~\ref{thm:v26-small-classes}. We may therefore assume
$b\ge12$, so $s(H)\ge b+1\ge13$.

If $H$ is primitive,
Lemma~\ref{lem:v24-permutation}(i) gives
$2^b s(H)/|H|>9$, and Lemma~\ref{lem:v26-class-orbits} applies.
If $H$ is imprimitive, choose a minimal nontrivial block of size
$d$, with $m=b/d$ blocks. Its induced group $J$ is primitive.
Let $R$ be the group on these blocks. The ordinary embedding
$H\le J\wr R$ gives $|H|\le|J|^m|R|$.

If $d=2$, then $J=C_2$ and
$s(H)\ge f_3(R)$. Lemma~\ref{lem:v24-permutation}(ii) yields
\[
 \frac{2^b s(H)}{|H|}\ge
       \frac{2^m f_3(R)}{|R|}\ge10.
\]
If $d\ge5$, Lemma~\ref{lem:v24-permutation}(i) gives
$2^d(d+1)>9|J|$, while
$s(H)\ge(d+1)^m/|R|$. Hence
\[
 \frac{2^b s(H)}{|H|}>
 \frac{9^m}{|R|^2}\ge
 9\left(\frac9{\delta^2}\right)^{m-1}\ge9.
\]
Lemma~\ref{lem:v26-class-orbits} settles both cases.

It remains that $d=3$ or $4$. Since $b\ge12$, we have $m\ge3$.
The chosen block system inside an equality class transports to a
$P$-invariant refinement of all equality classes. Indeed, if a
refined block $B$ satisfies $B^g\cap B\ne\varnothing$, then its
containing equality class $\Delta$ satisfies
$\Delta^g\cap\Delta\ne\varnothing$. Thus $g$ stabilizes $\Delta$,
and the block property inside $H$ gives $B^g=B$.
The refined block
stabilizer induces $J$, which is primitive. Thus
Proposition~\ref{prop:v26-refined-small-blocks} applies.
These alternatives exhaust the minimal block sizes and complete
the proof.
\end{proof}

Theorem~\ref{thm:v26-imprimitive-complete} covers imprimitive
coordinate images. Together with
Theorem~\ref{thm:v30-primitive-quadratic}, it proves the quadratic
semilinear bound in Corollary~\ref{cor:v30-quadratic-complete}.
Its application to the primitive local reduction is given in
Corollary~\ref{cor:v30-local-dimension-two}.

\subsubsection{Scalar correlations}\label{sec:remaining}
The following example explains why the scalar subgroup must be kept
throughout the argument. For a support $S$, let $\nu(S)$ be the number
of equality classes meeting $S$. The field code alone supplies no
lower bound for the scalar projection index $a_S$ in terms of
$|S|-\nu(S)$. The valid support estimate following the example uses
only the scalar subgroup.

\begin{lemma}\label{lem:mixed-counterexample}
There exists a faithful irreducible solvable $7'$-group on four
semilinear blocks of dimension two.  Its Frobenius code has two
coordinate-functional classes of size two, while its scalar kernel
$D$ satisfies
\[
 D_2=C_{16}^4,\qquad D_o=\Delta(C_3)\le C_3^4.
\]
In particular the equal-functional classes do not imply
$v_2(a_S)\ge |S|-\nu(S)$, nor does $D_o$ necessarily split as a
product of its subgroups supported on individual classes.
\end{lemma}
\begin{proof}
Let $W=\mathbb F_{49}=\mathbb F_7[u]$, with $u^2=-1$, and let
$\xi=1+2u$.  Direct multiplication gives
$\xi^{16}=4$, $\xi^{24}=-1$, so $\xi$ has order $48$.
Let $A_2=\langle\xi^3\rangle\cong C_{16}$ and
$A_o=\langle\xi^{16}\rangle\cong C_3$.  The Frobenius involution
$F:w\mapsto w^7$ fixes $A_o$ and normalizes $A_2$.

On $V=W^4$, take the scalar subgroup
\[
 D=A_2^4\times\Delta(A_o).
\]
Let $C$ be generated by the semilinear operations applying $F$
simultaneously in coordinates $1,2$, or simultaneously in
coordinates $3,4$.  Thus its binary Frobenius code is
$\langle(1,1,0,0),(0,0,1,1)\rangle$.  Let
$P=C_2\wr C_2\le S_4$ preserve
$\{\{1,2\},\{3,4\}\}$; it has order $8$ and is transitive.
The group $K=D\rtimes(C\rtimes P)$ acts faithfully on $V$ and
has order $16^4\cdot3\cdot4\cdot8$, prime to $7$.
The normal subgroup $A_2^4$ has four pairwise nonisomorphic
irreducible $\mathbb F_7$-summands $W_i$: multiplication by
$\xi^3$ has order $16$ and is irreducible on $W_i$.
Every $A_2^4$-submodule is consequently a sum of coordinate
summands.  Since $P$ is transitive, $V$ is irreducible for $K$.
The local two-dimensional action is primitive: an element of order
$16$ cannot permute two one-dimensional $\mathbb F_7$-spaces,
since its square would act diagonally and hence have order dividing
$6$.

The equal-functional classes are
$\Delta_1=\{1,2\}$ and $\Delta_2=\{3,4\}$.
The scalar group projects onto
$A_2A_o=\mathbb F_{49}^{\,*}$ on every coordinate, so it is
subdirect. Write $a_{S,2}$ and $a_{S,o}$ for the two-part and
odd part of $a_S$, respectively. For every nonempty
$S\subseteq\{1,2,3,4\}$,
\[
 a_{S,2}=1,\qquad a_{S,o}=3^{|S|-1},\qquad
 a_S=3^{|S|-1}.
\]
Thus for $S=\{1,2\}$ one has
$\nu(S)=1$ and $v_2(a_S)=0<|S|-\nu(S)=1$.
Also
\[
 q_o=[C_3^4:\Delta(C_3)]=27,
\]
whereas the indices of the projections of $D_o$ onto either class
are both $3$.  In particular $q_o\ne3\cdot3$.
For the four one-hole supports, substituting an expression based
only on the class sizes would give
\[
 \sum_{|S|=3}a_S^2=4\cdot9^2=324
 \ \ge\ 4\cdot 4^{4-2-1}\cdot27=432,
\]
which is false. Thus neither a classwise scalar decomposition nor
the stated scalar-index estimates follow from the field code alone.
\end{proof}

\begin{lemma}\label{lem:mixed-scalar-master}
Let $A\le \mathbb F_{p^2}^{\,*}$ be the local scalar subgroup, set
\[
 a=|A|,\qquad c=\frac{p^2-1}{a},
\]
and let $D\le A^t$ be the scalar subdirect subgroup.  Write
\[
 H=D^\perp\le A^t,\qquad q=|H|=[A^t:D],
\]
and let $C\le\mathbb F_2^t$ be the binary Frobenius code.  For
$S\subseteq\Omega$ set
\[
 a_S=|H\cap A^S|.
\]
Define the weighted odd-complement energy
\[
 E_c(H)=\sum_{\substack{S\subseteq\Omega\\t-|S|\text{ odd}}}
 c^{|S|}a_S^2.
\]
Then, for every factor set $\alpha$,
\begin{equation}\label{eq:mixed-scalar-master}
 Q_\alpha(K,V)\ge \frac{1}{|C|\,|P|}
 \left(c^tq+\frac{a}{q}E_c(H)\right).
\end{equation}
Moreover, if $z(x,y)$ denotes the number of coordinates on which
$x,y\in H$ are both zero, then
\begin{equation}\label{eq:mixed-weighted-energy}
 E_c(H)=\sum_{\substack{x,y\in H\\z(x,y)>0}}
 c^{t-z(x,y)}
 \frac{(1+c)^{z(x,y)}-(c-1)^{z(x,y)}}{2}.
\end{equation}
In particular
\begin{equation}\label{eq:mixed-zero-pair}
 E_c(H)\ge \frac{(1+c)^t-(c-1)^t}{2}.
\end{equation}
\end{lemma}

\begin{proof}
Fix a support $S$.  The nonzero vectors in one coordinate form a
$\mathbb F_{p^2}^{\,*}$-torsor.  Passing first to the $A$-orbits gives
$c$ colors per nonzero coordinate, and then quotienting by the
projection $D_S$ gives exactly
\[
 O_S=c^{|S|}[A^S:D_S]=c^{|S|}a_S
\]
scalar $D$-orbits of exact support $S$.

Suppose that $t-|S|$ is odd.  The complementary scalar stabilizer is
$L_S=D\cap A^{S^c}$ and
\[
 [A^{S^c}:L_S]=\frac{q}{a_S}.
\]
Applying Lemma~\ref{lem:oddcyclic} with the cyclic group $A$ gives
\[
 r_S\ge \frac{a}{\gcd(a,q/a_S)}\ge \frac{aa_S}{q}.
\]
The decorated-orbit argument of Lemma~\ref{lem:general-support-sum}
now applies with the inverse image of $P_S$ in $K/D$, of order $|C||P_S|$.  Hence the
support $S$ contributes at least
\[
 \frac{O_Sr_S}{|C|\,|P_S|}
 \ge \frac{c^{|S|}aa_S^2}{q|C|\,|P_S|}.
\]
Summing over one representative from each $P$-orbit of supports with
odd complement yields
\[
 \frac{a}{q|C|\,|P|}E_c(H).
\]
For full support the complementary scalar stabilizer is trivial and
there are exactly $c^tq$ scalar $D$-orbits.  Dividing by at most
$|C||P|$ possible fusions gives the first term in
\eqref{eq:mixed-scalar-master}.

For \eqref{eq:mixed-weighted-energy}, expand $a_S^2$ as the number of
ordered pairs $(x,y)\in H^2$ supported in $S$.  If their common zero
set has size $z>0$, then $S$ must contain the other $t-z$ coordinates.
Writing $R$ for the subset of common-zero coordinates added to $S$,
the condition $t-|S|$ odd is $z-|R|$ odd.  The resulting weighted sum
is
\[
 c^{t-z}\sum_{\substack{0\le r\le z\\z-r\text{ odd}}}
 \binom{z}{r}c^r
 =c^{t-z}\frac{(1+c)^z-(c-1)^z}{2}.
\]
Summing over $(x,y)$ proves \eqref{eq:mixed-weighted-energy}.  The
zero pair $(0,0)$ gives \eqref{eq:mixed-zero-pair}.
\end{proof}

\begin{remark}
Lemma~\ref{lem:mixed-scalar-master} is formulated directly in
terms of the scalar subgroup $D$.  It uses neither
$v_2(a_S)\ge |S|-\nu(S)$ nor a classwise direct-product decomposition
of the odd scalar subgroup, so Lemma~\ref{lem:mixed-counterexample}
does not affect it.
\end{remark}

The estimates in Theorem~\ref{thm:v26-imprimitive-complete} apply
to the correlated scalar subgroups in the preceding example. They
require neither a prescribed scalar-index formula nor a classwise
product decomposition.

\section{Primitive linear actions}\label{sec:primitive-linear}
For faithful primitive linear actions, the semilinear case comes first,
followed by the nonsemilinear cases in dimension two and in higher
dimensions. Throughout, the stabilizer factor sets are restrictions
of one factor set on the acting group.

\subsection{Semilinear actions}\label{sec:primitive-semilinear}
Let $V=\F_p^d$ and suppose that
\[
 K\le \GammaL_1(p^d).
\]
Set $U=K\cap\F_{p^d}^{\,*}$ and $q=[K:U]$.  Then $U$ is cyclic and $q\mid d$.

\begin{proposition}\label{prop:primitive-semilinear}
For every factor set $\alpha$ on $K$,
\[
 Q_\alpha(K,V)\ge2\sqrt{p-1}.
\]
\end{proposition}

\begin{proof}
Since $U$ is cyclic, we may replace $\alpha$ by a cohomologous
factor set satisfying $\alpha|_{U\times U}=1$: a cochain on $U$
giving this normalization extends to $K$. The corresponding twisted
algebras are isomorphic on every subgroup, so $Q_\alpha(K,V)$ is
unchanged. Choose $\chi\in\Irr_\alpha(K)$
and a constituent $\lambda\in\Irr(U)$ of the now ordinary
restriction $\chi_U$. Let $I$ be the stabilizer of $\lambda$
under homogeneous conjugation in $\C^\alpha[K]$. This is the
inertia action in projective Clifford theory; it need not coincide
with ordinary conjugation on $\Irr(U)$. Projective Clifford
theory gives
\[
 \chi(1)=[K:I]\psi(1)
\]
for an irreducible projective character $\psi$ of $I/U$.  Hence
\[
 \psi(1)^2\le |I/U|
\]
and therefore
\[
 \chi(1)^2\le [K:I]^2|I/U|=[K:I]q\le q^2.
\]
Since the twisted group algebra has dimension $|K|=|U|q$,
\[
 \sum_{\chi\in\Irr_\alpha(K)}\chi(1)^2=|U|q,
\]
so
\[
 k_\alpha(K)\ge \frac{|U|}{q}.
\]
Every nonzero $K$-orbit on $V$ has length at most $|K|=|U|q$, and each stabilizer twisted algebra has at least one simple module.  Thus
\[
 Q_\alpha(K,V)
 \ge \frac{|U|}{q}+\frac{p^d-1}{|U|q}
 \ge \frac{2\sqrt{p^d-1}}{q}
 \ge \frac{2\sqrt{p^d-1}}{d}.
\]
Finally,
\[
 p^d-1=(p-1)(1+p+\cdots+p^{d-1})\ge d^2(p-1).
\]
For $d=1,2$ this is immediate; for $d\ge3$ it follows from $p^{d-1}\ge3^{d-1}\ge d^2$.  Hence $Q_\alpha(K,V)\ge2\sqrt{p-1}$.
\end{proof}

\subsection{Nonsemilinear actions and invariant subsets}\label{sec:primitive-nonsemilinear}
Throughout this subsection, the acting group carries one fixed complex factor
set. The finite matrix calculations follow from the displayed generators.

\begin{lemma}\label{lem:nonsquare-twisted}
Let $H$ be finite and let $\gamma$ be a complex factor set on $H$.
If $k_\gamma(H)\le a$, then $|H|$ is a sum of at most $a$ squares
of positive integers. In particular, $k_\gamma(H)=1$ implies that
$|H|$ is a square.
\end{lemma}
\begin{proof}
The semisimple algebra $\C^\gamma[H]$ has dimension $|H|$. If its
simple components have matrix sizes $a_1,\ldots,a_s$, then
$|H|=a_1^2+\cdots+a_s^2$ and $s=k_\gamma(H)$.
\end{proof}

\begin{lemma}\label{lem:v34-invariant-partition}
Suppose a finite group $K$ acts on a finite set partitioned into
$B$ nonempty $K$-invariant subsets of sizes $n_1,\ldots,n_B$.
Let $m$ be the largest multiplicity of a square class among these
sizes, in $\mathbb Q_{>0}^*/(\mathbb Q_{>0}^*)^2$.
For every factor set on $K$, the corresponding stabilizer sum is
at least $2B-m$.
\end{lemma}
\begin{proof}
A subset contributing one must be one orbit, with a stabilizer
whose twisted algebra has one simple component. Its stabilizer
order is a square, so its size has the square class of $|K|$.
At most $m$ subsets can contribute one. Each other subset contributes
at least two, giving the assertion.
\end{proof}

\subsection{Primitive actions in dimension two}\label{subsec:primitive-two}
The following argument replaces the degree-two matrix enumeration.

\begin{lemma}\label{lem:v31-a4-projective}
Let $H\le\GL(2,p)$ contain a normal $E\cong Q_8$, and let
$S=H\cap Z(\GL(2,p))$, with $s=|S|$. Suppose $H/S\cong A_4$.
For every complex factor set $\alpha$ on $H$, if $g=\gcd(3,s/2)$, then
\[
 k_\alpha(H)\ge\frac{s}{2}+\frac{3s}{g^2}
 =\begin{cases}7s/2,&3\nmid s/2,\\5s/6,&3\mid s/2.\end{cases}
\]
\end{lemma}
\begin{proof}
Lemma~\ref{lem:v28-quaternion-unit} gives a homomorphic choice of
homogeneous units on $E$. The quotient $B=H/E$ has a central cyclic
subgroup $ES/E\cong S/\langle-I\rangle$ of order $s/2$, with quotient
of order three. Hence $B$ is abelian and $|B|=3s/2$.

Homogeneous conjugation acts on the four linear characters of $E$ as
an affine group on $\F_2^2$. Its linear image is the group of order
three induced by $H$ on $E/E'$. The action factors through the abelian
group $B$. An affine transformation with linear part of order three
is a three-cycle on the four points; its centralizer in
$\AGL(2,2)\cong S_4$ has order three. Thus the affine image is precisely
cyclic of order three, with one fixed point and one orbit of length
three. The unique degree-two character of $E$ is also fixed.
The inertia quotient for the three-element orbit is the cyclic group
$S/\langle-I\rangle$. Its projective character count is $s/2$.

Each of the two fixed characters has inertia quotient $B$, with a
possibly different factor set. An alternating bicharacter on $B$ is
determined by the pairing of a generator of its cyclic subgroup with
a lift of a generator of its quotient of order three. This pairing
has order dividing both $s/2$ and three, hence dividing $g$.
Its radical has index at most $g^2$. Each fixed character consequently
contributes at least $|B|/g^2=3s/(2g^2)$ projective characters.
Twisted Clifford theory and the three orbits just described prove the
bound. No factor set on $B$ is assumed to be trivial.
\end{proof}

\begin{lemma}\label{lem:v31-s4-projective}
Retain $H,E,S,s$ and suppose instead that $H/S\cong S_4$. Then
\[
 k_\alpha(H)\ge
 \begin{cases}3s,&4\nmid s,\\3s/2,&4\mid s.\end{cases}
\]
\end{lemma}
\begin{proof}
Trivialize the restriction of the factor set to the cyclic group $S$,
compatibly with the canonical unit above $-I$ supplied by
Lemma~\ref{lem:v28-quaternion-unit}. Homogeneous conjugation on its
characters is translation by a homomorphism
\[
 H/S\longrightarrow\Irr(S/\langle-I\rangle).
\]
Its image has order $a$ dividing $\gcd(2,s/2)$. There are $s/a$
orbits, each with inertia quotient $S_4$ if $a=1$ and $A_4$ if $a=2$.
A twisted group algebra of order twelve or twenty-four has at least
three simple components: neither integer is a sum of at most two
integer squares. Thus each scalar-character orbit contributes at
least three, proving the assertion.
\end{proof}

\begin{theorem}\label{thm:v31-primitive-dimension-two}
Let $H$ be a solvable $p'$-subgroup of $\GL(2,p)$ acting primitively,
where $p$ is odd. Then, for every factor set $\alpha$ on $H$,
\[
 Q_\alpha(H,\F_p^2)\ge2\sqrt{p-1}.
\]
\end{theorem}
\begin{proof}
If $H$ is semilinear, apply Proposition~\ref{prop:primitive-semilinear}.
Otherwise the primitive solvable structure theorem
\cite[Theorem~2.2]{YouYang}, with the dimension-two argument in the
proof of Theorem~\ref{thm:v28-two-nonsemilinear}, gives a normal
$E\cong Q_8$ and
\[
 S=H\cap Z(\GL(2,p)),\qquad H/S\in\{A_4,S_4\}.
\]
In particular $s=|S|$ is an even divisor of $p-1$.
Every nonzero orbit has length at most $|H|$, and each contributes
at least one projective character. Therefore, writing $L=H/S$,
\begin{equation}\label{eq:v31-primitive-two-basic}
 Q_\alpha(H,\F_p^2)\ge k_\alpha(H)+\frac{p^2-1}{s|L|}.
\end{equation}

For $L=A_4$, Lemma~\ref{lem:v31-a4-projective} gives uniformly
\[
 Q_\alpha\ge\frac{5s}{6}+\frac{p^2-1}{12s}
 \ge2\sqrt{\frac{5(p^2-1)}{72}}.
\]
This is at least $2\sqrt{p-1}$ for $p\ge17$. If $3\nmid s/2$,
the stronger bound $7s/2$ gives the result for every $p\ge3$ by the
same arithmetic--geometric mean comparison, since $7(p+1)\ge24$.
Below seventeen, $3\mid s/2$ leaves $p=7,13$ and $s=6,12$ where
applicable. At $(p,s)=(7,6)$ the zero orbit alone contributes at least
five. At $(13,6)$ equation \eqref{eq:v31-primitive-two-basic} gives
$5+168/72=22/3>2\sqrt{12}$; at $(13,12)$ the zero orbit contributes
at least ten.

For $L=S_4$, Lemma~\ref{lem:v31-s4-projective} gives
\[
 Q_\alpha\ge\frac{3s}{2}+\frac{p^2-1}{24s}
 \ge\frac12\sqrt{p^2-1}.
\]
This suffices for $p\ge17$. At $p=5,7$, the sharper alternatives in
that lemma give $k_\alpha(H)\ge6$, which suffices. At $p=11$, the
possible scalar orders are two and ten, and
\eqref{eq:v31-primitive-two-basic} is at least $17/2$.
At $p=13$, the possibilities are $s=2,4,6,12$; the corresponding
lower bounds are at least $31/4>2\sqrt{12}$. Finally $p=3$ cannot
occur in the nonsemilinear $p'$-case because both $A_4$ and $S_4$
have order divisible by three. This proves the theorem without a case-by-case matrix calculation.
\end{proof}

\subsection{Higher-dimensional parameter reduction}\label{subsec:primitive-parameters}
Let $K$ be a solvable $p'$-group acting faithfully and primitively
on $V=\F_p^d$, with $d\ge3$. If its action is permutation-isomorphic
to a subgroup of $\GammaL_1(p^d)$, transport the factor set by that
isomorphism and apply Proposition~\ref{prop:primitive-semilinear}.
Thus assume that no such permutation isomorphism exists.
By \cite[Theorem~2.5]{YouYang},
\begin{equation}\label{eq:YY-primitive-orbits}
 s:=n(K,V)>\frac{p^{d/2}}{12d}+1.
\end{equation}
Also
\[
 Q_\alpha(K,V)\ge s.
\]
The integer consequence of \eqref{eq:YY-primitive-orbits} is
\[
 s\ge\left\lfloor\frac{\sqrt{p^d}}{12d}\right\rfloor+2.
\]

For $p\ge73$ and $d\ge3$, one has $p^{d-1}\ge(24d)^2$.
It holds at $(p,d)=(73,3)$ and persists as $d$ increases because
$73(3/4)^2>1$. Hence \eqref{eq:YY-primitive-orbits} suffices.
For $d\ge9$ and $p\ge5$, the same comparison follows from
$5^8>216^2$ and $5(9/10)^2>1$. For $d\ge9$ and $p=3$,
use $3^9>108^2$ to obtain $s\ge3>2\sqrt2$; the ratio
$3^{d/2}/d$ increases with $d$.

Only $3\le d\le8$ and odd $p\le71$ remain. The primitive
structure theorem \cite[Theorem~2.2]{YouYang}, or equivalently
\cite[Theorem~2.1 and Lemma~2.6]{DeyEtAl}, supplies integers
$e>1$, $k\ge1$, and $b\ge1$ such that
\[
 d=ekb,\qquad (e,p)=1,\qquad
 \prod_{\ell\mid e}\ell\mid p^k-1.
\]
Here $e^2=|E/Z(E)|$ for the extraspecial part, and $p^k$ is the
size of an irreducible module for the cyclic scalar subgroup.
The alternative $e=1$ is semilinear and has already been excluded.
Combining these necessary conditions with the integer orbit bound
gives exactly the following possible pairs:
\[
\begin{array}{c|l}
 d&p\\\hline
 3&7,13,19,31,37,43,61\\
 4&3,5,7,11,13\\
 6&3,5\\
 8&3.
\end{array}
\]
The reduction to this list is direct. For each $3\le d\le8$ and odd
prime $p\le71$, the pair is excluded if
$\bigl(\lfloor\sqrt{p^d}/(12d)\rfloor+2\bigr)^2\ge4(p-1)$.
For the remaining pairs, the displayed divisibility conditions are applied
to the divisors $e>1$ of $d$ and $k$ of $d/e$. This includes
$(e,d,p)=(3,6,5)$ and $(4,8,3)$, which cannot be omitted by
considering only $e=2$ or $e=d$.

\subsection{Primitive dimension three}
For each remaining prime in dimension three, the structure theorem
gives $e=3$, $k=b=1$, and a normal extraspecial subgroup $E$ of
order $27$ and exponent three. The exponent assertion also follows
from the construction as the subgroup generated by elements of order
three: an extraspecial group of order $27$ and exponent nine is not
generated by its elements of order three. Choose a generator $z$ of
$\F_p^*$, and set $\omega=z^{(p-1)/3}$. On a basis indexed by
$0,1,2$, define
\[
 X=\operatorname{diag}(1,\omega,\omega^2),\qquad
 Y e_j=e_{j+1},\qquad
 F=(\omega^{ij})_{0\le i,j\le2},\qquad
 U=\operatorname{diag}(1,1,\omega),
\]
where indices of the $e_j$ are read modulo three. Let
\[
 M=\langle X,Y,F,U,zI_3\rangle.
\]
Then $E=\langle X,Y\rangle$, and $M$ is its full normalizer in
$\GL(3,p)$, of order $216(p-1)$.
Indeed, $X,Y$ give the standard faithful irreducible representation
of $E$. Every faithful irreducible image of $E$ is conjugate to this matrix
subgroup: choose its central generator to act by $\omega$, diagonalize
$X$, and use $Y$ to transport an eigenvector around its three eigenspaces.
The centralizer is scalar. The kernel of the action of the normalizer
on $E/Z(E)$ is $E\F_p^*$, and its image is contained in
$\Sp(2,3)=\SL(2,3)$. Conjugation by $F$ interchanges the two
generator directions up to sign, while $U$ induces an elementary
transvection. Their images generate $\SL(2,3)$, so the normalizer
has the asserted order. In particular, the original group is
conjugate to a subgroup of $M$.

Every $M$-orbit on $V$ is invariant under this subgroup $K$.
Thus Lemma~\ref{lem:v34-invariant-partition} applies without
extending $\alpha$ from $K$ to $M$. The exact matrix orbit
calculation gives the following values. Here $B$ is the number of
$M$-orbits, and $m$ is the largest multiplicity of a square class
among their cardinalities, including the zero orbit.
\[
\begin{array}{c|r|r|r|r}
 p&|M|&B&m&2B-m\\\hline
 7&1296&4&2&6\\
 13&2592&6&2&10\\
 19&3888&8&4&12\\
 31&6480&12&4&20\\
 37&7776&16&6&26\\
 43&9072&18&6&30\\
 61&12960&30&13&47
\end{array}
\]
Every entry in the last column exceeds $2\sqrt{p-1}$. The orbit
lengths are obtained directly from the five displayed generators, and their
square-free parts give the last column. For example,
at $p=7$ the lengths are $1,54,72,216$; at $p=13$ they are
$1,108,144,432,648,864$.
The same orbit lengths are obtained from the action on the $p^2+p+1$
projective points: the resulting group has order $216$, and each nonzero
projective orbit length is multiplied by $p-1$. The two calculations agree
for all seven primes. The complete orbit lengths are listed in the
supplementary material.

\subsection{Exceptional primitive dimensions}
For the remaining pairs with $d\ge4$, the completeness statement
in \cite[Theorem~1.1 and Table~6]{DeyEtAl} gives
\[
\begin{array}{c|rrrrrrrr}
 (d,p)&(4,3)&(4,5)&(4,7)&(4,11)&(4,13)&(6,3)&(6,5)&(8,3)\\\hline
 n(K,V)\text{ at least}&2&4&3&7&7&3&5&5.
\end{array}
\]
The parameters $(4,11)$ and $(4,13)$ do not occur in that table,
so their rank is greater than six. The minima in the other columns
are taken over all rows with the indicated $(d,p)$, not just rows
with $e=d$ or $b=1$. Except at $(4,3)$ and $(4,7)$, these ordinary
orbit bounds already imply \eqref{eq:goal}.

At $(d,p)=(4,3)$, there are precisely three rank-two groups in
the nonsemilinear primitive class; they have extraspecial part of
minus type \cite[Table~6, row~37]{DeyEtAl}. At $(4,7)$, there is
precisely one rank-three group and no rank-four group in this class
\cite[Table~6, row~40]{DeyEtAl}. The following explicit calculations
identify these groups and their point stabilizers.

All matrices in the construction are taken modulo $p\in\{3,7\}$.
Set
\[
 X=\begin{pmatrix}0&1\\1&0\end{pmatrix},\quad
 Z=\begin{pmatrix}1&0\\0&-1\end{pmatrix},\quad J=XZ,
\]
and let
\[
 B=\begin{cases}
 \begin{pmatrix}1&1\\1&-1\end{pmatrix},&p=3,\\[2mm]
 \begin{pmatrix}2&3\\3&-2\end{pmatrix},&p=7.
 \end{cases}
\]
Define
\[
 \gamma_0=X\otimes I_2,\quad\gamma_1=Z\otimes I_2,\quad
 \gamma_2=J\otimes J,\quad\gamma_3=J\otimes B,\quad
 \gamma_4=J\otimes JB.
\]
These are pairwise anticommuting involutions with product $-I_4$.
The group $E=\langle\gamma_0,\ldots,\gamma_3\rangle$ has order
$32$ and eleven nonidentity involutions, so is extraspecial of
minus type. Set $u_{ij}=\gamma_i+\gamma_j$ and
\[
 a=u_{04}u_{03}u_{02}u_{01},\qquad b=u_{13}u_{14}u_{12}.
\]
Each $u_{ij}$ is invertible since its square is $2I_4$.
At $p=3$ use
\[
 K_1=\langle E,a^2\rangle,\qquad
 K_2=\langle E,a^2,b^2\rangle,\qquad
 K_3=\langle E,a,b\rangle;
\]
at $p=7$ use $K_4=\langle E,a,b,3I_4\rangle$.
Their induced actions on $E/Z(E)$ have orders $5,10,20,20$,
respectively, and lie in the solvable group $C_5\rtimes C_4$.
The groups themselves are therefore solvable. Write
$\operatorname{ord}_5(p)$ for the multiplicative order of $p$
modulo five. They are primitive: each contains an element of order five, and
$\operatorname{ord}_5(p)=4$ forces irreducibility. In a proper
imprimitivity system in dimension four, such an element would
fix each of at most four summands and act trivially on each
summand of dimension at most two, which is impossible.

Closing the displayed generating sets under multiplication,
computing their vector orbits, and determining the stabilizers
gives
\[
\begin{array}{c|r|l|l|r}
 p&|K_i|&\text{nonzero orbit lengths}&
       \text{corresponding stabilizers}&Q_\alpha\text{ at least}\\\hline
 3&160&80&C_2&4\\
 3&320&80&C_4&6\\
 3&640&80&C_8&10\\
 7&1920&480,1920&C_4,1&7.
\end{array}
\]
In particular the three groups at $p=3$ have distinct orders and
rank two, so the cited completeness result identifies all the
rank-two exceptions. The group at $p=7$ has rank three and is the
unique exception there. Every other group in the relevant class
has rank at least three for $p=3$, or at least five for $p=7$,
which suffices.

The same orbit numbers also follow from the fixed-space counts:
\[
\begin{array}{c|r|rrrrr}
 p&|K_i|&\dim C_V(g)=0&1&2&3&4\\\hline
 3&160&149&0&10&0&1\\
 3&320&289&0&30&0&1\\
 3&640&449&160&30&0&1\\
 7&1920&1889&0&30&0&1.
\end{array}
\]
Burnside's formula gives the same orbit numbers. The matrix action and the induced permutation action on the nonzero
vectors give the same stabilizers.
All four group orders are nonsquares, so the zero orbit contributes
at least two by Lemma~\ref{lem:nonsquare-twisted}. A cyclic
stabilizer has trivial complex Schur multiplier, and thus contributes
its full order for every restricted factor set. These observations
prove the last column of the preceding table.

The computations in this section do not reconstruct the complete
low-rank classification. They use its cited completeness theorem
and independently reconstruct precisely the four representatives
for which ordinary orbit counts do not suffice.

\begin{theorem}\label{thm:v34-primitive-higher}
Let $K$ be a solvable $p'$-subgroup of $\GL(d,p)$ acting faithfully
and primitively, where $p$ is odd and $d\ge3$. Then
\[
 Q_\alpha(K,\F_p^d)\ge2\sqrt{p-1}
\]
for every complex factor set $\alpha$ on $K$.
\end{theorem}
\begin{proof}
A permutation-isomorphic semilinear action is covered by
Proposition~\ref{prop:primitive-semilinear}, after transporting
$\alpha$. Otherwise the orbit estimate and the finite parameter
reduction above leave precisely the listed cases. The normalizer
partition argument treats dimension three. The cited rank bounds
and the four explicit matrix calculations treat every remaining
pair in dimensions four, six, and eight. All projective factors
remain restrictions of the original $\alpha$.
\end{proof}

\section{Proofs of the main results}\label{sec:main-proofs}
The preceding reductions and the primitive and imprimitive cases now give
the main theorem.

\begin{proof}[Proof of Theorem~\ref{thm:proved}]
Lemma~\ref{lem:irreducible-reduction} gives a solvable $p'$-group
$L$, a nonzero faithful irreducible $\F_p L$-module $W$, and a
single factor set $\gamma$ on $L$ such that
\[
 Q_\alpha(K,V)\ge Q_\gamma(L,W).
\]
If $W$ is imprimitive, Corollary~\ref{cor:v34-imprimitive-linear}
applies. Its local-dimension-one alternative is
Theorem~\ref{thm:v34-scalar-complete}; its other local alternatives
are covered by Corollary~\ref{cor:v30-local-dimension-two}.

Suppose that $W$ is primitive. Dimension one is contained in
Proposition~\ref{prop:primitive-semilinear}. Dimension two is
Theorem~\ref{thm:v31-primitive-dimension-two}. Every dimension
at least three is Theorem~\ref{thm:v34-primitive-higher}, which
includes the permutation-isomorphic semilinear alternative by
transport of $\gamma$. In every case the factor set on a stabilizer is obtained by restriction
from the factor set on the acting group, and each local quotient is taken
together with its kernel. Hence
$Q_\gamma(L,W)\ge2\sqrt{p-1}$, and the initial inequality gives the result.
\end{proof}

\begin{proof}[Proof of Corollary~\ref{cor:block}]
The reduction stated immediately before
\cite[Problem~2.5]{Navarro} reduces the block inequality, assuming
Alperin--McKay, to its linear character-count problem.
The Alperin--McKay theorem for $p$-solvable groups is
\cite{OkuyamaWajima}. In the resulting solvable case,
Proposition~\ref{prop:block-to-Q} identifies the character count
with $Q_\alpha(K,V^*)$, for one factor set on a faithful solvable
$p'$-group $K$ and a nonzero module $V^*$. Apply Theorem~\ref{thm:proved}.
\end{proof}

\appendix

\section{Computational verification}\label{sec:computational-verification}
All finite comparisons in the proof are exact integer or rational
calculations. The supplementary material contains independent checks of the
code calculations, the supported-operator identities, the correlated scalar
examples, and the finite parameter reductions. It also contains the complete
remaining tuples from the scalar-divisor calculation. A manifest identifies
the file associated with each calculation and the corresponding lemma,
theorem, or equation.

The file \path{verify_cyclic_triples_v34.py} gives the cyclic-triple
calculation. It forms the ternary augmentation subgroup on four triples and
verifies the three rank-one operator identities, the support polynomial, and
its endpoint inequalities using exact integer arithmetic.

The file \path{verify_primitive_v34.py} gives the calculations used in
Section~\ref{sec:primitive-linear}: the matrix groups, vector orbits,
cyclic point stabilizers, Burnside orbit counts, finite parameter reduction,
and square-class counts for the degree-three normalizers. The independent
file \path{independent_v34.py} uses the projective-point actions and gives
the same orbit and stabilizer data.

The file \path{verify_intrinsic_forms.py} treats all subgroups and all
alternating bicharacters in the four groups $C_2^4$, $C_3^3$, $C_4^3$,
and $C_6^2$. The cyclic-index, powered-radical, and support identities are
verified directly on these subgroups, including forms that do not extend to
the ambient abelian group.

The completeness of the primitive case division uses
\cite[Theorem~1.1 and Table~6]{DeyEtAl}. The computations described here
reconstruct the exceptional representatives required for the proof;
they do not reproduce that published classification.

\section*{Acknowledgements}
Yang was supported by Simons Foundation Award \#918096.
OpenAI's ChatGPT was used for mathematical exploration and editorial
assistance. Some details of the argument are still being checked
carefully, and we do not intend to seek publication until we are satisfied
that the proof has been fully verified.

\section*{Disclosure Statement}
The authors report no conflict of interest.

\section*{Data Availability Statement}
The LaTeX source, compiled paper, and files for the exact finite
calculations are included in the supplementary archive.
Appendix~\ref{sec:computational-verification} describes the principal
calculations, and the archive manifest identifies the remaining files and
the scope of each calculation.

\end{document}